\documentclass[a4paper,11pt,final]{article}  

\usepackage{graphicx} 
\usepackage{amssymb,amsthm,amsmath}
\usepackage{enumitem,xcolor}
\usepackage{amsfonts}
\usepackage{a4wide}
\usepackage{hyperref}
\usepackage{mathabx}

\numberwithin{equation}{section}
\allowdisplaybreaks[1]

\newtheorem{proposition}{Proposition}[section]
\newtheorem{theorem}[proposition]{Theorem}
\newtheorem{lemma}[proposition]{Lemma}

\newtheorem{definition}[proposition]{Definition}
\newtheorem{remark}[proposition]{Remark}
\newtheorem{example}[proposition]{Example}

\newenvironment{proofof}[1]{\smallskip\noindent{\textbf{Proof of #1.}}%
\hspace{1pt}}{\hspace{-5pt}{\nobreak\quad\nobreak\hfill\nobreak%
$\square$\vspace{8pt}\par}\smallskip\goodbreak}

\newcommand{\pint}[1]{\mathaccent23{#1}}
\newcommand{\Lloc}[1]{\mathbf{L^{#1}_{loc}}}
\newcommand{\C}[1]{\mathbf{C^{#1}}}

\newcommand{\Cc}[1]{\mathbf{C_c^{#1}}}

\newcommand{\modulo}[1]{{\left|#1\right|}}
\newcommand{\norma}[1]{{\left\|#1\right\|}}
\newcommand{\reali}{{\mathbb{R}}}
\newcommand{\interi}{{\mathbb{Z}}}
\newcommand{\naturali}{{\mathbb{N}}}
\newcommand{\tv}{\mathrm{TV}}
\newcommand{\BV}{\mathbf{BV}}
\newcommand{\Lip}{\mathbf{Lip}}

\renewcommand{\L}[1]{\mathbf{L^#1}}
\newcommand{\W}[1]{\mathbf{W^{#1}}}

\renewcommand{\d}[1]{\mathinner{\mathrm{d}{#1}}}
\newcommand{\caratt}[1]{\mathbf{\chi}_{\strut #1}}
\renewcommand{\epsilon}{\varepsilon}
\renewcommand{\phi}{\varphi}
\renewcommand{\theta}{\vartheta}
\newcommand{\spt}{\mathop{\rm spt}}

\newcommand{\wsto}{\stackrel{*}{\rightharpoonup}}

\DeclareMathOperator*{\sgn}{sgn}

\DeclareFontFamily{U}{mathx}{\hyphenchar\font45}
\DeclareFontShape{U}{mathx}{m}{n}{
      <5> <6> <7> <8> <9> <10>
      <10.95> <12> <14.4> <17.28> <20.74> <24.88>
      mathx10
      }{}
\DeclareSymbolFont{mathx}{U}{mathx}{m}{n}
\DeclareFontSubstitution{U}{mathx}{m}{n}
\DeclareMathAccent{\widebar}{0}{mathx}{"73}

\title{Existence and Uniqueness of Solutions through \\ Micro-Macro
  Limits in General Traffic Models}

\author{Rinaldo M.~Colombo$^1$ \and Graziano Guerra$^{2*}$ \and Francesca
  Marcellini$^1$}

\begin{document}

\maketitle

\footnotetext[1]{INdAM Unit \& Dept.~of Information Engineering,
  University of Brescia. \texttt{rinaldo.colombo@unibs.it},
  \texttt{francesca.marcellini@unibs.it}}

\footnotetext[2]{Dept.~of Mathematics and Applications, University of
  Milano - Bicocca. \texttt{graziano.guerra@unimib.it}\\ *
  Corresponding author.}

\begin{abstract}
  \noindent The general form of a macroscopic vehicular traffic model
  endowed with a Lagrangian marker leads to a non conservative system
  of partial differential equations. We show that enforcing mass
  conservation while maintaining the role of the Lagrangian marker
  uniquely determines a specific conservative form. In spite of the
  loss of hyperbolicty, caused for instance by vacuum, we prove the
  convergence of follow-the-leader approximations and hence the
  existence of weak solutions, also in the case of infinite mass. By
  means of the theory of Standard Riemann Semigroups, these solutions
  are uniquely characterized as weak entropy solutions as soon as the
  initial mass distribution is bounded away from vacuum, the
  Lagrangian marker being only $\BV$. The resulting analytical
  framework comprises the main traffic models in the literature: LWR,
  ARZ, GARZ~-~GSOM and $2$-phase models.

  \medskip

  \noindent\textit{2020~Mathematics Subject Classification:} 35L65;
  35F25; 35Q70.

  \medskip

\end{abstract}


\section{Introduction}
\label{sec:Intro}

The system of partial differential equations
\begin{equation}
  \label{eq:2}
  \left\{
    \begin{array}{l}
      \partial_t \rho + \partial_x \left(\rho \, v (\rho,w)\right) = 0
      \\
      \partial_t w + v (\rho, w)\; \partial_x w = 0
    \end{array}
  \right.
  \qquad (t,x) \in \reali_+ \times \reali
\end{equation}
describes the evolution in one space dimension of a scalar density
$\rho = \rho (t,x)$, with $\rho \in [0,1]$, governed by a velocity
field $v = v(\rho,w)$. The vector quantity $w = w (t,x)$, with
$w \in \mathcal{W}$ for a suitable $\mathcal{W} \subseteq \reali^k$,
acts as a \emph{Lagrangian marker}, i.e., as a $k$-tuple of parameters
attached to each \emph{individual} composing the population described
by $\rho$ and characterizing this individual's behavior.

System~\eqref{eq:2} comprises a variety of macroscopic traffic models,
ranging from the classical Lighthill - Whitham~\cite{LighthillWhitham}
and Richards~\cite{Richards} model, in the simplest case, to the
widely considered Aw - Rascle~\cite{MR1750085} and
Zhang~\cite{Zhang2002} model, to its GARZ~\cite{MR2049028, MR3231191,
  fan2017collapsedgeneralizedawrasclezhangmodel} --- or
GSOM~\cite{Lebacque2007GenericSO} --- generalization, and also to the
$2$-phase models~\cite{MR2678055, MR3657114}.

From the analytical point of view, system~\eqref{eq:2} displays
several challenging peculiarities. Its natural formulation is
\emph{non conservative} so that the very definition of solution is not
available as soon as singularities arise, which is the standard
situation in applications. We show below that, among the infinitely
many conservative systems that share with~\eqref{eq:2} the same smooth
solutions, there is essentially only one form, namely
\begin{equation}
  \label{eq:1}
  \left\{
    \begin{array}{l}
      \partial_t \rho + \partial_x \left(\rho \, v (\rho,w)\right) = 0
      \\
      \partial_t (\rho\, w) + \partial_x \left(\rho \,w \, v (\rho,w)\right)
      = 0
    \end{array}
  \right.
  \qquad (t,x) \in \reali_+ \times \reali \,,
\end{equation}
that maintains the role of $w$ as \emph{Lagrangian marker}.

It is natural to see~\eqref{eq:2} as the formal limit of particle
approximations describing the movement of each individual composing
the population. We provide a \emph{rigorous} proof that this limit
yields a weak solution to~\eqref{eq:1}, without any assumption
avoiding vacuum, with the initial datum in $\BV$ but not necessarily
in $\L1$ and with $v$ being merely Lipschitz continuous. Note that
vacuum, often excluded in the current existence results, causes losses
of hyperbolicity in~\eqref{eq:1} and, from the physical point of view,
causes $w$ to essentially loose its meaning.

This limit is uniquely characterized as a weak entropy solution
to~\eqref{eq:1}, whenever the initial datum is bounded away from
vacuum and $v$ is $\C2$. As a byproduct, under these assumptions, we
prove the uniqueness of weak entropy solutions to~\eqref{eq:1}. Note
that no convexity assumption is required, indeed here we take
advantage of the recent uniqueness result by Bressan and De
Lellis~\cite{MR4661213}.

The uniqueness of the micro-to-macro limit, well understood in the
scalar case of the LWR model, in the case of systems has remained up
to now unanswered in the literature and considered a \emph{``hard
  task''}, see~\cite[Introduction]{MR3562902}.

Typical existence results for conservation laws rely on the vanishing
viscosity method~\cite{Kruzkov1970}, on wave front
tracking~\cite{MR1816648, MR3443431} or also on finite volume
approximations~\cite[Theorem~12.3]{MR2378550}. Here, on the contrary,
we only rely on the micro-to-macro limit, see also~\cite{MR3356989,
  MR3721873, MR3845580}.

The genesis of~\eqref{eq:2} is in a \emph{microscopic} description,
i.e., in a given set of vehicles $\{P_i \colon i \in I\}$ having a
common size $\ell$, Lagrangian marker $\{w_i \colon i \in I\}$ and
whose positions $\{x_i \colon i \in I\}$ solve the Follow the Leader
model~\cite{MR129013}
\begin{equation}
  \label{eq:18}
  \dot x_i = v\left( \dfrac{\ell}{x_{i+1} - x_i}, w_i \right)
  \qquad i \in I\,.
\end{equation}
Here, $x_{i+1}$ is immediately in front of $x_i$.  Remark that
allowing the total mass to be infinite requires to comprehend the
cases $I=\naturali$ or $I=\interi$, which is possible thanks
to~\cite{MR4172835}. Indeed, \eqref{eq:2} and~\eqref{eq:18} are
related through the approximate density
\begin{equation}
  \label{eq:20}
  \rho^\ell (t,x)
  \coloneq
  \sum_{i\in I} \dfrac{\ell}{x_{i+1} (t) - x_i (t)} \;
  \caratt{[x_i (t), x_{i+1} (t) [} (x) \,.
\end{equation}

Remarkably, the whole micro-to-macro connection is based exclusively
on the non conservative form~\eqref{eq:2}. On the contrary,
surprisingly, the micro-to-macro limit captures the solutions to the
conservative form~\eqref{eq:1}. This is explained by~\eqref{eq:1}
being the \emph{unique} conservative form of~\eqref{eq:2} that
maintains the meaning of the Lagrangian marker, which is also
maintained in~\eqref{eq:18}.

A non standard feature in the present analytical framework is the
\emph{low regularity} required on the speed law $v$ as a function of
$\rho$. Indeed, in the theory of systems of conservation laws, a
standard assumption is that the flow be \emph{smooth}, which often
amounts to $\C3$ or $\C4$ regularity. Motivated by our intention of
covering also the 2-phase model~\cite{MR2678055, MR3657114}, the
results below only require $v$ to be Lipschitz continuous in
$\rho$. This also allows a minor simplification in the treatment of
the Aw - Rascle - Zhang model, see~\eqref{eq:54}.

Other results in the current literature that deal with the
micro-to-macro limit or with the existence of solutions
to~\eqref{eq:1} are typically specialized to only one of the various
traffic models that fit into~\eqref{eq:2}. We defer to
Section~\ref{sec:case-traffic-models} the various comparisons between
the present unified approach and the specific results currently
available.

Indeed, equation~\eqref{eq:1} comprises several traffic models of
interest in the current literature. The simplest example is the LWR,
see~\cite{LighthillWhitham, Richards}, which corresponds
to~\eqref{eq:2} for a constant $w$ and thus consists of a single
equation. An extension to a $n$-populations LWR model is also
considered. Then, always pertaining to vehicular traffic, we recall
the $2\times2$ Aw--Rascle and Zhang system~ARZ, see\cite{MR1750085,
  Zhang2002}; its generalization GARZ, see~\cite{MR2049028, MR3231191,
  fan2017collapsedgeneralizedawrasclezhangmodel}, also called GSOM
in~\cite{Lebacque2007GenericSO}, and the $2$-phase models
from~\cite{MR2765651, MR2678055}. The existence result proved below
applies to each of these realization of~\eqref{eq:2}, regardless of
the presence of vacuum and under mild regularity assumptions on
$v$. Uniqueness also applies to all these traffic models, but to
solutions separated from vacuum and with $v$ of class $\C2$. Finally,
we observe that also the classical multicomponent chromatography
system fits into~\eqref{eq:1}, see\cite{zbMATH06073495, MR1634652}.

\medskip

The next section presents the analytical results. The
application of the general theorems to specific traffic model is
deferred to Section~\ref{sec:case-traffic-models}. All proofs are in
Section~\ref{sec:technical-details}.

\section{Analytical Results}
\label{sec:analytical-result}

System~\eqref{eq:2} is defined by a single function, the speed law
$v$, which we require to satisfy to the following requirement:

\begin{enumerate}[label = \bf(v)]
\item \label{item:18} $\mathcal{W}$ is a convex and compact subset of
  $\reali^k$. $V_{\max} > 0$ is fixed.
  $v \in \C{0,1} ([0,1] \times \mathcal{W}; [0, V_{\max}])$ is such
  that there exist two maps
  $R^-, R^+ \in \C{0,1} (\mathcal{W}; \mathopen]-\infty,1])$ with
  $R^- (w) < R^+ (w)$ and $R^+ (w)>0$ for all $w \in \mathcal{W}$ and
  \begin{displaymath}
    \begin{array}{lcl}
      \rho \in [0, R^- (w)]
      & \implies
      & v (\rho,w) = V_{\max}\,;
      \\
      \rho \in [\max\{ R^- (w),0 \}, R^+ (w)]
      & \implies
      & \left[\rho \mapsto v (\rho,w)\right] \text{ is strictly decreasing;}
      \\
      \rho \in [ R^+ (w), 1]
      & \implies
      & v (\rho,w) = 0 \,.
    \end{array}
  \end{displaymath}
\end{enumerate}

\noindent Assumption~\ref{item:18} is justified, \emph{a posteriori},
both by the existence result in Theorem~\ref{thm:micro2macro} and by
its being verified in major $2\times2$ traffic models, see
Section~\ref{sec:case-traffic-models}. The choice $[0, V_{\max}]$ of
the speed range is not restrictive. Indeed, as is well known, whenever
speed varies in a compact real interval, a linear change of the
independent variables $(t,x)$ allows to translate that speed range to
$[0, V_{\max}]$. In those models where no fixed maximal speed is
attained for all $w$, it is sufficient to set $R^- (w)<0$ to make the
first condition above void.

Recall that eigenvalues and eigenvectors of system~\eqref{eq:2}
satisfy, for $j \in \{2, \ldots, k+1\}$,
\begin{equation}
  \label{eq:10}
  \begin{array}{@{}r@{\,}c@{\,}l@{}}
    \lambda_1 (\rho,w)
    & \coloneq
    & \partial_\rho\left( \rho \, v (\rho,w) \right)
    \\
    \lambda_j (\rho,w)
    & \coloneq
    & v (\rho,w)
  \end{array}
  \qquad
  r_1 (\rho,w)
  \coloneq
  \left[
    \begin{array}{@{\,}c@{\,}}
      1
      \\
      0
    \end{array}
  \right]
  \qquad
  {r_j (\rho,w)}^\intercal
  \cdot
  \left[
    \begin{array}{@{\,}c@{\,}}
      \partial_\rho v (\rho,w)
      \\
      \nabla_w v (\rho,w)
    \end{array}
  \right]
  =
  0  \,.
\end{equation}
In particular, we remark that at vacuum $\rho=0$ the eigenvalues
coalesce. On the other hand, where $\partial_\rho v (\rho,w) = 0$ the
direct sum of the two eigenspaces is not $\reali^{k+1}$. The
eigenvectors admit the integral curves or surfaces
\begin{equation}
  \label{eq:39}
  w = \text{constant}
  \quad \text{ and } \quad
  v (\rho,w) = \text{constant.}
\end{equation}

\subsection{Choice of the Conserved Form}
\label{sec:choice-cons-form}

Any rigorous analytical study of~\eqref{eq:2} requires to transform it
in conservative form. The choice
\begin{equation}
  \label{eq:43}
  \left\{
    \begin{array}{l}
      \partial_t \rho + \partial_x \left(\rho \, v (\rho,w)\right) = 0
      \\
      \partial_t Q (\rho,w) + \partial_xP (\rho,w) = 0
    \end{array}
  \right.
\end{equation}
for suitable functions $Q$ and $P$ ensures that the conservation of
$\rho$ is maintained. Straightforward computations show that as soon
as
\begin{equation}
  \label{eq:4}
  \begin{array}{rcl}
    \partial_\rho P (\rho,w)
    & =
    & \partial_\rho \left( \rho \, v (\rho,w) \right)
      \; \partial_\rho Q (\rho,w)
    \\
    \nabla_w P(\rho,w)
    & =
    & \rho \;  \partial_\rho Q(\rho,w) \; \nabla_w v (\rho,w)
      + v(\rho,w) \; \nabla_w Q(\rho,w)
  \end{array}
\end{equation}
systems~\eqref{eq:2} and~\eqref{eq:43} also share the same smooth
solutions. For instance, a possible choice of $P$ and $Q$
satisfying~\eqref{eq:4} is
\begin{equation}
  \label{eq:46}
  Q (\rho,w) \coloneq \rho \; w
  \quad \text{ and } \quad
  P (\rho,w) \coloneq \rho \; v (\rho,w) \; w  \,.
\end{equation}
However, even if condition~\eqref{eq:4} holds, non smooth solutions
to~\eqref{eq:1} and to~\eqref{eq:43} may well differ. As is well
known, discontinuous solutions are selected through the Rankine -
Hugoniot conditions which depend on the choice of $Q$ and $P$,
see~\cite{MR3780449}.

Furthermore, the very meaning of $w$ as Lagrangian marker can be lost
if $Q$ and $P$ are not duly chosen.  Indeed, by \emph{Lagrangian
  marker} we understand a quantity attached to each individual, in the
sense that it is constant along each \emph{particle path}. Formally,
we require that $w\left( t, x (t) \right) = w (0,x_o)$ for all
$x_o \in \reali$ and all $t \in \reali_+$, where $x = x (t)$ solves
the ordinary differential equation
\begin{equation}
  \label{eq:45}
  \left\{
    \begin{array}{l}
      \dot x = v\left( \rho (t,x), w (t,x) \right)
      \\
      x (0) = x_o
    \end{array}
  \right.
\end{equation}
where
$\left[ (t,x) \mapsto \left( \rho (t,x) , w(t,,x) \right) \right]$
solves~\eqref{eq:43}.

\begin{example}
  \label{ex:consNonCons}
  \rm Consider the speed law
  \begin{equation}
    \label{eq:50}
    v (\rho,w) \coloneq w \; (1-\rho) \,.
  \end{equation}
  This speed law satisfies assumption~\ref{item:18}, with
  $k \coloneq 1$, $\mathcal{W} \coloneq [1,2]$, $R^- (w) \coloneq 0$
  and $R^+ (w) \coloneq 1$.  Introduce the functions
  $Q,P \in \C1(\mathopen]0, 1] \times [1,2]; \reali)$ by
  \begin{equation}
    \label{eq:51}
    Q (\rho,w)
    \coloneq
    w \, (1+\rho \, \ln \rho)
    \quad \text{ and } \quad
    P(\rho,w)
    \coloneq
    \frac12 \, w^2 (1-\rho) (1+\rho+2\, \rho \, \ln\rho) \,.
  \end{equation}
  Systems~\eqref{eq:43}--\eqref{eq:46}
  and~\eqref{eq:43}--\eqref{eq:51} share the same smooth solutions,
  see~\cite{MR3780449}, which are also solutions to~\eqref{eq:2}.
  However, discontinuous solutions to~\eqref{eq:43}--\eqref{eq:46} and
  to~\eqref{eq:43}--\eqref{eq:51} differ. For instance, the function
  $(\rho,w)$, where
  \begin{displaymath}
    \rho (t,x) \coloneq \left\{
      \begin{array}{l@{\qquad}r@{\,}c@{\,}l}
        1/4
        & x
        & <
        & 0
        \\
        3/4
        & x
        & >
        & 0
      \end{array}
    \right.
    \qquad\qquad
    w (t,x) \coloneq 1
    \qquad\qquad
    \text{ for } (t,x) \in \reali_+ \times \reali
  \end{displaymath}
  is a weak entropy (stationary) solution
  to~\eqref{eq:43}--\eqref{eq:46}--\eqref{eq:50} but doesn't
  solve~\eqref{eq:43}--\eqref{eq:50}--\eqref{eq:51}.

  Remarkably, the very meaning of the Lagrangian marker $w$ is lost
  in~\eqref{eq:43}--\eqref{eq:50}--\eqref{eq:51}. Indeed, the Riemann
  problem for~\eqref{eq:43}--\eqref{eq:50}--\eqref{eq:51} with datum
  \begin{displaymath}
    (\rho,w) (0,x)
    =
    \left\{
      \begin{array}{l@{\qquad\quad}l}
        \left(
        1/2\,, \;
        8/(7-4\ln2)
        \right)
        & x < 0
        \\
        (1, 2)
        & x>0
      \end{array}
    \right.
  \end{displaymath}
  is solved by a single shock propagating with speed
  $\Lambda = -\dfrac{4}{7-4\ln2}$. Along any particle
  path~\eqref{eq:45} with $x_o < 0$ the value of the Lagrangian marker
  changes from $w (0,x_o) = 8/(7-4\ln2)$ to
  $w\left( t,x (t) \right) = 2$ for large $t$. Thus,
  rewriting~\eqref{eq:2}
  as~\eqref{eq:43}--\eqref{eq:50}--\eqref{eq:51}, $w$ looses its role
  of Lagrangian marker attached to each vehicle.\qed
\end{example}

The above Example~\ref{ex:consNonCons} shows that $w$ may keep its
role as a Lagrangian marker only if the shock curves of~\eqref{eq:43}
are somehow related to the integral curves of the eigenvectors
of~\eqref{eq:2}. Indeed, as soon as an entropic shock does not lie in
one of the integral curves~\eqref{eq:39} of the eigenvectors, $w$
loses its role as a Lagrangian marker.

Assume there exist states $(\rho^\ell, w^\ell)$ and $(\rho^r, w^r)$ in
$\mathopen]0,1] \times \mathcal{W}$ such that the Riemann problem
for~\eqref{eq:43} with datum
\begin{equation}
  \label{eq:5}
  (\rho,w) (0,x) =
  \left\{
    \begin{array}{ll}
      (\rho^\ell,w^\ell)
      & x<0
      \\
      (\rho^r,w^r)
      & x>0
    \end{array}
  \right.
\end{equation}
is solved by a single Lax shock with speed, say, $\Lambda$. At the
same time, assume that this shock does not lie in one of the integral
curves~\eqref{eq:39}, i.e., $w^\ell \neq w^r$ and
$v (\rho^\ell,w^\ell) \neq v (\rho^r, w^r)$. The Rankine - Hugoniot
condition for the first equation in~\eqref{eq:43} yields
\begin{displaymath}
  \rho^\ell \; \bigl( \Lambda - v (\rho^\ell, w^\ell) \bigr)
  =
  \rho^r \; \bigl(\Lambda -  v (\rho^r,w^r) \bigr) \,,
\end{displaymath}
so that either
$\Lambda < \min\left\{ v (\rho^r,w^r) \,,\; v (\rho^\ell, w^\ell)
\right\}$ or
$\Lambda > \max\left\{ v (\rho^r,w^r) \,,\; v (\rho^\ell, w^\ell)
\right\}$. Hence, choosing $x_o < 0$ in the former case and $x_o > 0$
in the latter one, we obtain that the particle path~\eqref{eq:45}
crosses the shock and the value of $w\left( t, x (t) \right)$ along
the particle path changes.

We are now ready to show that~\eqref{eq:1} is, up to a renaming of
$w$, the unique conservative form of~\eqref{eq:2} coherent with the
conservation of $\rho$ and with the role of $w$ as a Lagrangian
marker.

\begin{theorem}
  \label{thm:w4ever}
  Let $v$ satisfy~\ref{item:18} and
  $Q,P \in \C{0,1} ([0, 1]\times\mathcal{W}; \reali)$ be such
  that~\eqref{eq:43} admits the curves~\eqref{eq:39} as shock
  curves. Then, there exists a function
  $A \in \C{0,1} (\mathcal{W}; \reali)$ such that
  \begin{equation}
    \label{eq:44}
    Q (\rho,w) = A (w) \; \rho
    \quad \text{ and } \quad
    P (\rho, w) = A (w) \; \rho \; v (\rho,w) \,.
  \end{equation}
\end{theorem}

\noindent The proof is deferred to \S~\ref{sec:proofs-related-s}.

\subsection{The Micro-Macro Limit}
\label{sec:micro-macro-limit}

The previous section justifies that in the sequel we focus on the
conservative system~\eqref{eq:1} to study~\eqref{eq:2}. As a
consequence, below we understand as initial condition the equalities
\begin{equation}
  \label{eq:3}
  \rho (0,x) = \widebar\rho (x) \,, \qquad
  (\rho \,w) (0,x) = \widebar\rho (x) \; \widebar w (x) \,,
\end{equation}
for suitable
$(\widebar\rho, \widebar w) \in \L\infty (\reali; [0, 1]\times
\mathcal{W})$.

\begin{remark}
  \label{rem:w}
  \rm Note that the values attained by $\widebar w$ where
  $\widebar\rho$ vanishes play no role whatsoever in the Cauchy
  problem~\eqref{eq:1}--\eqref{eq:3}. In particular, as a consequence,
  there is no guarantee that the solutions
  to~\eqref{eq:1}--\eqref{eq:3} constructed in the sequel satisfy
  $w (0,x) = \widebar w (x)$ where $\widebar\rho (x) = 0$.
\end{remark}

Throughout, by $\BV (\reali; \reali^k)$ we mean functions
$\reali \to \reali^k$ whose distributional derivative is a finite
Radon measure. In particular, a function in $\BV (\reali; \reali^k)$
needs not be also in $\L1 (\reali; \reali^k)$. All estimates are
referred to the Euclidean norm in $\reali^k$.

\begin{definition}
  \label{def:sol}
  By \emph{weak solution} to~\eqref{eq:1}--\eqref{eq:3} on the time
  interval $[0,T]$ we mean a map
  $(\rho, w) \in \L\infty ([0,T] \times \reali; [0, 1]\times
  \mathcal{W})$ such that for all
  $\phi \in \Cc1 (\mathopen]-\infty, T\mathclose[\times \reali;
  \reali)$
  \begin{eqnarray*}
    \int_0^T \int_{\reali}
    \left(\rho \, \partial_t \phi + \rho\, v (\rho,w) \, \partial_x \phi\right)
    \d{x} \d{t}
    +
    \int_{\reali} \widebar\rho (x) \; \phi (0,x) \d{x}
    & =
    & 0\,;
    \\
    \int_0^T \int_{\reali}
    \left(\rho\, w \, \partial_t \phi + \rho\, w\, v (\rho,w) \, \partial_x \phi\right)
    \d{x} \d{t}
    +
    \int_{\reali} \widebar\rho (x) \; \widebar w (x)\; \phi (0,x) \d{x}
    & =
    & 0 \,.
  \end{eqnarray*}
\end{definition}

We now state our first result: the existence of solutions to the
Cauchy problem for~\eqref{eq:1} obtained by means of the
micro-to-macro limit.

\begin{theorem}
  \label{thm:micro2macro}
  Let~\ref{item:18} hold. Fix
  $(\widebar\rho, \widebar w) \in \BV (\reali; [0,1] \times
  \mathcal{W})$.  Then, the Cauchy problem~\eqref{eq:1}--\eqref{eq:3}
  admits a solution on $\reali_+$ in the sense of
  Definition~\ref{def:sol} obtained as limit of microscopic
  approximations constructed as follows:
  \begin{enumerate}[label=\bf(\arabic*)]
  \item \label{item:4} Fix a positive sequence $\ell_n$ converging to
    $0$.
  \item \label{item:5} For an arbitrary $\pint{x} \in \reali$, define
    \begin{equation}
      \label{eq:36}
      \begin{array}{@{}r@{\;}c@{\;}l@{\quad}l}
        \widebar x^n_0
        & \coloneq
        & \pint{x}
        \\
        \widebar x^n_{i+1}
        & \coloneq
        & \sup\left\{\xi \in \mathop]\widebar x^n_i, +\infty\mathclose[
          \colon \int_{\widebar x^n_i}^\xi \widebar\rho \leq \ell_n\right\}
        & i \in \interi_+
        \\
        \widebar x^n_{i-1}
        & \coloneq
        & \inf\left\{\xi \in \mathopen]-\infty, \widebar x^n_i\mathclose[
          \colon \int_\xi^{\widebar x_i} \widebar\rho \leq \ell_n\right\}
        & i \in \interi_-
      \end{array}
      \qquad
      I (\widebar x^n)
      \coloneq
      \left\{ i \in \interi \colon \widebar x^n_i \in \reali \right\}
    \end{equation}
    and
    \begin{eqnarray}
      \label{eq:64}
      \widebar \rho^n_i
      & \coloneq
      & \left\{
        \begin{array}{l@{\qquad}l}
          0
          \hphantom{\frac{1}{\ell_n}
          \int_{\widebar x^n_{i+1}}^{\widebar x^n_{i+2}} \widebar \rho (\xi)\widebar w (\xi)\d\xi}
          & \text{ if }  i \not \in I (\widebar x^n)\,,\; i+1 \in I (\widebar x^n)
          \\[8pt]
          \frac{\ell_n}{\widebar x^n_{i+1}  - \widebar x^n_i }
          & \text{ if } i, i+1
            \in
            I (\widebar x^n)
          \\[8pt]
          0
          & \text{ if }  i \in I (\widebar x^n)\,,\; i+1 \not\in I (\widebar x^n) \,.
        \end{array}
        \right.
      \\
      \label{eq:35}
      \widebar w^n_i
      & \coloneq
      & \left\{
        \begin{array}{l@{\qquad}l}
          \displaystyle
          \frac{1}{\ell_n}
          \int_{\widebar x^n_{i+1}}^{\widebar x^n_{i+2}}
          \widebar \rho (\xi) \, \widebar w (\xi)\d\xi
          \hphantom{0}
          & \text{ if }
            i \not \in I (\widebar x^n)\,,\; i+1 \in I (\widebar x^n)
          \\[12pt]
          \displaystyle
          \frac{1}{\ell_n}
          \int_{\widebar x^n_i}^{\widebar x^n_{i+1}}
          \widebar \rho (\xi) \, \widebar w (\xi)\d\xi
          & \text{ if }
            i, i+1 \in I (\widebar x^n)
          \\[12pt]
          \displaystyle
          \frac{1}{\ell_n}
          \int_{\widebar x^n_{i-1}}^{\widebar x^n_i}
          \widebar \rho (\xi) \, \widebar w (\xi)\d\xi
          & \text{ if }
            i \in I (\widebar x^n)\,,\; i+1 \not\in I (\widebar x^n) \,.
        \end{array}
        \right.
      \\
      \label{eq:75}
      \widebar \rho^n (x)
      & \coloneq
      & \sum_{i, i+1 \in I (\widebar x)}
        \widebar \rho^n_i\;
        \caratt{[\widebar x^n_i , \widebar x^n_{i+1}  [}(x)
      \\
      \label{eq:76}
      \widebar w^n (x)
      & \coloneq
      & \begin{array}[t]{l}
        \displaystyle
        \widebar w^n_{\min I (\widebar x^n)} \;
        \caratt{]-\infty, \widebar x^n_{\min I (\widebar x^n)}  [} (x)
        +
        \sum_{i,i+1 \in I (\widebar x^n)} \widebar w^n_i \;
        \caratt{[\widebar x^n_i, \widebar x^n_{i+1}  [} (x)
        \\[18pt]
        \displaystyle
        +
        \widebar w^n_{\max I (\widebar x^n)} \;
        \caratt{[\widebar x^n_{\max I (\widebar x^n)} , +\infty [} (x) \,.
      \end{array}
    \end{eqnarray}
  \item \label{item:17} Call $[t \mapsto x^n (t)]$ the solution to the
    possibly infinite systems of ordinary differential equations
    \begin{equation}
      \label{eq:23}
      \left\{
        \begin{array}{l@{\qquad}l}
          \dot x^n_i = v (0, \widebar w^n_{i-1})
          & \text{if } i \in I (\widebar x^n)\,,\; i+1\not\in I (\widebar x^n)
          \\
          \dot x^n_i = v\left(\frac{\ell_n}{x^n_{i+1} - x^n_i}, \widebar w^n_i\right)
          & \text{if } i,i+1 \in I (\widebar x^n)
          \\
          x^n_i (0) = \widebar x^n_i
          & \text{if } i \in I (\widebar x^n) \,.
        \end{array}
      \right.
    \end{equation}
  \item \label{item:19} Let
    \begin{eqnarray}
      \label{eq:61}
      \rho^n_i (t)
      & \coloneq
      & \left\{
        \begin{array}{l@{\qquad}l}
          0
          & \text{ if }  i \not \in I (\widebar x^n)\,,\; i+1 \in I (\widebar x^n)
          \\
          \frac{\ell_n}{x^n_{i+1} (t) - x^n_i (t)}
          & \text{ if } i, i+1
            \in
            I (\widebar x^n)
          \\
          0
          & \text{ if }  i \in I (\widebar x^n)\,,\; i+1 \not\in I (\widebar x^n) \,.
        \end{array}
        \right.
      \\
      \label{eq:34}
      \rho^n (t,x)
      & \coloneq
      & \sum_{i, i+1 \in I (\widebar x)}
        \rho^n_i (t)\;
        \caratt{[x^n_i (t), x^n_{i+1} (t) [} (x)\;;
      \\
      \label{eq:17}
      w^n (t,x)
      & \coloneq
      & \begin{array}[t]{l}
        \displaystyle
        \widebar w^n_{\min I (\widebar x^n)} \;
        \caratt{]-\infty, x^n_{\min I (\widebar x^n)} (t) [} (x)
        + \!
        \sum_{i,i+1 \in I (\widebar x^n)} \! \widebar w^n_i \;
        \caratt{[x^n_i (t), x^n_{i+1} (t) [} (x)
        \\[18pt]
        \displaystyle
        +
        \widebar w^n_{\max I (\widebar x^n)} \;
        \caratt{[x^n_{\max I (\widebar x^n)} (t), +\infty [} (x) \,.
      \end{array}
    \end{eqnarray}
  \end{enumerate}
  Then, there exist
  $\rho_\infty \in \L\infty \left(\reali_+ \times \reali;
    [0,1]\right)$ and
  $w_\infty \in \C0 \left(\reali_+; \Lloc1 (\reali;
    \mathcal{W})\right)$ which solve~\eqref{eq:1} with initial datum
  $(\widebar\rho, \widebar w)$ assigned at time $t=0$ in the sense of
  Definition~\ref{def:sol} and there exists
  $v_\infty \in \C0 \left(\reali_+; \Lloc1 (\reali; \reali)\right)$
  such that, up to subsequences,
  \begin{enumerate}[label=\bf(\roman*)]
  \item \label{item:21}
    $\rho^n \underset{n\to +\infty}{\wsto}\rho_{\infty}$ in
    $\L\infty(\reali_+ \times \reali; \reali)$.
  \item \label{item:20} For all $t \in \reali_+$,
    $w^n (t)\underset{n\to +\infty}{\longrightarrow} w_{\infty} (t)$
    in $\Lloc1(\reali; \reali^k)$.
  \item \label{item:23} For all $t \in \reali_+$,
    $v \left(\rho_n (t), w_n (t)\right) \underset{n\to +\infty}{\to}
    v_\infty (t)$ in $\Lloc1 (\reali; \reali)$ and
    $v_\infty = v (\rho_\infty, w_\infty)$ in
    $\L\infty ([0,T]\times \reali; \reali)$.
  \end{enumerate}
  \noindent Moreover, there exists a positive $L$ such that for all
  $t_1,t_2 \in \reali$,
  \begin{equation}
    \label{eq:87}
    \norma{w_\infty (t_1) - w_\infty (t_2)}_{\L1 (\reali; \reali^k)}
    \leq
    L \, \modulo{t_1 - t_2}
    \,,\qquad
    \norma{v_\infty(t_1)- v_\infty(t_2)}_{\L1 (\reali; \reali)}
    \leq
    L \, \modulo{t_1 - t_2} \,.
  \end{equation}
\end{theorem}

\noindent The proof of Theorem~\ref{thm:micro2macro}, deferred
to~\S~\ref{sec:proofs-related-s-1}, collects further relevant
properties of the approximate solutions $(\rho^n,w^n)$, see in
particular the Maximum Principle in Remark~\ref{rem:MaxP}.

When $I(\widebar x^n)$ is bounded below, respectively above, the
function $w^n (t)$ defined by~\eqref{eq:17} is continuous at
$x^i_n (t)$ for $i = \min I (\widebar x^n)$, respectively
$i = \max I (\widebar x^n)$.

Throughout, we convene that whenever $\sup I(\widebar x^n) = +\infty$,
we set $\max I(\widebar x^n) = +\infty$ so that
$[x^n_{\max I (\widebar x^n)} (t), +\infty [ = \emptyset$, and
similarly at $-\infty$.

\begin{remark}
  \label{rem:guardati}
  \rm We stress that~\eqref{eq:23} depends on the arbitrary choice
  that each driver looks \emph{forward}. This is intimately connected
  to our choice of $v$ being monotonically \emph{decreasing}. An
  alternative, though equivalent, microscopic approximation in the
  case of an increasing $v$ can be obtained replacing~\eqref{eq:23}
  with
  \begin{displaymath}
    \left\{
      \begin{array}{l@{\qquad}l}
        \dot x^n_i = v (0, w^n_{i-1})
        & i-1\not\in I (\widebar x^n)\,,\; i \in I (\widebar x^n)
        \\
        \dot x^n_i = v\left(\frac{\ell_n}{x^n_i - x^n_{i-1}}, w^n_i\right)
        & i-1,i \in I (\widebar x^n)
        \\
        x^n_i (0) = \widebar x^n
        & i \in I (\widebar x^n)
      \end{array}
    \right.
  \end{displaymath}
  which corresponds to drivers looking \emph{backwards}, see
  also~\cite{difrancesco2026}. These two cases are connected by means
  of the change of variable $x \to -x$.
\end{remark}

A graphical description of the procedure described in
Theorem~\ref{thm:micro2macro} is provided by the following commuting
diagram:
\begin{displaymath}
  \begin{array}{ccccc}
    &
    & \text{solve~\eqref{eq:1}--\eqref{eq:3}}
    \\
    & (\widebar\rho, \widebar w)
    & \longrightarrow
    & \left(\rho,w\right) (t)
    \\
    \text{fix $n$ and~\eqref{eq:36}--\eqref{eq:35}}
    & \downarrow
    &
    & \uparrow
    & \text{\eqref{eq:34}--\eqref{eq:17} and }n \to  +\infty\,.
    \\
    & \widebar x^n, \widebar w^n
    & \longrightarrow
    & x^n (t), \widebar w^n
    \\
    &
    & \text{solve~\eqref{eq:23}}
  \end{array}
\end{displaymath}

As a further property of the solutions constructed in
Theorem~\ref{thm:micro2macro}, we note that the initial Lipschitz
continuity of the Lagrangian marker is conserved.

\begin{proposition}
  \label{prop:Graziano1}
  Assume that $v$ satisfies~\ref{item:18}.  Fix
  $(\widebar \rho, \widebar w) \in \BV (\reali; [0,1] \times
  \mathcal{W})$ and require that for a suitable $K > 0$
  \begin{equation}
    \label{eq:33}
    \widebar{w} \in \W{1,\infty} (\reali; \mathcal{W})
    \quad \text{ and } \quad
    \norma{\widebar{w}'} \leq K \, \widebar{\rho} \text{ a.e.~in }\reali\,.
  \end{equation}
  Call $(\rho,w)$ the solution to~\eqref{eq:1}--\eqref{eq:3}
  constructed in Theorem~\ref{thm:micro2macro}. Then, for all
  $t \in \reali_+$, a Lipschitz constant for the map
  $x \mapsto w (t,x)$ is $2K$.
\end{proposition}

\noindent The proof is deferred to \S~\ref{sec:proofs-related-s-1}.

\subsection{Entropy Condition and Uniqueness}
\label{sec:entropy-inequalities}

To obtain an entropy inequality satisfied by the solutions constructed
in Theorem~\ref{thm:micro2macro} --- and a corresponding uniqueness
result --- we require the following assumption.

\begin{enumerate}[label=\bf($\mathbf{\Gamma}$)]
\item \label{item:7} Let~\ref{item:18} hold. There exist
  $\widecheck v, \widehat v \in \reali_+$ with
  $\widecheck v < \widehat v$, a convex compact subset
  $\widebar {\mathcal{W}} \subseteq \mathcal{W}$ and functions
  $\widecheck R,\,\widehat R \in \C1(\widebar{\mathcal{W}}; [0,1])$
  such that $v(\widehat R (w),w) = \widecheck v$,
  $v(\widecheck R (w),w) = \widehat v$ for all
  $w \in \widebar {\mathcal{W}}$. Setting
  $\Gamma \coloneq \{\left(\rho,w\right)\in \left[0,1\right]\times
  \widebar{\mathcal{W}} \colon \widecheck R(w)\leq \rho\leq \widehat
  R(w)\}$, $v\in\C1\left(\Gamma; \reali\right)$ and there exists
  $\kappa>0$ such that
  $\partial_{\rho}v\left(\rho,w\right)\leq - \kappa$ for all
  $\left(\rho,w\right)\in \Gamma$.
\end{enumerate}

\noindent Accordingly, we introduce the following condition on the
initial data.

\begin{enumerate}[label=\bf($\widebar{\mathbf{\Gamma}}$)]
\item \label{item:37} Let~\ref{item:7} hold. The initial datum
  $(\widebar\rho, \widebar w) \in \BV (\reali; [0,1] \times
  \mathcal{W})$ is such that for suitable constants
  $\rho_*, \rho^* \in [0,1]$ and compact convex
  $\widebar{\mathcal{W}} \subseteq \mathcal{W}$,
  $(\rho,w) (\reali) \subseteq [\rho_*, \rho^*] \times
  \widebar{\mathcal{W}} \subseteq \Gamma$.
\end{enumerate}

\begin{remark}
  \label{rem:id}
  \rm Under condition~\ref{item:37}, the approximate initial datum
  $(\widebar\rho^n, \widebar w^n)$ as defined
  in~\eqref{eq:75}--\eqref{eq:76}, attains values in $\Gamma$ for all
  $n \in \naturali$. Indeed, $\widebar\rho^n$, respectively
  $\widebar w^n$, is a convex combinations of values in the convex set
  $[\rho_*, \rho^*]$, respectively $\widebar{\mathcal{W}}$. Hence,
  $(\widebar\rho^n, \widebar w^n) (\reali) \subseteq [\rho_*, \rho^*]
  \times \widebar{\mathcal{W}} \subseteq \Gamma$.
\end{remark}

Recall that the functions $(E,F)$ of the (non conserved) variables
$(\rho,w)$ is an entropy - entropy flux pair for the conservative
system~\eqref{eq:1} if
\begin{equation}
  \label{eq:27}
  \begin{array}{rcl}
    \partial_\rho F (\rho, w)
    & =
    & \partial_\rho \left(\rho \, v(\rho, w)\right) \;
      \partial_\rho E(\rho, w)
    \\
    \nabla_w F (\rho, w)
    & =
    & \rho \; \partial_\rho E (\rho, w)\; \nabla_w v(\rho, w)
      + v(\rho, w) \; \nabla_w E(\rho, w) \,.
  \end{array}
\end{equation}
We require that~\eqref{eq:27} is satisfied for any
$\left(\rho,w\right)\in\Gamma$ where~\ref{item:7} holds and
$E,\;F\in\C1\left(\Gamma,\reali\right)$.

Under the assumption~\ref{item:7}, the solutions constructed in
Theorem~\ref{thm:micro2macro} are proved to enjoy further properties,
notably they are entropy admissible as shown by the following result.

\begin{theorem}
  \label{thm:entropy_inequality}
  Let~\ref{item:37} hold. Then, the limit solution
  $(\rho_{\infty},w_{\infty})$ constructed in
  Theorem~\ref{thm:micro2macro} satisfies, for positive $M$ and $L$
  depending only on $\tv (\widebar\rho, \widebar{w})$,
  \begin{gather}
    \label{eq:14}
    \mbox{for all } t \in \reali_+ \qquad
    \rho^n (t) \underset{n\to +\infty}{\longrightarrow} \rho_{\infty} (t)
    \text{ in }  \Lloc1(\reali; \reali)
    \\
    \label{eq:16}
    (\rho_{\infty},w_{\infty})(t,x) \in \Gamma
    \quad
    \text{ for a.e. } (t,x) \in \reali_+ \times \reali
    \\
    \label{eq:83}
    \tv \left( (\rho_\infty,w_\infty) (t) \right) \leq M
    \\
    \label{eq:88}
    \text{for all }t_1, t_2 \in \reali \qquad
    \norma{\rho_\infty (t_2) - \rho_\infty (t_1)}_{\L1 (\reali, \reali)}
    \leq
    L \, \modulo{t_1 - t_2}\,.
  \end{gather}
  Moreover, for any entropy - entropy flux pair
  $(E,F) \in \C1 (\Gamma; \reali^2)$ with
  $\left[\rho\mapsto E\left(\rho,w\right)\right]$ convex,
  \begin{equation}
    \label{eq:entropy_inequality}
    \partial_{t}E\left(\rho_{\infty},w_{\infty}\right)+\partial_{x}F\left(\rho_{\infty},w_{\infty}\right)
    \leq 0
  \end{equation}
  in the sense of distributions.
\end{theorem}

\noindent The proof is deferred to \S~\ref{sec:proofs-related-s-2}.

\begin{remark}
  \rm Remark that Theorem~\ref{thm:entropy_inequality}, in particular
  the entropy inequality~\eqref{eq:entropy_inequality}, does not
  require that the domain $\Gamma$ be bounded away from the vacuum
  states $\rho = 0$.
\end{remark}

Now, by means of the framework of \emph{Standard Riemann Semigroups},
see~\cite[Section~1]{MR4690554} or~\cite[Definition~9.1]{MR1816648},
we provide a full characterization of the solutions constructed in
Theorem~\ref{thm:micro2macro}. In particular, this shows them to be
the \emph{unique} entropy admissible solutions to the Cauchy problem
for~\eqref{eq:1}.

\begin{theorem}
  \label{thm:final_uniqueness}
  Let~\ref{item:7} hold and $v \in \C2 (\Gamma; \reali)$. Assume that
  there exists $\delta>0$ such that $\rho\geq \delta$ for all
  $\left(\rho,w\right)\in\Gamma$. For any $M>0$, define
  \begin{displaymath}
    \mathcal{D}_{M}
    \coloneq
    \left\{
      \left(\rho,w\right)\in \Lloc1\left(\reali,\Gamma\right)
      \colon
      \tv\left(v\left(\rho,w\right)\right) + \tv\left(w\right)\leq M
    \right\} \,.
  \end{displaymath}
  Then, system~\eqref{eq:1} generates a unique Standard Riemann
  Semigroup
  $S \colon \reali_+ \times \mathcal{D}_M \to \mathcal{D}_M$:
  \begin{enumerate}[label=(\arabic*)]
  \item \label{item:10} For all
    $(\widebar\rho, \widebar w) \in \mathcal{D}_M$,
    $t \mapsto S_t (\widebar\rho, \widebar w)$
    solves~\eqref{eq:1}--\eqref{eq:3} in the sense of
    Definition~\ref{def:sol}.
  \item \label{item:11} There exist constants $L,\Lambda \geq 0$ such
    that for all $t,s,x_1,x_2 \in \reali$, with $x_1 < x_2$, and for
    all
    $(\widebar\rho, \widebar w), (\widebar\rho_1, \widebar w_1) \in
    \mathcal{D}_M$
    \begin{eqnarray*}
      \norma{S_{t}(\widebar\rho_1, \widebar w_1)
      -S_{t}(\widebar\rho_2, \widebar w_2)
      }_{\L1 ([x_1+\Lambda t, x_2-\Lambda t]; \reali^2 )}
      & \leq
      & L \; \norma{(\widebar\rho, \widebar w)
        -(\widebar\rho_1, \widebar w_1)
        }_{\L1 ([x_1, x_2]; \reali^2 )}
      \\
      \norma{S_t (\widebar\rho, \widebar w)
      -S_s (\widebar\rho, \widebar w)}_{\L1 (\reali; \reali^2)}
      & \leq
      & L \; \modulo{t-s} \,.
    \end{eqnarray*}
  \item \label{item:24} If
    $(\widebar\rho, \widebar w) \in \mathcal{D}_M$ is piecewise
    constant, for $t>0$ small, the map
    $t \to S_t (\widebar\rho, \widebar w)$ locally coincides with the
    juxtaposition of the Liu solutions to Riemann problems
    for~\eqref{eq:1} centered at the points of jump of
    $(\widebar\rho, \widebar w)$.
  \end{enumerate}

  \noindent Moreover, if~\ref{item:37} holds and
  $(\widebar\rho, \widebar w) \in \mathcal{D}_M$, the map
  $(\rho_\infty, w_\infty)$ constructed in
  Theorem~\ref{thm:micro2macro} is the unique solution
  to~\eqref{eq:1}--\eqref{eq:3} in the sense of
  Definition~\ref{def:sol} that coincides with the semigroup
  trajectory:
  $(\rho_\infty, w_\infty) (t) = S_t (\widebar{\rho}, \widebar{w})$
  for all $t \in \reali_+$.
\end{theorem}

We refer to~\cite[Condition~(E)]{LiuCondition} to select the \emph{Liu
  solution} to the --- non convex --- Riemann problem
for~\eqref{eq:1}. The applicability of this condition to the present
case of large total variation in Temple systems is ensured
by~\cite[Section~1]{MR1787080}, see also~\cite[\S~2.1]{MR1473859}
or\cite[\S~2.1]{MR2095821}.

The proof of Theorem~\ref{thm:final_uniqueness} is deferred to
\S~\ref{sec:proofs-related-s-2}. It relies on the following version
of~\cite[Theorem~1.1]{MR4661213}.

\begin{theorem}[{\cite[Theorem~1.1]{MR4661213}}]
  \label{thm:BressanDeLellis}
  Fix a non empty open set $\Omega \subseteq \reali^n$. Let
  $f \in \C2 (\Omega; \reali^n)$ be such that for all $u \in \Omega$,
  the matrix $Df (u)$ admits $n$ real distinct eigenvalues. Assume
  there exists a semigroup
  $\mathcal{S} \colon \reali_+ \times \mathcal{D} \to \mathcal{D}$
  such that for fixed positive $L, M, \Lambda$
  \begin{enumerate}[label=\bf(S\arabic*)]

  \item \label{item:6}
    $\mathcal{D} \subseteq \left\{ u \in \Lloc1(\reali; \Omega) \colon
      \tv (u) \leq M \right\}$.

  \item \label{item:25} $\mathcal{S}$ is Lipschitz continuous in time,
    i.e., for all $u \in \mathcal{D}$, for all
    $t,\widebar{t} \in \reali_+$
    \begin{displaymath}
      \norma{\mathcal{S}_t u - \mathcal{S}_{\widebar{t}} u}_{\L1 (\reali; \reali^n)}
      \leq
      L \; \modulo{t-\widebar{t}} \,.
    \end{displaymath}

  \item \label{item:26} $\mathcal{S}$ is Lipschitz continuous in the
    initial datum, i.e., for all $u, \widebar{u}\in \mathcal{D}$, for
    all $t \in \reali_+$, for all $a,b \in \reali$ with $a < b$,
    \begin{displaymath}
      \norma{\mathcal{S}_t u - \mathcal{S}_t \widebar{u}}_{\L1 ([a,b];\reali^n)}
      \leq
      L \norma{u - \widebar{u}}_{\L1 ([a-\Lambda t, b+\Lambda t];\reali^n)} \,.
    \end{displaymath}

  \item \label{item:28} For all $\widebar{u}$, for all
    $t \in \reali_+$, for all $a,b \in \reali$ with $a < b$,
    \begin{displaymath}
      \tv\left( \mathcal{S}_t \widebar{u}; [a,b] \right)
      \leq
      L \, \tv\left(\widebar{u}; [a-\Lambda\,t, b+\Lambda\,t]  \right)\,.
    \end{displaymath}

  \item \label{item:27} For all $\widebar{u} \in \mathcal{D}$, the
    trajectory $t \mapsto \mathcal{S}_t \widebar{u}$ is a weak
    solution to the system of conservation laws
    $\partial_t u + \partial_x f (u) = 0$.
  \end{enumerate}
  \noindent Then, for a positive $T$, if
  $U \colon [0,T] \to \mathcal{D}$ satisfies
  \begin{enumerate}[label=\bf(U\arabic*)]
  \item \label{item:29} $U$ is Lipschitz continuous, i.e., for all
    $t,\widebar{t} \in [0,T]$
    \begin{displaymath}
      \norma{U (t) - U (\widebar{t})}_{\L1 (\reali; \reali^n)}
      \leq
      L \; \modulo{t-\widebar{t}} \,.
    \end{displaymath}

  \item \label{item:30} The map $U$ is a weak solution to the system
    of conservation laws $\partial_t u + \partial_x f (u) = 0$.

  \item \label{item:31} If $\mathcal{U}$ is defined, for suitable
    $u^-, u^+ \in \Omega$, $\lambda \in \reali$ and
    $(\tau,\xi) \in \reali_+ \times \reali$, by
    \begin{displaymath}
      \mathcal{U} (t,x)
      \coloneq
      \left\{
        \begin{array}{@{}r@{\quad}r@{\,}c@{\,}l@{}}
          u^-
          & x
          & <
          & \xi+\lambda\, t
          \\
          u^+
          & x
          & >
          & \xi+\lambda \, t
        \end{array}
      \right.
      \text{ and }
      \lim_{r\to 0+} \dfrac{1}{r^2}
      \int_{\tau-r}^{\tau+r} \int_{\xi-r}^{\xi+r}
      \norma{U (t,x) - \mathcal{U} (t-\tau, x)} \d{x} \d{t}
      =0 \,,
    \end{displaymath}
    then $\mathcal{U}$ coincides with a semigroup trajectory:
    $\mathcal{U} (t) = \mathcal{S}_t \mathcal{U} (0)$.
  \end{enumerate}
  \noindent Then, $U$ coincides with a semigroup trajectory:
  $U (t) = \mathcal{S}_t U (0)$.
\end{theorem}

Theorem~\ref{thm:BressanDeLellis} is actually proved
in~\cite{MR4661213}, as it stems out from a careful verification of
the techniques used therein. In particular, the smallness of the total
variation assumed in~\cite{MR4661213} does not play any role once the
existence of the semigroup is established.

\section{Specific Traffic Models}
\label{sec:case-traffic-models}

\subsection{The LWR Model}
\label{subsec:lwr-model}

The standard Lighthill - Whitham~\cite{LighthillWhitham} and
Richards~\cite{Richards} model
\begin{equation}
  \label{eq:53}
  \partial_t \rho + \partial_x \left( \rho \; v (\rho) \right) = 0
\end{equation}
fits in Section~\ref{sec:analytical-result} and, under suitable
assumptions on $v$, all theorems therein apply to the Cauchy problem
for~\eqref{eq:53}. Indeed, the velocity $v$ is independent of $w$ and
defining $R^-(w) = 0$ and $R^+(w) = 1$ shows that
condition~\ref{item:18} is satisfied, as soon as $v$ is strictly
decreasing. Thus, Theorem~\ref{thm:micro2macro} can be applied
to~\eqref{eq:53}. However, the analytical techniques developed in
Section~\ref{sec:analytical-result} may take advantage of the fact
that $v$ does not depend on $w$, providing the same results but under
weaker conditions. Indeed, we only assume:

\begin{enumerate}[label=\bf(LWR)]
\item \label{item:22} Fix $V_{\max} > 0$.
  $v \in \C{0,1}([0,1]; [0,V_{\max}])$ is weakly decreasing,
\end{enumerate}

\noindent Note that in~\ref{item:22} no strict monotonicity is
required, neither is vacuum excluded.

\begin{theorem}
  \label{thm:LWR}
  Let~\ref{item:22} hold. Fix $\widebar\rho \in \BV (\reali;
  [0,1])$. With the notation~\eqref{eq:61}--\eqref{eq:34}, we have the
  convergence, for all $t \in \reali_+$, of the full sequence
  $\rho^n (t)$ to $\rho_{\infty}(t)$ in $\Lloc1(\reali; [0,1])$ and
  $\rho_\infty$ is the unique {Kru\v zkov}
  solution~\cite[Definition~1]{Kruzkov1970}
  to~\eqref{eq:53}--\eqref{eq:3}.
\end{theorem}

\noindent The proof of Theorem~\ref{thm:LWR} is deferred to
\S~\ref{sec:proofs-relat-sect}.

Theorem~\ref{thm:LWR} extends the results in~\cite{MR3356989,
  MR3721873}. First, from a $\C1$ decreasing (strictly decreasing
in~\cite{MR3356989}) speed law to a Lipschitz continuous, weakly
decreasing speed law. Second, from $\L1 \cap \BV$ initial data, as
considered also in~\cite{difrancesco2026}, to general $\BV$ initial
data. We note that a Lipschitz continuous velocity is also considered
in~\cite{MR3845580}, though without allowing for vacuum states.

\subsection{The Aw - Rascle - Zhang Model}
\label{sec:aw-rascle-zhang}

We consider the Aw - Rascle~\cite{MR1750085} and
Zhang~\cite{Zhang2002} model
\begin{equation}
  \label{eq:52}
  \left\{
    \begin{array}{@{}l}
      \partial_t \rho + \partial_x (\rho \, v) = 0
      \\
      \partial_t\left( v + p (\rho) \right)
      +
      v \, \partial_x \left( v + p (\rho) \right) = 0
    \end{array}
  \right.
\end{equation}
under the assumption
\begin{enumerate}[label=\bf(ARZ)]
\item \label{item:1} $p \in \C{0,1} ([0, 1]; \reali_+)$ is strictly
  increasing and $p (0) = 0$.
\end{enumerate}

\noindent In the original presentation~\cite[Section~2]{MR1750085},
stronger conditions are required, see~\cite[Formula~(2.1) and
Formula~(2.3)]{MR1750085}: there $p$ is assumed \emph{``smooth''} and
needs to satisfy
\begin{equation}
  \label{eq:67}
  p (\rho) \sim \rho^\gamma \text{ near } \rho=0 \text{ for a }
  \gamma>0
  \text{ and for all }
  \rho >0,  \quad \rho \, p'' (\rho) + 2\, p' (\rho) >0
\end{equation}
which is significantly stronger than our assumption~\ref{item:1}. In
particular, here we do not require any convexity assumption.

\begin{theorem}
  \label{thm:ARZ}
  Let~\ref{item:1} hold. Choose
  $\widecheck{w}, \widehat{w} \in \reali$ and set
  \begin{gather}
    \label{eq:56}
    p (1) \geq \widehat{w} \geq \widecheck{w} > 0 \,.
    \\
    \label{eq:54}
    v (\rho, w) \coloneq \max \left\{w-p (\rho), 0\right\} \,.
  \end{gather}
  Then,
  \begin{enumerate}[label=\bf(ARZ\arabic*)]

  \item \label{item:33} Theorem~\ref{thm:micro2macro} applies
    to~\eqref{eq:1}--\eqref{eq:54}.

  \item \label{item:34} Systems~\eqref{eq:52}
    and~\eqref{eq:2}--\eqref{eq:54}, in their natural conserved forms
    in the sense of Theorem~\ref{thm:w4ever}, are equivalent through
    $v = w- p (\rho)$ as long as $v \geq 0$ or $w-p (\rho) \geq 0$.

  \item \label{item:36} For $\widecheck{v}, \widehat{v} \in \reali$
    with $\widehat{v} > \widecheck{v} >0$ and
    $\widehat{v} < \widecheck{w}$, condition~\ref{item:7} is satisfied
    setting
    \begin{equation}
      \label{eq:8}
      \Gamma
      \coloneq
      \left\{
        (\rho,w) \colon
        w \in [\widecheck{w}, \widehat{w}] \,, \quad
        w - p (\rho) \in [\widecheck{v}, \widehat{v}]
      \right\}
    \end{equation}
    and the uniqueness Theorem~\ref{thm:final_uniqueness} applies
    to~\eqref{eq:1}--\eqref{eq:54}--\eqref{eq:3}, so that under
    condition~\ref{item:37} the solution constructed in
    Theorem~\ref{thm:micro2macro} is unique.
  \end{enumerate}
\end{theorem}

\noindent The proof is deferred to \S~\ref{sec:proofs-relat-sect},
Note that in $\Gamma$, as defined in~\eqref{eq:8}, the equivalence
in~\ref{item:34} between~\eqref{eq:52} and~\eqref{eq:2}--\eqref{eq:54}
applies.

The results in Section~\ref{sec:analytical-result} thus ensure the
existence of weak entropy solutions to (the natural conserved form
of)~\eqref{eq:52}, that was already obtained under stronger regularity
conditions on $p$, as we detail below. We stress that here we also
ensure the \emph{uniqueness} of the micro-to-macro limit yielding
solutions to the Aw - Rascle - Zhang system.

More precisely, we extend the existence of the micro-to-macro
limit~\cite[Theorem~3.2]{MR3562902} from the case $p \in \C2$ to the
case $p$ Lipschitz continuous, from compactly supported initial data
to data with possibly infinite total mass and, under
condition~\ref{item:37}, we also ensure that the limit is an entropy
solution.

Theorem~\ref{thm:micro2macro} ensures the existence of weak solutions
to the Aw - Rascle - Zhang model~\eqref{eq:52} also in the presence of
vacuum, extending~\cite[Theorem~1.1]{MR2405850} from~\eqref{eq:67}
to~\ref{item:1}.

A further existence result for~\eqref{eq:52}, possibly with an
unilateral constraint, is proved in~\cite{MR3460622} under the
requirement that
$p \in \C0 (\reali_+; \reali_+) \cap \C2 (\mathopen]0,
+\infty\mathclose[; \reali_+)$ and satisfies~\eqref{eq:67},
see~\cite[Formula~(2.1)]{MR3460622}.

The case of a vector valued Lagrangian marker in the Aw - Rascle -
Zhang model is considered in~\cite{MR2049028}, which centers on
\begin{equation}
  \label{eq:57}
  \left\{
    \begin{array}{l}
      \partial_t \rho + \partial_x (\rho \, v) = 0
      \\
      \partial_t (\rho\, \tilde w)
      + \partial_x (\rho \, v \, \tilde w) = 0
      \\
      \partial_t (\rho\, a)
      + \partial_x (\rho \, v \, a) = 0
    \end{array}
  \right.
  \qquad v = \tilde w - a \, p (1/\rho) \,,
\end{equation}
see~\cite[Formula~(2.1)]{MR2049028}. There, this system is studied
using its Lagrangian formulation, so that vacuum is therein \emph{a
  priori} excluded. Setting $w = [\tilde w \quad a]^\intercal$ allows
to apply Theorem~\ref{thm:micro2macro} also to~\eqref{eq:57},
extending the existence result in~\cite[(i) Theorem in~4.2]{MR2049028}
to the case of a merely Lipschitz continuous pressure and with initial
data possibly attaining also the vacuum state. Moreover, the present
convergence results~\ref{item:21}, \ref{item:20} and~\ref{item:23} in
Theorem~\ref{thm:micro2macro} hold without resorting to measure valued
solutions as in~\cite[Theorem~4.2]{MR2049028}.

\subsection{The GARZ - GSOM Model}
\label{sec:garz-gsom-model}

As anticipated in the Introduction, system~\eqref{eq:2}, in the case
of a scalar Lagrangian marker, is often referred to as GARZ (for
Generalized Aw - Rascle - Zhang)~\cite{MR3231191,
  fan2017collapsedgeneralizedawrasclezhangmodel} or as GSOM (for
Generalized Second Order Model)~\cite{Lebacque2007GenericSO} and
typically studied in the conservative form~\eqref{eq:1}, see for
instance~\cite{MR4362553}. Typically, see~\cite[Section~2]{MR4362553},
it is assumed that $\mathcal{W} = [w_{\min}, w_{\max}]$ for fixed
$w_{\max} > w_{\min} > 0$ while the speed law is required to satisfy
\begin{equation}
  \label{eq:68}
  v \in \C2 ([0,1] \times \mathcal{W}; \reali_+)
  \text{ is such that }
  \begin{array}{l}
    v (1, w) = 0 \,,\quad
    v (0,w) = w \,;
    \\
    \partial_\rho v (\rho, w) < 0 \,,\quad
    \partial_w v (\rho, w)>0 \,;
    \\
    \partial^2_{\rho\rho} \left(\rho\, v (\rho, w)\right) < 0\,.
  \end{array}
\end{equation}
Here, apart from passing to a vector valued $w$, we require only
\begin{enumerate}[label=\bf(GARZ)]
\item \label{item:2} $v$ satisfies~\ref{item:18}.
\end{enumerate}
Applying Theorem~\ref{thm:micro2macro} we obtain the existence of the
micro-to-macro limit without any need to avoid vacuum and requiring
the initial data to be merely in
$\BV (\reali; [0,1]\times \mathcal{W})$.

An existence and uniqueness result related to the GARZ~-~GSOM model is
obtained in~\cite{marconispinolo2025} in the case $\mathcal{W}$ being
a real interval, $v \in \C2 ([0,1]\times\mathcal{W}; \reali)$,
$\partial_\rho v \leq 0$, $\partial_w v \geq 0$ and under strong
regularity conditions on the initial datum $\widebar w$ ---
essentially meaning that $\widebar w$ is of class $\C{1,1}$ in the
Lagrangian coordinates. The relevance of present uniqueness provided
in Theorem~\ref{thm:final_uniqueness} stems from the low regularity
required on $\widebar w$, albeit vacuum needs to be excluded.

The initial boundary value problem for the GARZ~-~GSOM model is
considered in~\cite{MR4582135}, All these results do not exclude
vacuum and do not rely on the micro-to-macro limit.

\subsection{The 2-Phase Model}
\label{sec:2-phase-model}

The low regularity required by Theorem~\ref{thm:micro2macro} allows to
comprehend within the present setting also the 2-Phase models
presented in~\cite{MR2765651, MR2678055}. The one in~\cite{MR2678055}
corresponds to~\eqref{eq:2} with a Lipschitz continuous speed law
\begin{equation}
  \label{eq:69}
  v (\rho,w) \coloneq \min\left\{V_{\max}, w\, \psi (\rho)\right\} \,.
\end{equation}
Here, the constant $V_{\max}$ is the maximal possible speed, $\psi$
describes how drivers adjust their speed according to the traffic
density they are experimenting and the Lagrangian marker $w$ is a
velocity identifying the different drivers' classes.

The region where $v (\rho,w) = V_{\max}$ is termed the \emph{free}
phase, while the region where $v (\rho,w) = w \, \psi (\rho)$ is the
\emph{congested} phase. The construction in
Section~\ref{sec:analytical-result} allows us to consider the
model~\eqref{eq:1}--\eqref{eq:69} under the assumption
\begin{enumerate}[label=\bf(2Ph)]
\item \label{item:3} $\psi \in \C{0,1} ([0,1]; [0,1])$ is Lipschitz
  continuous and strictly decreasing;
  $\mathcal{W} = [\check{w}, \hat{w}]$, with
  $\hat{w} > \check{w} > V_{\max}$.
\end{enumerate}

\noindent The model~\eqref{eq:1}--\eqref{eq:69} has been considered in
a variety of situations, ranging from the initial boundary value
problem~\cite{MR3657114}, the Cauchy problem at a
junction~\cite{MR3668358, MR4080506} as well as from a numerical
perspective~\cite{MR3674095}. In these works, the standard
assumptions, clearly more restrictive than~\ref{item:3}, are:
\begin{equation}
  \label{eq:70}
  \begin{array}{c}
    \mathcal{W} = [\check{w}, \hat{w}]
    \mbox{ with }
    \hat{w} > \check{w} > V_{\max}
    \\
    \psi \in \C2 ([0,1]; [0,1])\,,\quad
    \psi (0) = 1\,,\quad
    \psi (R) = 0, \,\quad
    \psi' \leq 0 \,,\quad
    \frac{\d{}^2\;}{\d\rho^2} \left(\rho\, \psi (\rho)\right) \leq 0 \,.
  \end{array}
\end{equation}

\begin{lemma}
  \label{lem:2Ph}
  Let $\mathcal{W} = [\check{w}, \hat{w}]$, with
  $\hat{w} > \check{w} > V_{\max}$ and assume that~\ref{item:3}
  holds. Then, $v$ as defined in~\eqref{eq:69} satisfies~\ref{item:18}
  and Theorem~\ref{thm:micro2macro} applies
  to~\eqref{eq:1}--\eqref{eq:69}.
\end{lemma}

\noindent The proof of Lemma~\ref{lem:2Ph} is immediate and hence
omitted.

We remark~\ref{item:3} does not require any convexity assumption on
the map $\rho \mapsto \rho \, v (\rho,w)$. Hence, the application of
Theorem~\ref{thm:micro2macro} yields the existence of solution to all
Cauchy problems for~\eqref{eq:1}--\eqref{eq:69} with initial
datum~\eqref{eq:3}. This unifies the treatment
of~\eqref{eq:1}--\eqref{eq:69} as introduced in~\cite{MR2678055} with
the analogous model~\cite{MR2765651}, see~\cite[Proposition~3.1 and
Proposition~3.2]{MR3674095} for a discussion of the differences
between the models.

The present results ensure the uniqueness of the micro-to-macro-limit,
and hence of the weak entropy solution to~\eqref{eq:1}--\eqref{eq:69},
as soon as the initial datum is confined to the congested case, i.e.,
as soon as~\ref{item:37} holds. This limitation is mainly due to the
nature of~\eqref{eq:1}--\eqref{eq:69}: its lack of hyperbolicity in
the free phase currently prevents both the use of entropy inequalities
and our use of~\cite[Theorem~1.1]{MR4661213}.

We remark that the analytical framework based on
Theorem~\ref{thm:micro2macro} allows to prove the existence of
solutions, as well as their being a limit of microscopic
approximations, also in a natural extension
of~\eqref{eq:1}--\eqref{eq:69}. Indeed, define
\begin{equation}
  \label{eq:7}
  v (\rho,w) \coloneq \min \left\{ V (\rho),\, w \, \psi (\rho) \right\}
\end{equation}
under the assumption
\begin{enumerate}[label={\bf(v2Ph)}]
\item \label{item:8} Assumption~\ref{item:3} holds and
  $V \in \C{0,1} ([0,1]; [0, V_{\max}])$ is strictly decreasing.
\end{enumerate}

\begin{lemma}
  \label{lem:2PhNew}
  Let $\mathcal{W} = [\check{w}, \hat{w}]$, with
  $\hat{w} > \check{w} > V_{\max}$ and assume that~\ref{item:8}
  hold. Then, $v$ as defined in~\eqref{eq:7} satisfies~\ref{item:18}
  and Theorem~\ref{thm:micro2macro} applies
  to~\eqref{eq:1}--\eqref{eq:7}.
\end{lemma}

\noindent The proof is straightforward, simply define
$R^- (w) \coloneq 0$ and $R^+ (w) \coloneq 1$ for all
$w \in \mathcal{W}$.


\subsection{Further Applications}
\label{sec:further-applications}

\paragraph{Multicomponent Chromatography}
The well known multicomponent chromatography system
\begin{equation}
  \label{eq:15}
  \partial_t u + \partial_x \left( v (u) \, u \right) = 0
  \quad \mbox{ where }\quad
  v (u) \coloneq \frac{1}{1+\sum\nolimits_{j=1}^n u_j} \,,
\end{equation}
see~\cite[Section~3]{zbMATH06073495}
and~\cite[Section~5.4]{MR1816648}, up to a linear change in the
independent variables, can be addressed through the results in
Section~\ref{sec:analytical-result} setting $\rho = \sum_{i=1}^n u_i$
and $w_j = u_j / \rho$ for $j \in \{1, \ldots n\}$. Indeed, setting
$k= n-1$, \eqref{eq:15} takes the form
\begin{displaymath}
  \left\{
    \begin{array}{l}
      \partial_t \rho + \partial_x \left( v (\rho) \, \rho \right) =0
      \\
      \partial_t (\rho \, w_i) + \partial_x \left( v (\rho) \,  \rho \, w_i \right) = 0
      \quad i \in \{1, \ldots, k\}
    \end{array}
  \right.
  \quad \mbox{ where }\quad
  v (\rho) = \dfrac{1}{1+\rho}
\end{displaymath}
where, with the notation of Section~\ref{sec:analytical-result},
$\mathcal{W} = \left\{ w \in [0,1]^k \colon \sum_{i=1}^k w_i
  \leq 1 \right\}$.  Clearly, $\partial_\rho v (\rho,w) <0$. Thus, the
results in Section~2 provide an alternative method to prove the
existence of weak entropy solutions to the Cauchy problem
for~\eqref{eq:15} with data in $\BV (\reali; [0,1] \times\mathcal{W})$
also comprising vacuum and getting the Lipschitz continuity in time of
the solutions, see also~\cite[Theorem~3.1]{zbMATH06073495}.

\paragraph{LWR with $n$ populations.} Consider an heterogeneous
population of vehicles consisting of $n$ different species with
densities $\rho_1, \ldots, \rho_n$. A natural extension of the LWR
model~\eqref{eq:53}, preserving the no - overtaking constraint, is
\begin{equation}
  \label{eq:71}
  \partial_t \rho_j
  +
  \partial_x \left( \rho_j \, v (\rho_1, \ldots, \rho_n) \right) = 0
  \qquad j \in \{1, \ldots, n\} \,.
\end{equation}
Setting $k=n-1$, $\rho = \sum_{j=1}^n \rho_j$ and $w_j = \rho_j/\rho$
for $j \in \{1, \ldots, k\}$, we obtain~\eqref{eq:2} and, in
conservative form, \eqref{eq:1}. The ordinary differential
equation~\eqref{eq:23} becomes a follow-the-leader model for
$k$-populations and Theorem~\ref{thm:micro2macro} ensures the
convergence of the the micro-to-macro limit, as well as the existence
and uniqueness of a weak entropy solution to the Cauchy problem
for~\eqref{eq:71}.


\section{Analytical Proofs}
\label{sec:technical-details}

\subsection{Proofs Related to \S~\ref{sec:choice-cons-form}}
\label{sec:proofs-related-s}

\begin{proofof}{Theorem~\ref{thm:w4ever}}
  Choose $w \in \mathcal{W}$,
  $\widebar{\rho} \in \mathopen ]\max\{ R^- (w), 0 \}, R^+
  (w)\mathclose[$ and $\rho \in [0,1] \setminus
  \{\widebar{\rho}\}$. Since $w = $ constant is a shock curve, the
  Rankine - Hugoniot conditions applied to the jumps
  $\left(0,w\right)$ to $(\rho,w)$; $(\rho,w)$ to
  $(\widebar{\rho}, w)$ and $\left(0,w\right)$ to
  $\left(\widebar{\rho},w\right)$ yield
  \begin{eqnarray}
    \label{eq:47}
    P (\rho,w) - P (0,w)
    & =
    & v (\rho,w)
      \left( Q (\rho,w) - Q (0,w) \right) \,;
    \\
    \nonumber
    P (\widebar{\rho},w) - P (\rho,w)
    & =
    & \dfrac{\widebar{\rho} \, v (\widebar{\rho},w) - \rho \, v (\rho,w)}{\widebar{\rho}-\rho}
      \left( Q (\widebar{\rho},w) - Q (\rho,w) \right) \,;
    \\
    \nonumber
    P (0,w) - P (\widebar{\rho},w)
    & =
    & v (\widebar{\rho}, w)
      \left( Q (0,w) - Q (\widebar{\rho},w) \right) \,.
  \end{eqnarray}
  Adding term by term the expressions above, thanks to
  $v (\rho,w) \neq v (\widebar{\rho},w)$, we get
  \begin{displaymath}
    Q (\rho,w)
    =
    \dfrac{\widebar{\rho} - \rho}{\widebar{\rho}} \; Q(0 ,w)
    +
    \dfrac{\rho}{\widebar{\rho}} \;
    Q\left( \widebar{\rho} ,w \right)
    =
    Q(0 ,w)
    +
    \dfrac{\rho}{\widebar{\rho}} \;
    \left( Q\left( \widebar{\rho} ,w \right) - Q (0,w) \right)
  \end{displaymath}
  showing that $[\rho \mapsto Q (\rho,w)]$ is linear (affine) in
  $\rho$, so that we can write
  \begin{equation}
    \label{eq:49}
    Q (\rho,w) = A (w) \, \rho + B (w)
    \quad \text{ where } \quad
    \begin{array}{rcl}
      A (w)
      & =
      & \left( Q\left( \widebar{\rho} ,w \right) - Q (0,w) \right)/\widebar{\rho}
      \\
      B (w)
      & =
      & Q (0,w)
    \end{array}
  \end{equation}
  and, by~\eqref{eq:47},
  \begin{equation}
    \label{eq:48}
    P (\rho,w)
    =
    A (w) \, \rho \, v (\rho,w) + P (0,w) \,.
  \end{equation}
  Fix an arbitrary
  $\widebar{v} \in \mathopen]0, \min_{w\in \mathcal{W}} v (0,w)
  \mathclose[$. By~\ref{item:18}, there exists a unique map
  $R \colon \mathcal{W} \to [0,1]$ such that
  $v\left( R (w),w \right) = \widebar{v}$.

  For any $w_1,w_2 \in \mathcal{W}$, the Rankine - Hugoniot conditions
  along the contact discontinuity between $\left( R (w_1),w_1\right)$
  and $\left( R (w_2), w_2\right)$ yield
  \begin{displaymath}
    \left(
      Q\left( R (w_1),w_1\right) - Q \left( R (w_2),w_2\right)
    \right)
    \widebar{v}
    =
    P\left( R (w_1),w_1\right) - P \left( R (w_2),w_2\right)
  \end{displaymath}
  Insert~\eqref{eq:49} and~\eqref{eq:48} in the latter expression to
  obtain:
  \begin{displaymath}
    \left( B (w_1) - B (w_2)\right) \widebar{v}
    =
    P (0,w_1) - P (0,w_2) \,.
  \end{displaymath}
  Since the latter equality applies for (at least) two different
  values of $\widebar{v}$, we get that both $B$ and $P$ are constant,
  completing the proof.
\end{proofof}

\subsection{Proofs Related to \S~\ref{sec:micro-macro-limit}}
\label{sec:proofs-related-s-1}

Below we use the definition
\begin{displaymath}
  \sgn (\xi)
  \coloneq
  \left\{
    \begin{array}{r@{\qquad}r@{\,}c@{\,}l}
      +1
      & \xi
      & >
      & 0 \,;
      \\
      0
      & \xi
      & =
      & 0 \,;
      \\
      -1
      & \xi
      & <
      & 0 \,.
    \end{array}
  \right.
\end{displaymath}

\begin{lemma}
  \label{lem:GRAZIANO}
  Fix a set $I \subseteq \interi$ of consecutive indexes and maps
  $\{u_i \in \C{0,1} (\reali_+; \reali) \colon i \in I\}$. Under the
  assumptions:
  \begin{enumerate}[label=\bf(\roman*)]
  \item \label{item:12} There exists a positive $L$ such that
    $\sup_{i \in I} \norma{\dot u_i}_{\L\infty (\reali_+; \reali)}
    \leq L$.

  \item \label{item:13}
    $\sum_{i,i+1\in I} \modulo{u_{i+1} (0) - u_i (0)} < +\infty$.

  \item \label{item:14} For a.e.~$t \in \reali_+$ and whenever
    $i, i+1 \in I$,
    $\sgn \left( u_{i+1} (t) - u_i (t) \right)\dot u_i (t) =
    \modulo{\dot u_i (t)}$.
  \end{enumerate}
  \noindent Then, for all $t \in \reali_+$,
  \begin{equation}
    \label{eq:30}
    \sum_{i,i+1\in I} \modulo{u_{i+1} (t) - u_i (t)} \leq
    \sum_{i,i+1\in I} \modulo{u_{i+1} (0) - u_i (0)}
    + L \, t \,.
  \end{equation}
  Moreover, if
  \begin{equation}
    \label{eq:42}
    \begin{array}{ll@{\quad\text{ and }\quad}l}
      \text{either }
      & \sup I = +\infty
      & \lim_{i\to +\infty} \int_0^t \modulo{\dot u_i (\tau)} \d\tau = 0
        \text{ for all }t \in \reali_+
      \\
      \text{or }
      & \sup I < +\infty
      & \dot u_{\max I} (t) = 0 \text{ for a.e. }t \in \reali_+
    \end{array}
  \end{equation}
  then, for all $t \in \reali_+$,
  \begin{gather}
    \label{eq:41}
    \sum_{i,i+1\in I} \modulo{u_{i+1} (t) - u_i (t)}
    \leq
    \sum_{i,i+1\in I} \modulo{u_{i+1} (0) - u_i (0)} \,;
    \\
    \label{eq:37}
    \text{for all }j \in I
    \qquad
    \inf_{i \in  I} u_i (0)
    \leq
    u_j (t)
    \leq
    \sup_{i \in  I} u_i (0) \,.
  \end{gather}
\end{lemma}

\begin{proofof}{Lemma~\ref{lem:GRAZIANO}}
  We consider the case $I = \interi$, the case of $I$ being bounded
  (above, below or both) is simpler.

  Fix an arbitrary $N \in \naturali \setminus \{0\}$ and define
  $p (t) \coloneq \sum_{i=-N}^N \modulo{u_{i+1} (t) - u_i
    (t)}$. By~\cite[Theorem~2.1.11]{MR1014685}, for
  a.e.~$t \in \reali_+$ and using~\ref{item:14},
  \begin{flalign*}
    \dot p (t)
    & =
      \sum_{i=-N}^N \sgn\left( u_{i+1} (t) - u_i (t) \right)
      \left( \dot u_{i+1} (t) - \dot u_i (t) \right)
    \\
    & =
      \sum_{i=-N+1}^{N+1} \sgn\left( u_i (t) - u_{i-1} (t) \right)
      \dot u_i (t)
      -
      \sum_{i=-N}^N \sgn\left( u_{i+1} (t) - u_i (t) \right)
      \dot u_i (t)
    \\
    & =
      \sum_{i=-N+1}^N \left( \sgn\left( u_i (t) - u_{i-1} (t) \right)
      \dot u_i (t) - \modulo{\dot u_i (t)} \right)
    & [\text{By~\ref{item:14}}]
    \\
    & \quad
      + \sgn\left( u_{N+1} (t) - u_N (t) \right) \dot u_{N+1} (t)
      - \modulo{\dot u_{-N}(t)}
    \\
    & \leq
      \modulo{\dot u_{N+1} (t)} \,.
  \end{flalign*}
  By the Fundamental Theorem of Calculus,
  $p (t) \leq p (0) + \int_0^t \modulo{\dot u_{N+1} (\tau)} \d\tau$
  or, equivalently,
  \begin{equation}
    \label{eq:29}
    \sum_{i=-N}^N \modulo{u_{i+1} (t) - u_i (t)}
    \leq
    \sum_{i=-N}^N \modulo{u_{i+1} (0) - u_i (0)}
    + \int_0^t \modulo{\dot u_{N+1} (\tau)} \d\tau \,.
  \end{equation}
  On the one hand, by~\ref{item:12} the inequality~\eqref{eq:29}
  implies that
  \begin{displaymath}
    \sum_{i=-N}^N \modulo{u_{i+1} (t) - u_i (t)}
    \leq
    \sum_{i=-N}^N \modulo{u_{i+1} (0) - u_i (0)}
    + L\, t
  \end{displaymath}
  and in the limit $N \to +\infty$, we obtain~\eqref{eq:30}. On the
  other hand, if~\eqref{eq:42} holds, passing to the limit
  $N \to +\infty$ in~\eqref{eq:29} yields~\eqref{eq:41}.

  To prove~\eqref{eq:37}, for any $N \in \naturali \setminus \{0\}$,
  introduce the Lipschitz continuous function
  \begin{equation}
    \label{eq:62}
    p_N (t)
    \coloneq
    \max\left\{ u_i (t) \colon i \in \{-N, \ldots, N\} \right\}
  \end{equation}
  and choose in what follows a positive $t$ such that~\ref{item:14}
  holds, $p_N$ and $u_i$ for $i \in \{-N, \ldots, N\}$ are all
  differentiable at $t$. For each $N$ and any such $t$
  \begin{equation}
    \label{eq:72}
    i_*
    \coloneq
    \max\left\{
      i \in \{-N, \ldots, N\}
      \colon u_i (t) = p_N (t)
    \right\} \,.
  \end{equation}
  For $h \in \mathopen]-t, 0\mathclose[$, we have
  \begin{flalign*}
    \dfrac{p_{N} (t+h) - p_{N} (t)}{h}
    & =
      \dfrac{p_{N} (t+h) - u_{i_*} (t)}{h}
    & [\text{By~\eqref{eq:72}}]
    \\
    & \leq
      \dfrac{u_{i_*} (t+h) - u_{i_*} (t)}{h}
    & [\text{By~\eqref{eq:72} and since }h < 0]
    \\
    & \underset{h \to 0-}{\longrightarrow}
      \dot u_{i_*} (t) \,.
  \end{flalign*}
  If $i_* < N$, then by the choice~\eqref{eq:72}
  $u_{i_*+1} (t) < u_{i_*} (t)$, so that by~\ref{item:14},
  $\dot u_{i_*} (t) \leq 0 \leq \modulo{\dot u_N (t)}$. On the other
  hand, if $i_* = N$, then clearly
  $\dot u_{i_*} (t) \leq \modulo{\dot u_{N} (t)}$. In both cases, we
  obtain that for a.e.~$t$,
  $\dot p_N (t) \leq \modulo{\dot u_{N} (t)}$. By the Fundamental
  Theorem of Calculus,
  $p_N (t) \leq p_N (0) + \int_0^t \modulo{\dot u_N (\tau)} \d\tau$
  for all $t \geq 0$. In the limit $N \to +\infty$, we obtain the
  inequality on the right in~\eqref{eq:37}. The other inequality is
  entirely analogous.
\end{proofof}

\begin{lemma}
  \label{lem:ancoraGraziano}
  Fix a set $I \subseteq \interi$ of consecutive indexes. Introduce
  functions $\{x_i \in \C{0,1} (\reali_+; \reali) \colon i \in I\}$
  and
  $\{u_i \in \C{0,1} (\reali_+; \reali) \colon i\in I\lor i+1\in I\}$
  such that
  \begin{enumerate}[label=\bf(\roman*)]
  \item \label{item:150} If $\inf I> -\infty$,
    $u_{\strut\inf I - 1}\equiv$ constant. If $\sup I< +\infty$ then
    $u_{\strut \sup I }\equiv$ constant.
  \item \label{item:15} There exists a positive $\ell$ such that for
    all $t \in \reali_+$ and all $i, i+1 \in I$,
    $x_{i+1} (t) - x_i (t) \geq \ell$.
  \item \label{item:16} There exists a positive $M$ such that for
    a.e.~$t \in \reali_+$
    \begin{displaymath}
      \sum_{i, i+1 \in I}
      \modulo{\dot u_i (t)} \left( x_{i+1} (t) - x_i (t) \right)
      \leq
      M,\quad
      \sum_{i+1
        \in I}
      \modulo{u_{i+1} (t) - u_{i} (t)}\; \modulo{\dot x_{i+1} (t)}
      \leq
      M.
    \end{displaymath}
  \end{enumerate}
  Then, defining
  \begin{equation}
    \label{eq:13}
    u (t,x)
    \coloneq
    \sum_{i \in I\lor i+1\in I} u_i (t) \;\caratt{]x_i (t), x_{i+1} (t)[}
    (x),
  \end{equation}
  where it is understood that $x_{\strut \sup I +1}(t)=+\infty$ if
  $\sup I< +\infty$ and $x_{\strut \inf I -1}(t)=-\infty$ if
  $\inf I> -\infty$, for all $t,s \in \reali_+$ we have
  \begin{equation}
    \label{eq:80}
    \int_{\reali} \modulo{u (t,x) - u (s,x)} \d{x}
    \leq 2 \, M \, \modulo{t - s} \,.
  \end{equation}
\end{lemma}

\begin{proofof}{Lemma~\ref{lem:ancoraGraziano}}
  If $I$ is bounded above, set
  $u_i (t) \coloneq u_{\strut\sup I }(t)=\text{const.}$ for all
  $t \in \reali_+$ and all $i \in \interi$ with $i > \sup
  I$. Moreover, define
  $x_i (t) \coloneq x_{\sup I} (t) + (i-\sup I) \ell$ for
  $i > \sup I$.  Act similarly if $I$ is bounded below. We thus
  consider the case $I = \interi$. Note that, with this modification,
  both~\ref{item:15} and~\ref{item:16} remain unaltered, as well as
  the map $u$ in~\eqref{eq:13}.

  Fix arbitrary $a,b \in \reali$ and $s \geq 0$. Define for $t \geq s$
  the Lipschitz continuous function
  \begin{displaymath}
    g (t) = \int_a^b \modulo{u (t,x) - u (s,x)} \d{x} \,.
  \end{displaymath}
  We aim at bounds on the right upper Dini derivative of $g$
  \begin{displaymath}
    D^+ g (t)
    \coloneq
    \limsup_{h\to 0+}
    \frac{1}{h} \left( g (t+h) - g (t) \right)
  \end{displaymath}
  which is defined for all $t \in \reali_+$ and coincides for a.e.~$t$
  with $\dot g (t)$. Then,
  \begin{eqnarray}
    \nonumber
    g (t+h) - g (t)
    & =
    & \int_a^b \modulo{u (t+h,x) - u (s,x)} \d{x}
      -
      \int_a^b \modulo{u (t,x) - u (s,x)} \d{x}
    \\
    \nonumber
    & \leq
    & \int_a^b \modulo{u (t+h,x) - u (t,x)} \d{x}
    \\
    \nonumber
    & =
    & \int_a^b
      \modulo{
      \sum_{i \in \interi} u_i (t+h) \;\caratt{[x_i (t+h), x_{i+1} (t+h)[} (x)
      -
      \sum_{i \in \interi} u_i (t) \;\caratt{[x_i (t), x_{i+1} (t)[} (x)
      } \d{x}
    \\
    \label{eq:63}
    & \leq
    & \int_a^b
      \sum_{i \in \interi}
      \modulo{u_i (t+h) - u_i (t)}
      \;\caratt{[x_i (t+h), x_{i+1} (t+h)[} (x) \d{x}
    \\
    \label{eq:79}
    &
    & \quad
      +
      \int_a^b
      \modulo{
      \sum_{i \in \interi}
      u_i (t)
      \left(
      \caratt{[x_i (t+h), x_{i+1} (t+h)[} (x)
      -
      \caratt{[x_i (t), x_{i+1} (t)[} (x)
      \right)
      }
      \d{x} \,.
  \end{eqnarray}
  The sums in the latter terms are finite. Consider~\eqref{eq:63}
  and~\eqref{eq:79} separately. For a.e.~$t$
  \begin{flalign*}
    \limsup_{h\to 0+} \frac{1}{h} \, [\text{\eqref{eq:63}}]
    & \leq
      \sum_{i \in \interi}
      \int_a^b
      \limsup_{h\to 0+} \frac{1}{h}
      \modulo{u_i (t+h) - u_i (t)}
      \;\caratt{[x_i (t+h), x_{i+1} (t+h)[} (x) \d{x}
      \tag*{[\text{By Fatou's Lemma]}}
    \\
    & =
      \sum_{i \in \interi}
      \int_a^b
      \modulo{\dot u_i (t)}
      \;\caratt{[x_i (t), x_{i+1} (t)[} (x) \d{x}
    \\
    & \leq
      \sum_{i \in \interi}
      \modulo{\dot u_i (t)} \left( x_{i+1} (t) - x_i (t) \right)
    \\
    & \leq
      M \,.
      \tag*{[\text{By~\ref{item:16}]}}
  \end{flalign*}
  To deal with the second term~\eqref{eq:79}, for
  $\alpha,\beta \in \reali$ it is of use to introduce the map
  \begin{displaymath}
    \widetilde{\chi}_{\strut \alpha,\beta}
    \coloneq
    \left\{
      \begin{array}{r@{\qquad}r@{\,}c@{\,}l}
        \caratt{[\alpha,\beta]}
        & \alpha
        & <
        & \beta
        \\
        -\caratt{[\beta,\alpha]}
        & \alpha
        & >
        & \beta
      \end{array}
    \right.
  \end{displaymath}
  and compute
  \begin{flalign*}%
    [\text{\eqref{eq:79}}]
    & \leq
      \int_a^b \modulo{
      \sum_{i \in \interi}
      u_i(t)
      \left(
      \widetilde{\chi}_{\strut x_i (t), x_i (t+h)}
      -
      \widetilde{\chi}_{\strut x_{i+1} (t), x_{i+1} (t+h)}
      \right)
      }
      \d{x}
    \\
    & =
      \int_a^b
      \modulo{
      \sum_{i \in \interi}
      \left( u_{i+1} (t) - u_i (t) \right)
      \widetilde{\chi}_{\strut x_{i+1} (t), x_{i+1} (t+h)}
      }
      \d{x}
    \\
    & \leq
      \sum_{i \in \interi}
      \modulo{u_{i+1} (t) - u_i (t)} \;
      \modulo{x_{i+1} (t+h) - x_{i+1} (t)} \;
      \caratt{[a-\ell, b]}\left( x_{i+1} (t) \right) \,.
  \end{flalign*}
  The sum above is finite, hence we can proceed for a.e.~$t$ as follows:
  \begin{eqnarray*}
    \limsup_{h\to0} \frac{1}{h} [\text{\eqref{eq:79}}]
    & \leq
    & \limsup_{h\to 0+}
      \sum_{i \in \interi}
      \modulo{u_{i+1} (t) - u_i (t)} \;
      \modulo{\frac{x_{i+1} (t+h) - x_{i+1} (t)}{h}} \;
      \caratt{[a-\ell, b]}\left( x_{i+1} (t) \right)
    \\
    & \leq
    & \sum_{i \in \interi}
      \modulo{u_{i+1} (t) - u_i (t)} \;
      \modulo{\dot x_{i+1} (t)} \;
      \caratt{[a-\ell, b]}\left( x_{i+1} (t) \right)\,.
    \\
    & \leq
    & \sum_{i \in \interi}
      \modulo{u_{i+1} (t) - u_i (t)} \;
      \modulo{\dot x_{i+1} (t)}
    \\
    & \leq
    & M
  \end{eqnarray*}
  where we used~\ref{item:16}. As a consequence of the above
  estimates, $D^+ g (t) \leq 2\, M$ for a.e.~$t$, and hence
  \begin{displaymath}
    \int_a^b \modulo{u (t,x) - u (s,x)} \d{x}
    =
    g (t)
    =
    \underbrace{g (s)}_{=0} + \int_s^t \dot g (\tau) \d\tau
    =
    \int_s^t D_+g (\tau) \d\tau
    \leq 2\, M (t-s) \,.
  \end{displaymath}
  Since $M$ depends neither on $a$ nor on $b$, passing to the limits
  $a \to -\infty$ and $b\to+\infty$, we obtain~\eqref{eq:80}
  completing the proof.
\end{proofof}

\begin{lemma}
  \label{lem:Rn}
  For $n \in \naturali \setminus\{0\}$, let $\ell_n > 0$ be such that
  $\ell_n \underset{n\to +\infty}{\longrightarrow} 0$. Fix
  $\widebar \rho \in \L\infty (\reali; \reali_+) \setminus \{0\}$,
  $\widebar w \in \L\infty (\reali; \mathcal{W})$.  Recall
  $\widebar x^n_i$ and $I(\widebar x^n)$ as in~\eqref{eq:36};
  $\widebar\rho^n_i$ and $\widebar w^n_i$ as
  in~\eqref{eq:64}--\eqref{eq:35}; $\widebar\rho^n$ and $\widebar w^n$
  as in~\eqref{eq:75}--\eqref{eq:76}.  Then,
  \begin{eqnarray}
    \label{eq:66}
    \widebar \rho^n \, \widebar w^n
    & \underset{n\to +\infty}{\longrightarrow}
    & \widebar \rho \, \widebar w
      \quad \text{ in } \quad \Lloc1 (\reali; \reali^k) \,;
    \\
    \label{eq:77}
    \tv \left((\widebar w^n)_j\right)
    & \leq
    & \tv \left(\widebar w_j\right)
      \quad \text{ for all } n \in \naturali \setminus\{0\}
      \text{ and }j = 1, \ldots, k\,;
    \\
    \label{eq:78}
    \tv (\widebar \rho^n)
    & \leq
    & \tv (\widebar \rho)
      \quad \text{ for all } n \in \naturali \setminus\{0\}\,.
  \end{eqnarray}
\end{lemma}

\begin{remark}
  \rm Choosing $\widebar w$ constant (non zero) in~\eqref{eq:66}
  allows to prove that also
  \begin{displaymath}
    \widebar \rho^n\underset{n\to +\infty}{\longrightarrow} \widebar \rho
    \quad \text{ in } \quad \Lloc1 (\reali; \reali) \,.
  \end{displaymath}
\end{remark}

\begin{proofof}{Lemma~\ref{lem:Rn}}
  Fix a real interval $[a,b]$. Choose arbitrary $\delta, \epsilon > 0$
  and a map $\psi_\epsilon \in \Cc1 (\reali; \reali^k)$ such that
  $\norma{\widebar \rho^n\widebar w^n - \psi_\epsilon}_{\L1 ([a,b];
    \reali)} < \epsilon$. Then, for $n \in \naturali$,
  \begin{eqnarray*}
    \norma{\widebar \rho^n \, \widebar w^n - \widebar \rho \, \widebar w}_{\L1 ([a,b]; \reali)}
    & \leq
    & \sum_{i \colon [\widebar x_i^n, \widebar x_{i+1}^n] \cap  [a,b] \neq \emptyset}
      \int_{\widebar x_i^n}^{\widebar x_{i+1}^n} \norma{\widebar \rho^n(\xi)\widebar w^n(\xi) -
      \widebar \rho(\xi)\widebar w(\xi)} \d\xi
      + 2 \ell_n \, \norma{\widebar w}_{\L\infty (\reali; \reali^k)}
    \\
    & \leq
    & A + B + 2 \ell_n \, \norma{\widebar w}_{\L\infty (\reali; \reali^k)}
  \end{eqnarray*}
  where
  \begin{eqnarray*}
    A
    & =
    &  \sum_{\stackrel{i \colon [\widebar x_i^n, \widebar x_{i+1}^n] \cap  [a,b] \neq \emptyset
      \text{ and }}{\widebar x_{i+1}^n - \widebar x_i^n > \delta \text{ or } \widebar x_i^n
      <
      a \text{ or } \widebar x_{i+1}^n>b}}
      \int_{\widebar x_i^n}^{\widebar x_{i+1}^n} \norma{\widebar \rho^n(\xi)\widebar w^n(\xi) -
      \widebar \rho(\xi)\widebar w(\xi)} \d\xi\,;
    \\
    B
    & =
    & \sum_{\stackrel{i \colon \widebar x_{i+1}^n - \widebar x_i^n \leq \delta}{[\widebar x_i^n,
      \widebar x_{i+1}^n] \subseteq  [a,b]}}
      \int_{\widebar x_i^n}^{\widebar x_{i+1}^n}
      \norma{\widebar \rho^n(\xi)\widebar w^n(\xi) -
      \widebar \rho(\xi)\widebar w(\xi)} \d\xi \,.
  \end{eqnarray*}
  The first sum above contains not more than $2 + (b-a)/\delta$
  terms. Then,
  \begin{eqnarray*}
    A
    & \leq
    & \norma{\widebar w}_{{\L\infty\left(\reali,\mathcal{W}\right)}}
      \left( 2+\dfrac{b-a}{\delta} \right)
      \max_{i \in \naturali}
      \int_{\widebar x_i^n}^{\widebar x_{i+1}^n} \left(
      \frac{\ell_n}{\widebar x_{i+1}^n - \widebar x_i^n} + \widebar\rho (\xi)
      \right) \d\xi
    \\
    & \leq
    & 2\norma{\widebar w}_{{\L\infty\left(\reali,\mathcal{W}\right)}} \, \left( 2+\dfrac{b-a}{\delta} \right) \, \ell_n \,.
  \end{eqnarray*}
  When $\xi\in [\widebar x_i^n,\widebar x_{i+1}^n\mathclose[$,
  \begin{displaymath}
    \widebar \rho^n(\xi) \, \widebar w^n(\xi)=\widebar \rho_i^n\widebar w_i^n
    =
    \frac{1}{\widebar x^n_{i+1}  - \widebar x^n_i }
    \int_{\widebar x_i^n}^{\widebar x_{i+1}^n}\widebar \rho\left(y\right) \,
    \widebar w\left(y\right)\, \d{y},
  \end{displaymath}
  therefore, by the triangle inequality,
  \begin{eqnarray*}
    B
    & \leq
    &\sum_{i \colon [\widebar x_i^n, \widebar x_{i+1}^n] \subseteq  [a,b]}
      \int_{\widebar x_i^n}^{\widebar x_{i+1}^n}
      \norma{
      \frac{1}{\widebar x_{i+1}^n - \widebar x_i^n} \int_{\widebar x_i^n}^{\widebar
      x_{i+1}^n} \widebar \rho (y) \, \widebar w(y) \d{y}
      -      \frac{1}{\widebar x_{i+1}^n - \widebar x_i^n} \int_{\widebar x_i^n}^{\widebar
      x_{i+1}^n} \psi_\epsilon (y) \d{y}}
      \d\xi
    \\
    &+
    &
      \sum_{\stackrel{i \colon \widebar x_{i+1}^n - \widebar x_i^n \leq \delta}{[\widebar
      x_i^n, \widebar x_{i+1}^n] \subseteq  [a,b]}} \int_{\widebar x_i^n}^{\widebar
      x_{i+1}^n}
      \norma{
      \frac{1}{\widebar x_{i+1}^n - \widebar x_i^n}
      \int_{\widebar x_i^n}^{\widebar x_{i+1}^n} \psi_\epsilon (y) \d{y}-\psi_\epsilon (\xi) } \d\xi
      +
      \int_a^b \norma{ \psi_\epsilon (\xi) - \widebar \rho (\xi)\widebar w(\xi)} \d\xi
    \\
    & \leq
    &
      \int_a^b \norma{\psi_\epsilon (\xi) - \widebar \rho (\xi)\widebar w(\xi)} \d\xi
      +
      \sum_{\stackrel{i \colon \widebar x_{i+1}^n - \widebar x_i^n \leq \delta}{[\widebar
      x_i^n, \widebar x_{i+1}^n] \subseteq  [a,b]}}
      \norma{\psi'_\epsilon}_{\L\infty (\reali; \reali)} \, (\widebar x_{i+1}^n - \widebar x_i^n)^2
    \\
    &
    & \qquad
      +
      \int_a^b \norma{\psi_\epsilon (\xi) - \widebar \rho (\xi) \, \widebar w(\xi)} \d\xi
    \\
    & \leq
    & 2\, \epsilon +
      (b-a) \,\norma{\psi'_\epsilon}_{\L\infty (\reali; \reali)} \, \delta \,.
  \end{eqnarray*}
  Adding the estimates obtained, we get
  \begin{displaymath}
    \norma{\widebar \rho ^n \, \widebar w^n - \widebar \rho \, \widebar w}_{\L1 ([a,b]; \reali)}
    \leq
    2 \norma{\widebar w}_{\L\infty (\reali; \reali^k)} \left( 2+\dfrac{b-a}{\delta} \right) \ell_n
    +
    2\, \epsilon +
    (b-a) \,\norma{\psi'_\epsilon}_{\L\infty (\reali; \reali)} \, \delta
    + 2 \ell_n \, \norma{\widebar w}_{\L\infty (\reali; \reali^k)} \,.
  \end{displaymath}
  Hence
  \begin{displaymath}
    \limsup_{n\to +\infty}
    \norma{\widebar \rho^n \, \widebar w^n - \widebar \rho \, \widebar w}_{\L1 ([a,b]; \reali)}
    \leq
    2\, \epsilon +
    (b-a) \,\norma{\psi'_\epsilon}_{\L\infty (\reali; \reali)} \, \delta
  \end{displaymath}
  and passing to the infimum first over $\delta$ and then over
  $\epsilon$ we conclude the proof of~\eqref{eq:66}.

  To prove the bounds~\eqref{eq:77}--\eqref{eq:78} on the total
  variation, we assume $I (\widebar x^n) = \naturali$, the other cases
  being entirely analogous. To simplify the notation, we drop the
  index $j$ of the component, equivalently assuming $k=1$.  If
  $\tv (\widebar w) = +\infty$ there is nothing to prove. Otherwise,
  since $\widebar w_i^n$ are by~\eqref{eq:35} weighted averages of the
  function $\widebar w$ over the intervals
  $\mathopen]\widebar x_i^n,\widebar x_{i+1}^n\mathclose[$, there
  exist points
  $\tilde \xi_i,\,\widebar \xi_i\in \mathopen]\widebar x_i^n,\widebar
  x_{i+1}^n\mathclose[$ for $i \geq 0$ such that $\widebar w^n_i$ lies
  between $\widebar w(\widebar\xi_i)$ and $\widebar w(\tilde\xi_i)$,
  i.e.,
  \begin{equation}
    \label{eq:9}
    \widebar \xi_i<\tilde \xi_i,\qquad
    \modulo{\widebar w(\widebar\xi_i)-\widebar w_i^n}
    +
    \modulo{\widebar w_i^n-\widebar w\left(\tilde\xi_i\right)}
    =
    \modulo{\widebar w\left(\tilde\xi_i\right)
      -\widebar w(\widebar\xi_i)}.
  \end{equation}
  Therefore, by~\eqref{eq:35}--\eqref{eq:76} and using~\eqref{eq:9},
  \begin{eqnarray*}
    \tv (\widebar w^n)
    & =
    & \sum_{i =0}^{+\infty}
      \modulo{\widebar w^n_{i+1}-\widebar w^n_i}
    \\
    &\leq
    & \sum_{i =0}^{+\infty}
      \left(
      \modulo{\widebar w_{i+1}^n - \widebar w(\widebar \xi_{i+1})}
      +
      \modulo{\widebar w(\widebar \xi_{i+1}) - \widebar w(\tilde \xi_i)}
      +
      \modulo{\widebar w(\tilde \xi_i)-\widebar w_i^n}
      \right)
    \\
    & \leq
    & \sum_{i =0}^{+\infty}
      \modulo{\widebar w(\widebar \xi_{i+1})-\widebar w(\tilde \xi_i)}
      +
      \sum_{i =1}^{+\infty}
      \left(
      \modulo{\widebar w_i^n-\widebar w(\widebar \xi_i)}
      +
      \modulo{\widebar w(\tilde \xi_i)-\widebar w_i^n}
      \right)
      + \modulo{\widebar w(\tilde \xi_0) - \widebar w^n_0}
    \\
    &\leq
    & \sum_{i = 0}^{+\infty}
      \modulo{\widebar w(\widebar\xi_{i+1})-\widebar w(\tilde\xi_i)}
      +
      \sum_{i =0}^{+\infty}
      \modulo{\widebar w(\tilde\xi_i)-\widebar w(\widebar\xi_i)}
    \\
    &\leq
    & \tv (\widebar w) \,,
  \end{eqnarray*}
  where we used that
  $\widebar\xi_i < \tilde\xi_i < \widebar\xi_{i+1}$.  The computations
  for $\widebar \rho^n$ are entirely similar, taking care of the jump
  discontinuity at $\widebar x^n_0$.  By~\eqref{eq:75},
  $\widebar \rho_i^n$ is an average of the function $\widebar \rho$
  over the interval
  $\mathopen]\widebar x_i^n,\widebar x_{i+1}^n\mathclose[$, hence
  there exist points, which we keep denoting
  $\tilde \xi_i,\,\widebar \xi_i$, such that
  $\tilde \xi_i,\,\widebar \xi_i\in \mathopen]\widebar x_i^n,\widebar
  x_{i+1}^n\mathclose[$ for $i \geq 0$ such that $\widebar \rho^n_i$
  lies between $\widebar \rho(\widebar\xi_i)$ and
  $\widebar \rho(\tilde\xi_i)$, i.e.,
  \begin{equation}
    \label{eq:31}
    \widebar \xi_i < \tilde \xi_i,\qquad
    \modulo{\widebar\rho(\widebar\xi_i)-\widebar\rho_i^n}
    +
    \modulo{\widebar\rho_i^n-\widebar\rho(\tilde\xi_i)}
    =
    \modulo{\widebar\rho(\tilde\xi_i)-\widebar\rho(\widebar\xi_i)}\,.
  \end{equation}
  Moreover, as it follows considering the two possible orderings of
  $\widebar\rho(\widebar\xi_{0})$ and $\widebar\rho (\tilde\xi_{0})$,
  \begin{equation}
    \label{eq:59}
    \widebar\rho^n_{0}
    +
    \modulo{\widebar\rho^n_{0}
      -
      \widebar\rho (\tilde\xi_{0})}
    \leq
    \tv\left(
      \widebar\rho; \mathopen]-\infty, \tilde\xi_{0}]
    \right) \,.
  \end{equation}
  so that, using~\eqref{eq:75}--\eqref{eq:31} and~\eqref{eq:59}
  \begin{eqnarray*}
    \tv (\widebar \rho^n)
    & =
    & \widebar \rho^n_{0}
      +
      \sum_{i =0}^{+\infty}
      \modulo{\widebar\rho^n_{i+1}-\widebar\rho^n_i}
    \\
    & \leq
    & \widebar \rho^n_{0}
      +
      \sum_{i =0}^{+\infty}
      \left(
      \modulo{\widebar\rho_{i+1}^n-\widebar\rho(\widebar\xi_{i+1})}
      +
      \modulo{\widebar\rho(\widebar \xi_{i+1})-\widebar\rho(\tilde \xi_i)}
      +
      \modulo{\widebar\rho(\tilde \xi_i)-\widebar\rho_i^n}
      \right)
    \\
    & \leq
    & \widebar \rho^n_{0}
      +
      \sum_{i =0}^{+\infty}
      \modulo{\widebar\rho(\widebar\xi_{i+1}) -\widebar\rho(\tilde\xi_i)}
      +\sum_{i = 1}^{+\infty}
      \left(
      \modulo{\widebar\rho_i^n-\widebar\rho(\widebar \xi_i)}
      +
      \modulo{\widebar\rho(\tilde\xi_i)-\widebar\rho_i^n}
      \right)
      +
      \modulo{\widebar\rho(\tilde \xi_0)
      -
      \widebar \rho^n_{0}}
    \\
    & \leq
    & \tv\left(
      \widebar\rho; \mathopen]-\infty, \tilde\xi_{0}]
      \right)
      +
      \sum_{i =0}^{+\infty}
      \modulo{\widebar\rho(\widebar \xi_{i+1})-\widebar\rho(\tilde\xi_i)}
      +
      \sum_{i =1}^{+\infty}
      \modulo{\widebar\rho(\widebar\xi_i) - \widebar\rho(\tilde\xi_i)}
    \\
    &\leq
    & \tv (\widebar\rho) \,.
  \end{eqnarray*}
  The proof is completed.
\end{proofof}

We consider below the Follow-the-Leader problem~\eqref{eq:23}.  Note
that this formulation comprises the case of a finite system of
ordinary differential equations, as well as that of an infinite or
doubly infinite system.

\begin{lemma}
  \label{lem:ode}
  Let~\ref{item:18} hold. Then, for all
  $n \in \naturali \setminus \{0\}$, the Cauchy problem~\eqref{eq:23}
  admits a unique globally defined solution $t \mapsto x^n (t)$
  satisfying $x^n_{i+1} (t) - x^n_i (t) \geq \ell_n$ for all
  $i,i+1 \in I (\widebar x^n)$ and $t \in \reali_+$.
\end{lemma}

\begin{proofof}{Lemma~\ref{lem:ode}}
  If $I (\widebar x^n)$ is finite, this is an application of the
  Cauchy -- Lipschitz theory of ordinary differential equations. If
  $I (\widebar x)$ is infinite, this proof follows
  from~\cite[Theorem~2.3]{MR4172835}.
\end{proofof}

\begin{lemma}
  \label{lem:Graziano}
  Let~\ref{item:18} hold. If
  $\rho_n \in \L\infty ([0,T]\times \reali; [0,1])$ and
  $w_n \in \L\infty ([0,T] \times \reali ; \mathcal{W})$ satisfy
  \begin{eqnarray*}
    \rho_n \underset{n\to +\infty}{\wsto} \rho_\infty
    & \text{in}
    & \L\infty ([0,T]\times\reali; \reali)\,,
    \\
    w_n \underset{n\to +\infty}{\to} w_\infty
    & \text{in}
    & \Lloc1 ([0,T]\times\reali; \reali^k)\,,
    \\
    v (\rho_n, w_n) \underset{n\to +\infty}{\to} v_\infty
    & \text{in}
    & \Lloc1 ([0,T]\times\reali; \reali) \,,
  \end{eqnarray*}
  then,
  \begin{displaymath}
    v_\infty = v( \rho_\infty, w_\infty)
    \quad \mbox{ in } \quad
    \L\infty ([0,T] \times \reali; \reali) \,.
  \end{displaymath}
\end{lemma}

\begin{proofof}{Lemma~\ref{lem:Graziano}}
  Introduce the sets
  \begin{eqnarray*}
    \Omega^-
    & \coloneq
    & \left\{
      (t,x) \in [0,T]\times \reali \colon
      v_\infty (t,x) = V_{\max}
      \right\}
    \\
    \Omega
    & \coloneq
    & \left\{
      (t,x) \in [0,T]\times \reali \colon
      v_\infty (t,x) \in \mathopen]0, V_{\max} \mathclose[
      \right\}
    \\
    \Omega^+
    & \coloneq
    & \left\{
      (t,x) \in [0,T]\times \reali \colon
      v_\infty (t,x) = 0
      \right\}
  \end{eqnarray*}
  By possibly passing to suitable subsequences, we may assume that for
  a.e.~$(t,x) \in [0,T] \times \reali$,
  $w_n (t,x) \underset{n\to+\infty}{\longrightarrow} w_\infty (t,x)$
  and
  $v \left( \rho_n (t,x) , w_n (t,x) \right)
  \underset{n\to+\infty}{\longrightarrow} v_\infty (t,x)$.

  For any $(t,x) \in \Omega$ where
  $w_n (t,x) \underset{n\to+\infty}{\longrightarrow} w_\infty (t,x)$
  and
  $v\left( \rho_n (t,x) , w_n (t,x) \right)
  \underset{n\to+\infty}{\longrightarrow} v_\infty (t,x)$, any
  convergent subsequence $\rho_{n_h}\left(t,x\right)$ is such that
  \begin{displaymath}
    v_\infty (t,x)
    =
    \lim_{h\to +\infty} v\left(  \rho_{n_h} (t,x), w_{n_h} (t,x)\right)
    =
    v\left( \lim_{h\to +\infty} \rho_{n_h} (t,x), w_\infty (t,x)\right) \,.
  \end{displaymath}
  so that
  $v\left( \lim_{h\to +\infty} \rho_{n_h} (t,x), w_\infty (t,x)\right)
  \in \mathopen] 0, V_{\max}\mathclose[$ and
  $\lim_{h\to +\infty} \rho_{n_h} (t,x)$ is uniquely determined by
  $v_\infty (t,x)$ and $w_\infty (t,x)$. Thus,
  $\rho_n \underset{n\to+\infty}{\longrightarrow} \rho_\infty $ and
  $v\left( \rho_\infty , w_\infty \right) = v_\infty $ a.e.~in
  $\Omega$.

  For any $(t,x) \in \Omega^-$, where
  $w_n (t,x) \underset{n\to+\infty}{\longrightarrow} w_\infty (t,x)$
  and
  $v\left( \rho_n (t,x) , w_n (t,x) \right)
  \underset{n\to+\infty}{\longrightarrow} V_{\max}$, we have
  $\limsup_{n\to+\infty} \rho_n (t,x) \leq R^-\left( w_\infty (t,x)
  \right)$. Thus, for any
  $\phi \in \L1 ([0,T]\times\reali ; \reali_+)$,
  \begin{eqnarray*}
    \int_{\Omega^-} \rho_\infty (t,x) \, \phi (t,x) \d{x} \d{t}
    & =
    & \limsup_{n \to +\infty}
      \int_{\Omega^-} \rho_n (t,x) \, \phi (t,x) \d{x} \d{t}
    \\
    & \leq
    &  \int_{\Omega^-} \limsup_{n \to +\infty}
      \rho_n (t,x) \, \phi (t,x) \d{x} \d{t}
    \\
    & \leq
    & \int_{\Omega^-}
      R^-\left( w_\infty (t,x) \right) \, \phi (t,x) \d{x} \d{t} \,,
  \end{eqnarray*}
  showing that
  $\rho_\infty (t,x) \leq R^-\left( w_\infty (t,x) \right)$
  a.e.~$(t,x) \in \Omega^-$. Hence, for a.e.~$(t,x) \in \Omega^-$
  $v_\infty (t,x) = V_{\max}$ and
  $v\left( \rho_\infty (t,x), w_\infty (t,x) \right) = V_{\max}$, so
  that
  $v\left( \rho_\infty (t,x), w_\infty (t,x) \right) = v_\infty
  (t,x)$.

  The case $(t,x) \in \Omega^+$ is entirely analogous.
\end{proofof}

\begin{proofof}{Theorem~\ref{thm:micro2macro}}
  By~\ref{item:18}, the Cauchy problem~\eqref{eq:23} satisfies the
  assumptions required in Lemma~\ref{lem:ode}. Hence, there exists a
  global solution $t \mapsto x^n (t)$ to~\eqref{eq:23} and we can
  introduce the maps $\rho^n$ and $w^n$ as
  in~\eqref{eq:34}--\eqref{eq:17}.  To simplify notations we set
  $I := I (\widebar x^n)$.  Introduce
  \begin{equation}
    \label{eq:24}
    \begin{array}{rcl}
      v^n_i (t)
      & \coloneq
      & \left\{
        \begin{array}{ll}
          v (\bar \rho^n_{\inf I}, \widebar w^n_{\inf I})
          & \text{if }i=\inf I - 1\text{ when }\inf I> -\infty
          \\
          v\left( \rho^n_i(t), \widebar w^n_i \right)
          &\text{if } i \in I
        \end{array}
        \right.
      \\[12pt]
      v^n (t,x)
      &\coloneq
      & \displaystyle \sum_{i\in I \vee i+1 \in I}
        v^n_i (t) \;
        \caratt{]x^n_i (t), x^n_{i+1} (t) [} (x),
    \end{array}
  \end{equation}
  where it is understood that $x_{\strut \sup I +1}(t)=+\infty$ if
  $\sup I< +\infty$ and $x_{\strut \inf I -1}(t)=-\infty$ if
  $\inf I> -\infty$.  To prove that, up to a subsequence,
  $(\rho^n, w^n)$ converges, we show that the sequence of functions
  $(v^n, w^n)$ satisfies Helly's Theorem, as presented
  in~\cite[Theorem~2.4]{MR1816648}.

  \paragraph{$\star$ Claim~1: The sequence $(v^n, w^n)$ is uniformly bounded in $\L\infty (\reali_+ \times \reali; \reali^{1+m})$.}
  This is immediate, since for all $t \in \reali_+$, $(v^n, w^n)$
  attains values in $[0,V_{\max}] \times \mathcal{W}$.

  \paragraph{$\star$ Claim~2: The total variation of
    $x \mapsto \left(v^n (t,x), w^n (t,x)\right)$ is bounded uniformly
    in $n \in \naturali$ and $t \in \reali_+$.}

  We apply Lemma~\ref{lem:GRAZIANO} setting $u_i \coloneq v^n_i$ for
  $i \in I$. Indeed, consider first~\ref{item:12} in
  Lemma~\ref{lem:GRAZIANO}.  If $i < \max I$,
  by~\cite[Theorem~2.1.11]{MR1014685} for a.e.~$t \in \reali_+$
  \begin{equation}
    \label{eq:der_v}
    \dot
    v^n_i(t)
    =-\partial_\rho
    v\left(\rho^n_i(t), \widebar w_i^n\right)
    \frac{\ell_n\;
      \left(v_{i+1}^n(t)-v_i^n(t)\right)}
    {\left(x_{i+1}^n(t)-x_i^n(t)\right)^{2}} \,,
  \end{equation}
  while if $i = \max I$, then
  $\dot v^n_i (t) =\frac{\d{~}}{\d{t}} v (0, \widebar w^n_{i-1}) = 0$.
  Hence,
  $\modulo{\dot v^n_i (t)} \leq 2 \, \frac{V_{\max}}{\ell_n} \,
  \norma{\partial_\rho v}_{\L\infty ([0,1]\times\mathcal{W}; \reali)}$
  for a.e.~$t \in [0,T]$, proving~\ref{item:12} in
  Lemma~\ref{lem:GRAZIANO} with
  $L =2 \, \frac{V_{\max}}{\ell_n} \, \norma{\partial_\rho
    v}_{\L\infty ([0,1]\times\mathcal{W}; \reali)}$.

  Using~\ref{item:18}, compute
  \begin{flalign}
    \nonumber
    \sum_{i,i+1\in I} \modulo{v^n_{i+1} (0) - v^n_i (0)}
    & \leq
      \Lip (v)
      \left(
      \tv (\widebar \rho^n)
      +
      \sum_{j=1}^k \tv (\left(\widebar w^n\right)_j)
      \right)
    & [\text{By~\ref{item:18}}]
    \\
    \label{eq:32}
    & \leq
      \Lip (v)
      \left(
      \tv (\widebar \rho)
      +
      \sum_{j=1}^k \tv (\left(\widebar w\right)_j)
      \right) \,.
    & [\text{By~\eqref{eq:77} and~\eqref{eq:78}}]
  \end{flalign}
  showing that~\ref{item:13} in Lemma~\ref{lem:GRAZIANO} holds.

  If $ \dot v^n_i(t)=0$,~\ref{item:14} in Lemma~\ref{lem:GRAZIANO}, is
  trivially satisfied. If $ \dot v^n_i(t)\neq 0$,
  then~\eqref{eq:der_v} implies
  $\partial_\rho v\left(\rho^n_i(t), \widebar w_i^n\right)<0$ and
  $\left(v_{i+1}^n(t)-v_i^n(t)\right)\neq 0$ so that
  \begin{displaymath}
    \sgn\left(v_{i+1}^n(t)-v_i^n(t)\right)
    =
    \sgn\dot v^n_i(t)
  \end{displaymath}
  which implies ~\ref{item:14} in Lemma~\ref{lem:GRAZIANO}.

  An application of Lemma~\ref{lem:GRAZIANO} yields
  \begin{displaymath}
    \sum_{i,i+1\in I} \modulo{v^n_{i+1} (t) - v^n_i (t)}
    \leq
    \sum_{i,i+1\in I} \modulo{v^n_{i+1} (0) - v^n_i (0)}
    + 2 \, \frac{V_{\max}}{\ell_n} \, \norma{\partial_\rho
      v}_{\L\infty ([0,1]\times\mathcal{W}; \reali)} \, t \,.
  \end{displaymath}
  To verify also~\eqref{eq:42}, note that if $I$ is unbounded above,
  then $\lim_{i \to +\infty} \modulo{v^n_{i+1} (t) - v^n_i (t)} =
  0$. Hence, by~\eqref{eq:der_v}, also
  $\lim_{i\to+\infty} \dot v^n_i (t) = 0$ and by the Dominated
  Convergence Theorem, we have
  $\lim_{i\to+\infty} \int_0^t \modulo{\dot v^n_i (\tau)}\d\tau = 0$.
  If $I$ is bounded above, \eqref{eq:42} trivially
  holds. Lemma~\ref{lem:GRAZIANO} then ensures also~\eqref{eq:41},
  proving that
  \begin{displaymath}
    \tv \! \left(v^{n}\left(t\right)\right)
    \leq
    V_{\max}
    + \!\! \sum_{i,i+1\in I} \! \modulo{v^n_{i+1} (t) - v^n_i (t)}
    \leq
    V_{\max}
    + \!\! \sum_{i,i+1\in I} \! \modulo{v^n_{i+1} (0) - v^n_i (0)}
    \leq
    V_{\max} + \tv \! \left(v^n (0)\right)
  \end{displaymath}
  which is uniformly bounded by~\eqref{eq:32}. Here the term
  $V_{\max}$ takes into account the possible presence of term
  $\modulo{v_{\inf I}(t)-v_{\inf I-1}(t)}$
  in the case $\inf I>-\infty$.

  The total variation of the map $x \mapsto w^n (t,x)$ is constant in
  time. This completes the proof of Claim~2.

  \paragraph{$\star$ Claim~3: The map
    $t \mapsto \left(v^n (t), w^n (t)\right)$ is Lipschitz continuous
    with respect to the $\L1 (\reali; \reali^{1+k})$ norm, uniformly
    in $n$.}

  We verify that the maps $x^n_i$, for $i \in I$, defined
  in~\ref{item:17} and $v^n_i$, for $i \in I$ or $i+1 \in I$, defined
  in~\eqref{eq:24} satisfy~\ref{item:150},~\ref{item:15}
  and~\ref{item:16} in
  Lemma~\ref{lem:ancoraGraziano}. Property~\ref{item:150} follows from
  definition~\eqref{eq:24} and the fact that if $\sup I<+\infty$, then
  $\rho^{n}_{\sup I}\equiv 0$. Property~\ref{item:15} directly follows
  from Lemma~\ref{lem:ode}.

  To obtain the first bound in~\ref{item:16}, use~\eqref{eq:der_v} to
  get, for a.e.~$t \in \reali^+$,
  \begin{eqnarray*}
    \sum_{i, i+1 \in I} \modulo{\dot v^n_i (t)} \;
    \left( x^n_{i+1} (t) - x^n_i (t)\right)
    & =
    & \sum_{i \in \tilde I}
      \modulo{\partial_\rho v\left(\rho^n_i(t), \widebar w_i^n\right)}
      \frac{\ell_n\; \modulo{v_{i+1}^n(t)-v_i^n(t)}}
      {\left(x_{i+1}^n(t)-x_i^n(t)\right)^{2}}
      \left( x^n_{i+1} (t) - x^n_i (t)\right)
    \\
    & \leq
    & \norma{\partial_\rho v}_{\L\infty ([0,1]\times\mathcal{W}; \reali)} \;
      \tv\left( v^n (t) \right)
  \end{eqnarray*}
  which is bounded uniformly in $n$ and $t$ by Claim~2.

  To get the second bound in~\ref{item:16}, observe that
  \begin{displaymath}
    \sum_{i+1 \in I}
    \modulo{v^n_{i+1} (t) - v^n_i (t)}\; \modulo{\dot x_{i+1} (t)}
    \leq
    V_{\max} \, \tv\left( v^n (t) \right)
  \end{displaymath}
  which is bounded uniformly in $n$ by Claim~2.

  To prove the, uniform in $n$, $\L1$-Lipschitz continuity of the map
  $t \mapsto w^n (t)$, follow the same procedure used above, taking
  advantage of the fact that each $\widebar w^n_i$ is constant in
  time.

  \paragraph{$\star$ Claim~4: Up to subsequences,
    $\rho^n \wsto \rho_\infty$ in
    $\L\infty (\reali_+\times\reali; \reali)$; for all
    $t \in \reali_+$, $w^n (t) \to w_\infty (t)$ in
    $\Lloc1 (\reali; \reali^k)$,
    $v \left(\rho^n (t), w^n (t)\right) \to v_\infty (t)$ in
    $\Lloc1 (\reali; \reali)$ and for a.e.~$t \in \reali_+$,
    $v_\infty (t) = v\left(\rho_\infty (t), w_\infty (t)\right)$.}

  Helly's Theorem ensures that a subsequence of $(v^n, w^n)$, which we
  keep denoting $(v^n, w^n)$, converges to $(v_\infty, w_\infty)$, in
  the sense that for all $t \in \reali_+$,
  $\left(v^n (t), w^n (t)\right) \underset{n\to
    +\infty}{\longrightarrow} \left(v_\infty (t), w_\infty (t)\right)$
  in $\Lloc1 (\reali; \reali^{k+1})$. Moreover,
  $t \mapsto \left(v_\infty (t), w_\infty (t)\right)$ is Lipschitz
  continuous with respect to the $\L1 (\reali; \reali^{k+1})$ distance,
  proving~\eqref{eq:87}.

  Up to a subsequence, $\rho_n \wsto \rho_\infty$ in
  $\L\infty (\reali_+\times\reali; \reali)$, for a suitable
  $\rho_\infty \in \L\infty (\reali_+\times\reali; [0,1])$. We can
  apply Lemma~\ref{lem:Graziano} to obtain that
  $v (\rho_\infty, w_\infty) = v_\infty$ in
  $\L\infty (\reali_+\times \reali; \reali)$. We thus
  proved~\ref{item:21}, \ref{item:20} and~\ref{item:23}.

  \paragraph{$\star$ Claim~5: $(\rho_\infty, w_\infty)$
    solves~\eqref{eq:1}--\eqref{eq:3} in the sense of
    Definition~\ref{def:sol}.}

  For any $\phi \in \Cc2 (\reali^2; \reali)$ with
  $\spt\phi \subseteq \mathopen]-\infty,T\mathclose[ \times[-M,M]$,
  denoting $x^n_i = x^n_i (t)$, $\rho^n_i = \rho^n_i (t)$ as
  in~\eqref{eq:61} and $v^n_i = v^n_i (t)$ as in~\eqref{eq:24},
  compute
  \begin{eqnarray}
    \nonumber
    &
    & \int_{\reali_+} \int_{\reali}
      \left(
      \rho^n \, \partial_t \phi
      + \rho^n\, v (\rho^n,\widebar w^n) \, \partial_x \phi
      \right)
      \d{x} \d{t}
      + \int_{\reali} \widebar \rho^n (x) \, \phi (0,x) \d{x}
    \\
    \nonumber
    & =
    & \int_{\reali^+}
      \sum_{i, i+1 \in I}
      \int_{x^n_i}^{x^n_{i+1}}
      \left(
      \rho^n_i \, \partial_t \phi
      + \rho^n_i\, v^n_i \, \partial_x \phi
      \right)
      \d{x} \d{t}
      +
      \sum_{i, i+1 \in I}
      \int_{\widebar x^n_i}^{\widebar x^n_{i+1}}
      \widebar\rho^n_i \, \phi (0,x) \d{x}
    \\
    \nonumber
    & =
    & \sum_{i, i+1 \in I}
      \int_{\reali^+}
      \rho^n_i
      \int_{x^n_i}^{x^n_{i+1}}
      \left(
      \partial_t \phi (t,x) +  \dot x^n_i  \, \partial_x \phi (t,x)
      \right)
      \d{x} \d{t}
      +
      \sum_{i, i+1 \in I}
      \int_{\widebar x^n_i}^{\widebar x^n_{i+1}}
      \widebar\rho^n_i \, \phi (0,x) \d{x}
    \\
    \nonumber
    & =
    & \sum_{i, i+1 \in I}
      \int_{\reali^+}
      \rho^n_i
      \int_0^{x^n_{i+1} - x^n_i}
      \left(
      \partial_t \phi \left(t,x^n_i  +\xi\right)
      +
      \dot x^n_i  \, \partial_x \phi \left(t,x^n_i  +\xi\right)
      \right)
      \d{\xi} \d{t}
    \\
    \nonumber
    &
    & \qquad
      +
      \sum_{i, i+1 \in I}
      \int_0^{\widebar x^n_{i+1} - \widebar x^n_i}
      \widebar\rho^n_i \, \phi (0,\widebar x^n_i+\xi) \d\xi
    \\
    \nonumber
    & =
    & \sum_{i, i+1 \in I}
      \int_{\reali^+}
      \rho^n_i
      \int_0^{x^n_{i+1} - x^n_i}
      \frac{\d{~}}{\d{t}} \phi\left(t, x^n_i +\xi\right)
      \d{\xi} \d{t}
      +
      \sum_{i, i+1 \in I}
      \int_0^{\widebar x^n_{i+1} - \widebar x^n_i}
      \widebar\rho^n_i \, \phi (0,\widebar x^n_i+\xi) \d\xi
    \\
    \nonumber
    & =
    & \sum_{i, i+1 \in I}
      \int_{\reali^+}
      \rho^n_i
      \int_0^{x^n_{i+1} - x^n_i}
      \frac{\d{~}}{\d{t}} \phi(t, x^n_i)
      \d{\xi} \d{t}
      +
      \sum_{i, i+1 \in I}
      \int_0^{\widebar x^n_{i+1} - \widebar x^n_i}
      \widebar\rho^n_i \, \phi (0,\widebar x^n_i) \d\xi
    \\
    \nonumber
    &
    & - \sum_{i, i+1 \in I}
      \int_{\reali^+}
      \rho^n_i
      \int_0^{x^n_{i+1} - x^n_i}
      \left(
      \frac{\d{~}}{\d{t}}
      \phi(t, x^n_i)
      -
      \frac{\d{~}}{\d{t}}
      \phi\left(t, x^n_i +\xi\right)\right)
      \d{\xi} \d{t}
    \\
    \nonumber
    &
    &  +
      \sum_{i, i+1 \in I}
      \int_0^{\widebar x^n_{i+1} - \widebar x^n_i}
      \widebar\rho^n_i \,
      \left( \phi (0,\widebar x^n_i+\xi) - \phi (0,\widebar x^n_i) \right) \d\xi
    \\
    \nonumber
    & =
    & \ell_n
      \sum_{i, i+1 \in I}
      \underbrace{\left(
      \int_{\reali_+}
      \frac{\d{~}}{\d{t}} \phi(t, x^n_i)
      \d{t}
      +
      \phi (0,\widebar x^n_i)
      \right)}_{=0}
    \\
    \label{eq:19}
    &
    & - \sum_{i, i+1 \in I}
      \int_{\reali^+}
      \rho^n_i
      \int_0^{x^n_{i+1} - x^n_i}
      \left(
      \frac{\d{~}}{\d{t}}
      \phi(t, x^n_i)
      -
      \frac{\d{~}}{\d{t}}
      \phi\left(t, x^n_i +\xi\right)
      \right)
      \d{\xi} \d{t}
    \\
    \label{eq:12}
    &
    &  +
      \sum_{i, i+1 \in I}
      \int_0^{\widebar x^n_{i+1} - \widebar x^n_i}
      \widebar\rho^n_i \,
      \left( \phi (0,\widebar x^n_i+\xi) - \phi (0,\widebar x^n_i) \right) \d\xi \,.
  \end{eqnarray}
  To bound~\eqref{eq:19}, compute the derivative and obtain, for
  $\xi \in [0, x^n_{i+1}-x^n_i]$,
  \begin{displaymath}
    \modulo{\frac{\d{~}}{\d{t}}
      \phi(t, x^n_i)
      -
      \frac{\d{~}}{\d{t}}
      \phi\left(t, x^n_i +\xi\right)}
    \leq
    \left\{
      \begin{array}{l}
        2 \, (1+V_{\max}) \, \norma{\phi}_{\C1 (\reali^2; \reali)}
        \\
        (1+V_{\max}) \, \norma{\phi}_{\C2 (\reali^2; \reali)} (x^n_{i+1} - x^n_i)
      \end{array}
    \right.
  \end{displaymath}
  so that
  \begin{eqnarray*}
    \modulo{\text{\eqref{eq:19}}}
    & \leq
    & \int_0^T
      \sum_{\substack{i,i+1 \in I \\ -M \leq x^n_i < x^n_{i+1}\leq M}}
    \frac{\ell_n}{x^n_{i+1} - x^n_i} \, (1+V_{\max}) \,
    \norma{\phi}_{\C2 (\reali^2; \reali)} (x^n_{i+1} - x^n_i)^2 \d{t}
    \\
    &
    & +
      \int_0^T
      4 \, \ell_n \, (1+V_{\max}) \, \norma{\phi}_{\C1 (\reali^2; \reali)} \d{t}
    \\
    & \leq
    & 2 \, T \, (1+V_{\max})
      \left( M\, \norma{\phi}_{\C2 (\reali^2; \reali)} +
      2 \norma{\phi}_{\C1 (\reali^2; \reali)}\right) \ell_n
    \\
    & \to
    & 0 \quad \text{ as } n \to +\infty \,.
  \end{eqnarray*}
  To bound~\eqref{eq:12}, proceed similarly. For
  $\xi \in [0, x^n_{i+1} - x^n_i]$,
  \begin{displaymath}
    \modulo{
      \phi\left(0, \widebar x^n_i +\xi\right)
      -
      \phi(0, \widebar x^n_i)
    }
    \leq
    \left\{
      \begin{array}{l}
        2 \, \norma{\phi}_{\C0 (\reali^2; \reali)}
        \\
        \norma{\phi}_{\C1 (\reali^2; \reali)} (\widebar x^n_{i+1} - \widebar x^n_i)
      \end{array}
    \right.
  \end{displaymath}
  so that
  \begin{eqnarray*}
    \modulo{\text{\eqref{eq:12}}}
    & \leq
    & \sum_{\substack{i,i+1 \in I \\ -M \leq \widebar x^n_i < \widebar x^n_{i+1}\leq M}}
    \frac{\ell_n}{\widebar x^n_{i+1} - \widebar x^n_i} \,
    \norma{\phi}_{\C1 (\reali^2; \reali)} (\widebar x^n_{i+1} - \widebar x^n_i)^2
    +
    4 \, \ell_n \, \norma{\phi}_{\C0 (\reali^2; \reali)}
    \\
    & \leq
    & 2 \left( M\, \norma{\phi}_{\C1 (\reali^2; \reali)} +
      2 \, \norma{\phi}_{\C0 (\reali^2; \reali)}\right) \ell_n
    \\
    & \to
    & 0 \quad \text{ as } n \to +\infty \,.
  \end{eqnarray*}
  Hence
  \begin{equation}
    \label{eq:25}
    \modulo{\int_{\reali_+} \int_{\reali}
      \left(
        \rho^n \, \partial_t \phi
        + \rho^n\, v (\rho^n,\widebar w^n) \, \partial_x \phi
      \right)
      \d{x} \d{t}
      + \int_{\reali} \widebar \rho^n (x) \, \phi (0,x) \d{x}}
    \to
    0 \quad \text{ as } n \to +\infty \,.
  \end{equation}
  Since $w^n_i$ does not depend on time, entirely similar computations
  yield
  \begin{displaymath}
    \modulo{\int_0^T \int_{\reali}
      \left(\rho^n\, w^n \, \partial_t \phi
        {+} \rho^n\, w^n\, v (\rho^n, w^n) \, \partial_x \phi\right)
      \d{x} \d{t}
      {+}
      \int_{\reali} \widebar\rho^n (x) \, \widebar w^n (x) \, \phi (0,x) \d{x}}
    \to 0 \; \text{ as } n \to +\infty\,.
  \end{displaymath}
  The integral equalities in Definition~\ref{def:sol} now follow,
  thanks to: the weak convergence of $\rho_n$; the strong convergence
  of $w_n$ and $v_n$; the strong convergence of $\widebar\rho_n$ and
  $\widebar\rho_n \, \widebar w_n$.
\end{proofof}

\begin{remark}
  \label{rem:MaxP}
  \rm The approximate solution defined in the statement of
  Theorem~\ref{thm:micro2macro} enjoys the Maximum Principle in the
  sense that for all $t \in \reali_+$ and
  $n \in \naturali \setminus\{0\}$,
  \begin{displaymath}
    \inf_{i \in I} v\left( \widebar\rho^n_i, \widebar w^n_i \right)
    \leq
    v\left( \rho^n_i (t), \widebar w^n_i \right)
    \leq
    \sup_{i \in I} v\left( \widebar\rho^n_i, \widebar w^n_i \right) \,,
  \end{displaymath}
  as it directly follows from~\eqref{eq:37} in
  Lemma~\ref{lem:GRAZIANO}.
\end{remark}

\begin{proofof}{Proposition~\ref{prop:Graziano1}}
  We use the notation and the constructions adopted in the proof of
  Theorem~\ref{thm:micro2macro}. For
  $n \in \naturali \setminus \{0\}$, let $\widebar w^n_i$ be as
  in~\eqref{eq:35} and $x^n_i$ be the solution to~\eqref{eq:23}.

  Introduce the piecewise linear interpolations
  \begin{equation}
    \label{eq:38}
    \begin{array}{rcl}
      \tilde w^n (t,x)
      & =
      & \displaystyle
        \widebar w^n_{\min I} \;
        \caratt{]-\infty, x^n_{\min I} (t)]} (x)
      \\
      &
      & \displaystyle
        +\sum_{i,i+1 \in I}
        \left(
        \widebar w^n_i
        +
        \dfrac{x-x^n_i (t)}{x^n_{i+1} (t)-x^n_i (t)} \,
        (\widebar w^n_{i+1}-\widebar w^n_i)
        \right)
        \caratt{[x^n_i (t), x^n_{i+1} (t)\mathclose[} (x)
      \\[18pt]
      &
      &  \displaystyle
        + \widebar w^n_{\max I} \,
        \caratt{[x^n_{\max I} (t), +\infty\mathclose[} (x) \,,
    \end{array}
  \end{equation}
  the former, respectively latter, term above vanishes whenever
  $\inf I = -\infty$, respectively $\sup I = +\infty$.

  With reference to~\eqref{eq:35}, whenever $i, i+2 \in I$, estimate
  for later use,
  \begin{flalign}
    \nonumber
    \norma{\widebar w^n_{i+1} - \widebar w^n_i}
    & \leq
      \norma{
      \frac{1}{\ell_n}
      \int_{x_{i+1}}^{x_{i+2}}\widebar \rho(\xi)  \, \widebar w (\xi)\d\xi
      -
      \frac{1}{\ell_n}
      \int_{x_i}^{x_{i+1}}\widebar \rho(\xi)  \, \widebar w (\xi)\d\xi
      }\!\!\!
    &[\text{By~\eqref{eq:35}}]
    \\
    \nonumber
    &  =
      \norma{\widebar w(\xi^n_{i+1}) - \widebar w(\xi^n_i)}
    & \!\!\![\text{Mean Value Theorem}]
    \\
    \nonumber
    & =
      \norma{\int_{\xi^n_i}^{\xi^n_{i+1}} \widebar w' (\xi) \d\xi}
    \\
    \nonumber
    & \leq
      K \int_{\widebar x^n_i}^{\widebar x^n_{i+2}} \widebar\rho(\xi) \d\xi
    & [\text{By~\eqref{eq:33}}]
    \\
    \label{eq:58}
    & =
      2\, \ell_n \, K \,,
    & [\text{By~\eqref{eq:36}}]
  \end{flalign}
  while, if $I$ is bounded above or below, for $i = \max I$ or
  $i = \min I$,
  \begin{displaymath}
    \norma{\widebar w^n_{\max I} - \widebar w^n_{\max I-1}}
    = 0
    \quad \text{ and } \quad
    \norma{\widebar w^n_{\min I} - \widebar w^n_{\min I-1}}
    =
    0 \,.
  \end{displaymath}
  As a consequence, direct computations based on~\eqref{eq:38} yield,
  for $x \in \mathopen]x^n_i (t), x^n_{i+1} (t)\mathclose[$ and
  $i, i+1 \in I$,
  \begin{equation}
    \label{eq:60}
    \norma{\partial_x \tilde w^n (t,x)}
    =
    \norma{\dfrac{\widebar w^n_{i+1}-\widebar w^n_i}{x^n_{i+1} (t)-x^n_i (t)}}
    \leq
    \frac{2\, \ell_n \, K}{x^n_{i+1} (t)-x^n_i (t)}
    \leq 2\, K \,,
  \end{equation}
  where we used~\eqref{eq:58} and Lemma~\ref{lem:ode}.

  Let $w^{n}$ be the converging subsequence of the sequence defined
  in~\eqref{eq:17} that converges to $w$ in the sense that for all
  $t \in \reali_+$,
  $w^n (t, \cdot) \underset{n\to+\infty}{\longrightarrow} w (t,
  \cdot)$ in $\Lloc1 (\reali; \reali)$.  Introduce $a,b \in \reali$
  with $a < b$. Then, for all $t \in \reali_+$,
  \begin{flalign*}
    & \int_a^b \norma{w^n (t,x) - \tilde w^n (t,x)} \d{x}
    \\
    & \leq
      \int_{-\infty}^{x_{\min I}}
      \norma{w^n (t,x) - \tilde w^n (t,x)} \d{x}
    & [\text{This term vanishes}]
    \\
    & \quad +
      \sum_{i,i+1 \in I}
      \int_{[x^n_i (t), x^n_{i+1} (t)] \cap [a,b]}
      \norma{\dfrac{x-x^n_i (t)}{x^n_{i+1} (t)-x^n_i (t)} \,
      (\widebar w^n_{i+1}-\widebar w^n_i)} \d{x}
    &[\text{By~\eqref{eq:35} and~\eqref{eq:38}}]
    \\
    & \quad +
      \int_{x_{\max I}}^{+\infty}
      \norma{w^n (t,x) - \tilde w^n (t,x)} \d{x}
    & [\text{This term vanishes}]
    \\
    & \leq
      2 \, K \, \ell_n \, (b-a) \,.
    & [\text{By~\eqref{eq:58}}]
  \end{flalign*}
  Therefore, also
  $\tilde w^n (t, \cdot) \underset{n\to+\infty}{\longrightarrow} w (t,
  \cdot)$ in $\Lloc1 (\reali; \reali)$. Then, for any
  $\phi \in \Cc1 (\reali; \reali)$, by the uniform bound~\eqref{eq:60}
  on $\partial_x \tilde w^n$,
  \begin{displaymath}
    \norma{
      \int_{\reali} \tilde w^n (t,x) \; \partial_x \phi(x) \d{x}
    }
    =
    \norma{\int_{\reali} \partial_x \tilde w^n (t,x) \;  \phi(x) \d{x}
    }
    \leq
    2\, K \; \norma{\phi}_{\L1 (\reali; \reali)} \,.
  \end{displaymath}
  Hence, since
  $\tilde w^n (t) \underset{n\to+\infty}{\longrightarrow} w (t)$ in
  $\Lloc1 (\reali; \reali)$
  \begin{displaymath}
    \norma{\int_{\reali} w (t,x) \; \partial_x \phi (x) \d{x}}
    =
    \norma{
      \lim_{n\to+\infty} \int_{\reali} \tilde w^n (t,x) \; \partial_x \phi(x) \d{x}}
    \leq
    2\, K \; \norma{\phi}_{\L1 (\reali; \reali)} \,,
  \end{displaymath}
  proving that $x \mapsto w (t,x)$ is Lipschitz continuous with
  Lipschitz constant $2K$.
\end{proofof}

\subsection{Proofs Related to \S~\ref{sec:entropy-inequalities}}
\label{sec:proofs-related-s-2}

\begin{lemma}
  \label{lem:scorpo1}
  Fix a non trivial real interval $J$, with $\inf J \geq 0$, and three
  functions $v, E, F \in \C{0,1} (I; \reali)$ such that $E$ is convex
  and for a.e.~$\rho \in J$
  \begin{gather}
    \label{eq:85}
    v' (\rho) \leq 0 \,;
    \\
    \label{eq:84}
    F' (\rho)
    =
    \frac{\d{~}}{\d\rho} \left( \rho \, v (\rho) \right) \; E' (\rho) \,.
  \end{gather}
  Then, for all $\rho_1,\rho_2 \in J$,
  \begin{equation}
    \label{eq:86}
    F (\rho_2) - F (\rho_1)
    -
    v (\rho_2) \left( E (\rho_2) - E (\rho_1) \right)
    -
    \rho_1 \left( v (\rho_2) - v (\rho_1) \right) \, E' (\rho_1)
    \leq
    0 \,,
  \end{equation}
  where $E' (\rho)$ denote either the right or the left derivative of
  $E$ at the point $\rho$ whenever $E$ is non differentiable.
\end{lemma}

\begin{proofof}{Lemma~\ref{lem:scorpo1}}
  Compute
  \begin{flalign*}
    F (\rho_2) - F (\rho_1)
    & =
      \int_{\rho_1}^{\rho_2}
      \frac{\d{~}}{\d\rho} \left( \rho \, v (\rho) \right) \; E' (\rho)
      \d\rho
    & [\text{By~\eqref{eq:84}}]
    \\
    & =
      \int_{\rho_1}^{\rho_2}
      \left( v (\rho) + \rho \, v' (\rho) \right) \; E' (\rho)
      \d\rho
    \\
    & =
      \left[ v (\rho) \, E (\rho) \right]_{\rho_1}^{\rho_2}
      -
      \int_{\rho_1}^{\rho_2}
      v' (\rho) \, E (\rho) \d\rho
      +
      \int_{\rho_1}^{\rho_2}
      \rho \, v' (\rho) \, E' (\rho)  \d\rho
  \end{flalign*}
  and insert the latter result in~\eqref{eq:86} to get, using again
  the Fundamental Theorem of Calculus,
  \begin{eqnarray*}
    &
    & F (\rho_2) - F (\rho_1)
      -
      v (\rho_2) \left( E (\rho_2) - E (\rho_1) \right)
      -
      \rho_1 \left( v (\rho_2) - v (\rho_1) \right) \, E' (\rho_1)
    \\
    & =
    & \int_{\rho_1}^{\rho_2} v' (\rho)
      \left(
      \left( E (\rho_1) -\rho_1 \, E' (\rho_1) \right)
      -
      \left( E (\rho) - \rho \, E' (\rho)\right)
      \right) \d\rho
    \\
    & \leq
    & 0
  \end{eqnarray*}
  where to get the latter inequality we exploit the fact that the map
  $\rho \mapsto E (\rho) - \rho \, E' (\rho)$ is non increasing for
  $\rho \in J$, thanks to the convexity of $E$ and to $\inf J \geq 0$.
\end{proofof}

\begin{lemma}
  \label{lem:R}
  Let~\ref{item:7} hold. Then, there exists a unique map
  $R \in \C1\left([\check{v}, \hat{v}] \times \widebar {\mathcal{W}};
    [0,1]\right)$ defined by the equality
  \begin{equation}
    \label{eq:26}
    v\left( R(V,w),w \right) = V
  \end{equation}
  and such that $\left( R (V,w),w \right) \in \Gamma$ for all
  $(V,w) \in [\check{v}, \hat{v}] \times W$.
\end{lemma}

\begin{proofof}{Lemma~\ref{lem:R}}
  Note that by~\ref{item:7}, for all
  $(V,w) \in [\check{v}, \hat{v}] \times \widebar {\mathcal{W}}$ there
  exists a unique $\rho \in [0,1]$ such that $v (\rho,w) = V$ and
  $(\rho,w)\in\Gamma$. Hence the map $R$ is well defined. Its $\C1$
  regularity follows from the Implicit Function Theorem, which can be
  applied due to~\ref{item:7}.
\end{proofof}

\begin{lemma}
  \label{lem:scorpo2}
  Let~\ref{item:7} hold and let $(E,F) \in \C1 (\Gamma; \reali^2)$ be
  an entropy - entropy flux pair as in~\eqref{eq:27}. Then, for any
  $\left(\rho^{-},w^{-}\right),\; \left(\rho^{+},w^{+}\right)\in
  \Gamma$, introducing
  $\hat\rho \coloneq R\left( v (\rho^+,w^+), w^- \right)$, with $R$ as
  in~\eqref{eq:26}, we have
  \begin{equation}
    \label{eq:82}
    F (\hat\rho, w^-) - v (\hat\rho, w^-) \, E(\hat\rho, w^-)
    =
    F (\rho^+, w^+) - v (\rho^+, w^+) \, E(\rho^+, w^+) \, .
  \end{equation}
\end{lemma}

Remark that in the latter equality
$v (\hat\rho, w^-) = v (\rho^+, w^+)$ by~\eqref{eq:26}.

\begin{proofof}{Lemma~\ref{lem:scorpo2}}
  For fixed arbitrary $(\rho^+, w^+) \in \Gamma$, define
  $H \in \C1(\Gamma; \reali)$ by
  \begin{displaymath}
    H (\rho,w)
    \coloneq
    F (\rho,w) - F (\rho^+,w^+)
    -
    v (\rho^+, w^+)
    \left( E (\rho,w) - E (\rho^+,w^+) \right) \,.
  \end{displaymath}
  Then, using the function $R$ defined by~\eqref{eq:26} in
  Lemma~\ref{lem:R}, the equality~\eqref{eq:82} can be rewritten as
  $H\left( R\left( v (\rho^+,w^+), w^- \right), w^- \right) = 0$.
  Thanks to~\eqref{eq:27}, simple computations yield
  \begin{eqnarray*}
    \nabla_{\rho,w} H (\rho,w)
    & =
    & \left( v (\rho,w) - v (\rho^+, w^+) \right) \;
      \nabla_{\rho,w} E (\rho,w)
      +
      \rho \, \partial_\rho E (\rho,w) \; \nabla_{\rho,w} v (\rho,w) \,.
  \end{eqnarray*}
  Introduce the $\C1$ curve $\gamma \colon [0,1] \to \Gamma$ by
  \begin{displaymath}
    \gamma (\theta)
    \coloneq
    \Bigl(
    \underbrace{R\left( v (\rho^+, w^+), w^+ + \theta (w^- - w^+) \right)}_{\gamma_\rho}
    \,,\;
    \underbrace{w^+ + \theta (w^- - w^+)}_{\gamma_w}
    \Bigr) \,.
  \end{displaymath}
  By the definition~\eqref{eq:26} of $R$,
  $v\left( \gamma (\theta) \right) = v (\rho^+, w^+)$ for all
  $\theta \in [0,1]$. Moreover,
  \begin{eqnarray*}
    H\left( R\left( v (\rho^+,w^+), w^- \right), w^- \right)
    & =
    & H\left( R\left( v (\rho^+,w^+), w^- \right), w^- \right)
      - H (\rho^+, w^+)
    \\
    & =
    & H\left( \gamma (1) \right) - H\left( \gamma (0) \right)
    \\
    & =
    & \int_0^1 \nabla_{\rho,w} H\left( \gamma (\theta) \right) \;
      \dot\gamma (\theta)\d\theta
    \\
    & =
    & \int_0^1
      \left(
      v\left( \gamma(\theta) \right) - v\left( \gamma (0) \right) \right)
      \nabla_{\rho,w} E\left( \gamma (\theta) \right)
      \; \dot\gamma (\theta) \d\theta
    \\
    &
    & +
      \int_0^1 \gamma_\rho (\theta) \,
      \partial_\rho E\left( \gamma (\theta) \right) \,
      \dfrac{\d{~}}{\d\theta} v\left( \gamma (\theta) \right) \d\theta
    \\
    & =
    & 0
  \end{eqnarray*}
  since both the latter summands vanish as a consequence of
  $v\left( \gamma (\theta) \right) = v (\rho^+, w^+)$.
\end{proofof}

\begin{proofof}{Theorem~\ref{thm:entropy_inequality}}
  By Remark~\ref{rem:id}, $(\widebar\rho^n, \widebar w^n) \in \Gamma$
  for all $n \in \naturali$. The Maximum Principle in
  Remark~\ref{rem:MaxP} implies that if
  $(\widebar\rho^n, \widebar w^n)$ attains values in $\pint{\Gamma}$
  then $\left(\rho^n (t), w^n (t)\right)$ is in $\pint{\Gamma}$ for
  all $t$. A straightforward argument extends this observation showing
  that if $(\widebar\rho^n, \widebar w^n) \in \Gamma$, then
  $\left(\rho^n (t), w^n (t)\right) \in \Gamma$ for all $t$.

  By~\textbf{Claim~2} in the proof of Theorem~\ref{thm:micro2macro},
  both $\tv\left( v^n\left( \rho^n (t), w^n (t) \right) \right)$ and
  $\tv\left(w^n (t) \right)$ are bounded uniformly in
  $n \in \naturali$ and $t \in \reali_+$. Hence, thanks to
  $\rho \mapsto v (\rho,w)$ being bi-Lipschitz uniformly in $w$ for
  $\left(\rho,w\right)\in\Gamma$, also $\tv \left( \rho^n (t) \right)$
  is bounded uniformly in $n$ and $t$.  Similarly, one proves that
  $t \mapsto \rho^n (t)$ is uniformly $\L1$-Lipschitz
  continuous. Hence, The Lipschitz continuity~\eqref{eq:88} is
  proved. Moreover, up to a subsequence, we have for all $t$ the
  strong convergence~\eqref{eq:14}, completing the first part of
  Theorem~\ref{thm:entropy_inequality}.

  Introduce a test function
  $\phi \in \Cc1 (\reali_+ \times \reali; \reali_+)$ and assume that
  $\spt\phi \subseteq [t_1, t_2] \times [x_1, x_2]$ for suitable
  $t_1,t_2,x_1,x_2$ with $t_2 > t_1 >0$ and $x_2 > x_1$. To obtain the
  proof of~\eqref{eq:entropy_inequality}, the key estimate is centered
  on the quantity
  \begin{eqnarray}
    \label{eq:65}
    &
    & \int_{\reali_+} \int_{\reali}
      \left(
      E(\rho^n, w^n) \; \partial_t \phi
      +
      F (\rho^n, w^n) \; \partial_x \phi
      \right) \d{x} \d{t}
    \\
    \nonumber
    \!\!\!\!\!\!
    & =
    & \underbrace{\int_{\reali_+} \int_{\reali}
      \left(
      \partial_t \left( E(\rho^n, w^n) \; \phi \right)
      +
      \partial_x \left( F (\rho^n, w^n) \; \phi \right)
      \right) \d{x} \d{t}}_{A}
      \underbrace{-
      \int_{\reali_+} \int_{\reali}
      \left(
      \partial_\rho E (\rho^n, w^n) \; \partial_t \rho^n \; \phi
      \right) \d{x} \d{t}}_{B} \,,
  \end{eqnarray}
  since $\rho^n,\; w^n$ are piecewise constant in $x$ and $w^n$ is
  piecewise constant also in $t$.

  Consider the latter terms $A$ and $B$ separately, using the
  notation~\eqref{eq:35}, \eqref{eq:61}, \eqref{eq:34},
  \eqref{eq:17}. In the case $I$ is bounded above/below, it is of use
  to introduce the notation
  \begin{eqnarray*}
    \widecheck I
    & =
    & \begin{cases}
      I\left(\widebar x^{n}\right)
      &\text{ if }\inf I\left(\widebar x^{n}\right)=-\infty
      \\
      I\left(\widebar x^{n}\right)\cup\left\{\min
      I\left(\widebar x^{n}\right)-1\right\}
      &\text{ if }\inf I\left(\widebar x^{n}\right)>-\infty
      \\
    \end{cases}
    \\
    x_{\min \widecheck I}^{n}(t)
    & =
    & -\infty,\quad\text{ if }\inf \widecheck I>-\infty
    \\
    x_{\max \widecheck I +1}^{n}(t)
    & =
    & +\infty,\quad\text{ if }\sup \widecheck I<+\infty
    \\
    \varphi\left(t,\pm\infty\right)
    & =
    & 0
  \end{eqnarray*}
  for $t \in \reali_+$. Using~\eqref{eq:23}, we obtain
  \begin{eqnarray*}
    A
    & =
    & \int_{\reali_+}
      \sum_{i \in\widecheck I}
      \int_{x^n_i (t)}^{x^n_{i+1} (t)}
      \left(
      \partial_t \left(
      E\left(\rho^n_i (t), \widebar w^n_i\right) \; \phi (t,x)
      \right)
      +
      \partial_x \left( F \left(\rho^n_i (t), \widebar w^n_i\right) \; \phi (t,x)\right)
      \right)
      \d{x} \d{t}
    \\
    & =
    & \sum_{i \in \widecheck I}
      \int_{\reali_+}
      F\left( \rho^n_i (t), \widebar w^n_i \right)
      \left(
      \phi \left(t, x^n_{i+1} (t)\right)
      -
      \phi \left(t, x^n_i (t)\right)
      \right)
      \d{t}
    \\
    &
    & +
      \sum_{i \in \widecheck I}
      \int_{\reali_+}
      E\left( \rho^n_i (t), \widebar w^n_i \right)
      \left(
      \dot x^n_i (t) \, \phi \left(t, x^n_i (t)\right)
      -
      \dot x^n_{i+1} (t) \, \phi \left(t, x^n_{i+1} (t)\right)
      \right)
      \d{t}
    \\
    & =
    & \sum_{i+1 \in I}
      \int_{\reali_+}
      \left(
      F\left( \rho^n_i (t), \widebar w^n_i \right)
      -
      F\left( \rho^n_{i+1} (t), \widebar w^n_{i+1} \right)
      \right)
      \phi \left(t, x^n_{i+1} (t)\right) \d{t}
    \\
    &
    & +
      \sum_{i+1 \in I}
      \int_{\reali_+}
      \left(
      E\left( \rho^n_{i+1} (t), \widebar w^n_{i+1} \right)
      -
      E\left( \rho^n_i (t), \widebar w^n_i \right)
      \right)
      v\left( \rho^n_{i+1} (t), \widebar w^n_{i+1} \right) \,
      \phi \left(t, x^n_{i+1} (t)\right)
      \d{t} \,.
  \end{eqnarray*}
  Consider the terms multiplied by
  $\phi \left(t, x^n_{i+1} (t)\right)$ in the latter two lines above,
  i.e.,
  \begin{eqnarray*}
    A_i (t)
    & \coloneq
    & -\left(    F\left( \rho^n_{i+1} (t), \widebar w^n_{i+1} \right)
      - F\left( \rho^n_i (t), \widebar w^n_i \right)\right)
    \\
    &
    & +v\left( \rho^n_{i+1} (t), \widebar w^n_{i+1} \right)
      \left(
      E\left( \rho^n_{i+1} (t), \widebar w^n_{i+1} \right)
      -
      E\left( \rho^n_i (t), \widebar w^n_i \right)
      \right)\,.
  \end{eqnarray*}
  Using the map $R$ in~\eqref{eq:26}, define
  \begin{equation}
    \label{eq:28}
    \widehat\rho^n_{i+1} (t)
    \coloneq
    R \left(v (\rho^n_{i+1} (t), \widebar w^n_{i+1}), \widebar w^n_i\right)
    \quad \text{ so that } \quad
    v (\widehat\rho^n_{i+1}, w^n_i) = v (\rho^n_{i+1}, w^n_{i+1}) \, .
  \end{equation}
  Lemma~\ref{lem:scorpo2} with
  $ (\rho^n_{i+1} (t), \widebar w^n_{i+1})$ as
  $\left(\rho^{+},w^{+}\right)$ and $\widebar w^n_{i} $ as $w^{-}$
  implies that
  \begin{eqnarray*}
    &
    & F\left( \rho^n_{i+1} (t), \widebar w^n_{i+1} \right)
      -v\left( \rho^n_{i+1} (t), \widebar w^n_{i+1} \right)
      E\left( \rho^n_{i+1} (t), \widebar w^n_{i+1} \right)
    \\
    &=
    & F\left( \widehat\rho^n_{i+1} (t), \widebar w^n_{i} \right)
      -v\left( \widehat\rho^n_{i+1} (t), \widebar w^n_{i} \right)
      E\left( \widehat\rho^n_{i+1} (t), \widebar w^n_{i} \right) \,.
  \end{eqnarray*}
  By~\ref{item:18} and~\eqref{eq:27}, Lemma~\ref{lem:scorpo1} can be
  applied to get
  \begin{eqnarray*}
    &
    & A_i (t)
    \\
    & =
    & -\left(
      F\left(\widehat\rho^n_{i+1} (t), \widebar w^n_i  \right)
      -
      F\left(\rho^n_i (t), \widebar w^n_i\right)
      -
      v\left(\widehat\rho^n_{i+1} (t), \widebar w^n_i  \right) \,
      \left(
      E\left(\widehat\rho^n_{i+1} (t), \widebar w^n_i \right)
      -
      E \left(\rho^n_i (t), \widebar w^n_i\right)
      \right)
      \right)
    \\
    & \geq
    & -\rho^n_i (t)
      \left(
      v\left( \widehat\rho^n_{i+1} (t), \widebar w^n_i \right)
      -v \left(\rho^n_i (t), \widebar w^n_i\right)
      \right)
      \partial_\rho E \left(\rho^n_i (t), \widebar w^n_i\right)
  \end{eqnarray*}
  Hence,
  \begin{eqnarray}
    \nonumber
    A
    & =
    & \sum_{i+1 \in I}
      \int_{\reali_+} A_i (t) \, \phi\left( t, x^n_{i+1} (t) \right) \d{t}
    \\
    \label{eq:81}
    & \geq
    & -\sum_{i+1 \in I}
      \int_{\reali_+}
      \rho^n_i (t)
      \left(v\left( \widehat\rho^n_{i+1} (t), \widebar w^n_i \right)
      - v \left(\rho^n_i (t), \widebar w^n_i\right)
      \right)
    \\
    \nonumber
    &
    & \qquad\qquad\qquad \times
      \partial_\rho E \left(\rho^n_i (t), \widebar w^n_i\right)
      \phi\left( t, x^n_{i+1} (t) \right)
      \d{t} \,.
  \end{eqnarray}
  To estimate the term $B$, assume $i, i+1 \in I$ and compute for
  later use
  \begin{flalign*}
    \dot \rho^n_i (t)
    & =
      -\dfrac{\rho^n_i (t)}{x^n_{i+1} (t) - x^n_i (t)}
      \left(
      v\left( \rho^n_{i+1} (t), \widebar w^n_{i+1} \right)
      -
      v\left( \rho^n_i (t) , \widebar w^n_i \right)
      \right)
    \\
    & =
      -\dfrac{\rho^n_i (t)}{x^n_{i+1} (t) - x^n_i (t)}
      \left(
      v\left( \widehat\rho^n_{i+1} (t), \widebar w^n_i \right)
      -
      v\left(\rho^n_i (t) , \widebar w^n_i \right)
      \right) \,.
    & [\text{By~\eqref{eq:28}}]
  \end{flalign*}
  Exploit the obtained expression to deal with the term $B$
  in~\eqref{eq:65} keeping in mind that if $I$ is bounded below or
  above one has respectively $\dot \rho_{\min I-1}^{n}=0$ and
  $\dot \rho_{\max I}^{n}=0$:
  \begin{eqnarray*}
    B
    & =
    & -
      \int_{\reali_+} \int_{\reali}
      \partial_\rho E \left(\rho^n (t,x), w^n (t,x)\right) \;
      \partial_t \rho^n (t,x)\; \phi (t,x)
      \d{x} \d{t}
    \\
    & =
    & -\sum_{i, i+1 \in I} \int_{\reali_+}
      \int_{x^n_i (t)}^{x^n_{i+1} (t)}
      \partial_\rho E \left(\rho^n_i (t), \widebar w^n_i\right) \,
      \dot \rho^n_i (t) \,
      \phi (t,x) \d{x} \d{t}
    \\
    & =
    & -\sum_{i, i+1 \in I} \int_{\reali_+}
      \int_{x^n_i (t)}^{x^n_{i+1} (t)}
      \partial_\rho E \left(\rho^n_i (t), \widebar w^n_i\right) \,
      \dot \rho^n_i (t) \,
      \phi \left(t,x^n_{i+1} (t)\right) \d{x} \d{t}
    \\
    &
    & -\sum_{i, i+1 \in I} \int_{\reali_+}
      \int_{x^n_i (t)}^{x^n_{i+1} (t)}
      \partial_\rho E \left(\rho^n_i (t), \widebar w^n_i\right) \,
      \dot \rho^n_i (t) \,
      \left( \phi (t,x) - \phi \left(t,x^n_{i+1} (t) \right) \right)
      \d{x} \d{t}
    \\
    & =
    & \underbrace{\sum_{i, i+1 \in I} \int_{\reali_+}
      \partial_\rho E \left(\rho^n_i (t), \widebar w^n_i\right) \,
      \rho^n_i (t)
      \left(
      v\left( \widehat\rho^n_{i+1} (t), \widebar w^n_i \right)
      -
      v\left( \rho^n_i (t) , \widebar w^n_i \right)
      \right)  \,
      \phi \left(t,x^n_{i+1} (t)\right) \d{t}}_{B_1}
    \\
    &
    & +
      \underbrace{
      \begin{array}[t]{@{}l}
        \displaystyle
        \sum_{i, i+1 \in I}
        \int_{\reali_+}
        \partial_\rho E \left(\rho^n_i (t), \widebar w^n_i\right) \,
        \left(
        v\left( \rho^n_{i+1} (t), \widebar w^n_{i+1} \right)
        -
        v\left( \rho^n_i (t) , \widebar w^n_i \right)
        \right)
        \\
        \displaystyle
        \qquad \qquad \times
        \dfrac{\rho^n_i (t)}{x^n_{i+1} (t) - x^n_i (t)}
        \int_{x^n_i (t)}^{x^n_{i+1} (t)}
        \left(
        \phi (t,x) - \phi \left(t,x^n_{i+1} (t) \right) \right)
        \d{x} \d{t} \,.
      \end{array}
      }_{B_2}
  \end{eqnarray*}
  Consider separately the two lines in the term $B_2$ in the sum
  above:
  \begin{flalign*}
    & \modulo{
      \sum_{i, i+1 \in I}
      \partial_\rho E \left(\rho^n_i (t), \widebar w^n_i\right) \,
      \left(
      v\left( \rho^n_{i+1} (t), \widebar w^n_{i+1} \right)
      -
      v\left( \rho^n_i (t) , \widebar w^n_i \right)
      \right)}
    \\
    & \leq
      \norma{\partial_\rho E}_{\L\infty ([0,1]\times\mathcal{W}; \reali)} \,
      \tv\left( v^n (t) \right)
    \\
    & \leq
      \norma{\partial_\rho E}_{\L\infty ([0,1]\times\mathcal{W}; \reali)} \,
      \Lip (v) \left(\tv (\widebar \rho) + \sum_{j=1}^{k}\tv (\widebar w_{j})\right) \,;
    & [\text{By~\eqref{eq:32}}]
    \\
    & \modulo{\dfrac{\rho^n_i (t)}{x^n_{i+1} (t) - x^n_i (t)}
      \int_{x^n_i (t)}^{x^n_{i+1} (t)}
      \left(
      \phi (t,x) - \phi \left(t,x^n_{i+1} (t) \right) \right)
      \d{x}}
    \\
    & \leq
      \norma{\partial_x\phi}_{\L\infty (\reali_+\times \reali; \reali)}
      \, \ell_n \,.
    & [\text{By~\eqref{eq:61}}]
  \end{flalign*}
  Hence, the term $B_2$ vanishes in the limit $n \to +\infty$.

  Note that~\eqref{eq:81} is equivalent to $A + B_{1 }\geq 0$. Hence,
  resuming from~\eqref{eq:65}, we have
  \begin{eqnarray*}
    \liminf_{n\to+\infty}
    \int_{\reali_+} \int_{\reali}
    \left(
    E(\rho^n, w^n) \; \partial_t \phi
    +
    F (\rho^n, w^n) \; \partial_x \phi
    \right) \d{x} \d{t}
    & =
    & \liminf_{n\to+\infty} (A + B_1 + B_2)
    \\
    & \geq
    & \liminf_{n\to+\infty} B_2
    \\
    & =
    & 0 \,.
  \end{eqnarray*}
  By the $\Lloc1$ convergence of $\rho^{n}$ in~\eqref{eq:14} and
  $w^{n}$ in~\ref{item:20} of Theorem~\ref{thm:micro2macro},
  \begin{eqnarray*}
    &
    & \int_{\reali_+} \int_{\reali}
      \left(
      E(\rho,w) \; \partial_t \phi
      +
      F (\rho, w) \; \partial_x \phi
      \right) \d{x} \d{t}
    \\
    & =
    & \lim_{n\to +\infty}
      \int_{\reali_+} \int_{\reali}
      \left(
      E(\rho^n, w^n) \; \partial_t \phi
      +
      F (\rho^n, w^n) \; \partial_x \phi
      \right) \d{x} \d{t}
    \\
    & \geq
    & 0 \,,
  \end{eqnarray*}
  completing the proof.
\end{proofof}

\subsubsection{Lagrangian coordinates}

It is of use to introduce the Lagrangian form of~\eqref{eq:1}, which
reads
\begin{equation}
  \label{eq:6}
  \left\{
    \begin{array}{l}
      \partial_t \tau - \partial_m v (1/\tau, \omega) = 0
      \\
      \partial_t \omega = 0 \,,
    \end{array}
  \right.
\end{equation}
obtained introducing the mass variable $m$ and the correspondence
$(\rho,w) \to (\tau,\omega)$ defined by
\begin{equation}
  \label{eq:11}
  \begin{array}{r@{\,}c@{\,}l}
    \tau (t,m)
    & \coloneq
    & \left.1\middle/\rho\left( t, x (t,m) \right)\right.
    \\
    \omega (t,m)
    & \coloneq
    & w\left( t, x (t,m) \right)
  \end{array}
  \quad \text{ where } \quad
  \begin{array}{r@{\,}c@{\,}l}
    \partial_x m (t,x)
    & =
    & \rho (t,x)
    \\
    \partial_t m (t,x)
    & =
    & - \rho (t,x) \, v\left( \rho (t,x), w (t,x) \right)
    \\
    m (0,x)
    & =
    & \int_0^x \rho (0,\xi) \d\xi\,.
  \end{array}
\end{equation}
Under assumption~\ref{item:7}, we express the the domain $\Gamma$ in
Lagrangian and Riemann coordinates as follows:
\begin{eqnarray*}
  \Gamma_{L}
  & =
  & \left\{
    \left(\tau,w\right) \in [1, +\infty\mathclose[ \times \widebar{\mathcal{W}}
    \colon
    \frac{1}{\widehat R(w)}\leq \tau\leq \frac{1}{\widecheck R(w)}\right\}
  \\
  \Gamma_R
  & =
  & [\widecheck v,\, \widehat v] \times \widebar{\mathcal{W}} \,.
\end{eqnarray*}
To any entropy - entropy flux pair $(E,F)$ in Eulerian coordinates,
corresponds an entropy - entropy flux pair $(E_L,F_L)$ in Lagrangian
coordinates connected by, see~\cite[Theorem~2]{MR885816},
\begin{displaymath}
  \begin{array}{r@{\,}c@{\,}l@{\qquad}r@{\,}c@{\,}l}
    E_L(\tau,\omega)
    & =
    & \tau \, E\left(\frac{1}{\tau},\omega\right)
    & F_L(\tau,\omega)
    & =
    & F\left(\frac{1}{\tau},\omega\right)
      -
      v\left(\frac{1}{\tau},\omega\right) \,
      E\left(\frac{1}{\tau},\omega\right)
    \\
    E(\rho,w)
    & =
    & \rho \, E_L\left(\frac{1}{\rho},w\right)
    & F(\rho,w)
    & =
    & F_L \left(\frac{1}{\rho},w\right)
      +
      \rho \, v\left(\rho,w\right) \,
      E_L\left(\frac{1}{\rho},w\right) \,.
  \end{array}
\end{displaymath}

\begin{remark}
  \label{rem:Econvex}
  \rm The map $(\tau,\omega) \mapsto E_L(\tau,\omega)$ is convex if
  and only if $(\rho,q) \mapsto E\left(\rho,\frac{q}{\rho}\right)$ is
  convex.  Indeed, to verify it in the present framework, introduce
  the entropy in the conserved Eulerian coordinates
  \begin{equation}
    \label{eq:40}
    \eta(\rho,q)
    \coloneq
    E\left(\rho,\frac{q}{\rho}\right) \,.
  \end{equation}
  For all $(\tau,\omega) \in \Gamma_{L}$ set $\rho = \frac{1}{\tau}$
  and $q = \frac{\omega}{\tau}$. For all $x,y\in\reali$, the identity
  \begin{displaymath}
    \begin{bmatrix}
      x
      & y
    \end{bmatrix}
    \, D^{2}\eta\left(\rho,q\right) \,
    \begin{bmatrix}
      x
      \\
      y
    \end{bmatrix}
    =
    \frac{1}{\rho^{3}}
    \,
    \begin{bmatrix}
      x
      & xq-\rho y
    \end{bmatrix}
    D^{2} E_L \left(\tau,\omega\right)
    \begin{bmatrix}
      x
      \\
      xq-\rho y
    \end{bmatrix}
  \end{displaymath}
  shows the equivalence.
\end{remark}

\begin{remark}
  \label{rem:convex1}
  \rm If $(\rho,q) \mapsto E(\rho,q/\rho)$ is convex, then
  $\rho \mapsto E(\rho,w)$ is convex. Indeed, introduce $\eta$ as
  in~\eqref{eq:40}. For all $(\rho, w) \in \Gamma$ set
  $q = \rho \, w$. simple computations yield
  \begin{displaymath}
    \partial^2_{\rho\rho} E (\rho,w)
    =
    \begin{bmatrix}
      1 \quad w^\intercal
    \end{bmatrix}
    \,
    D^2\eta (\rho,q)
    \,
    \begin{bmatrix}
      1
      \\
      w
    \end{bmatrix}
    \geq 0 \,.
  \end{displaymath}
\end{remark}

\begin{proposition}
  \label{prop:Baiti}
  In the same assumptions of Theorem~\ref{thm:final_uniqueness}, for
  any $M>0$ define
  \begin{displaymath}
    \mathcal{D}_{M}^{L}
    \coloneq
    \left\{
      (\tau,\omega) \in \Lloc1(\reali,\Gamma_{L})
      \colon
      \tv\left(v\left(1/\tau,\omega\right)\right) +
      \tv(\omega)
      \leq M
    \right\} \,.
  \end{displaymath}
  Then, there exists a map
  $S^{L} \colon \reali_+ \times \mathcal{D}_{M}^{L} \to
  \mathcal{D}_{M}^{L}$ satisfying~\ref{item:6}, \ref{item:25},
  \ref{item:26}, \ref{item:28} and~\ref{item:27} in
  Theorem~\ref{thm:BressanDeLellis} referred
  to~\eqref{eq:6}. Moreover, for piecewise constant initial data
  $(\widebar \tau, \widebar \omega)$, the trajectory
  $t \mapsto S_{t}^{L}(\widebar \tau, \widebar \omega)$ coincides, for
  $t$ small, with the juxtaposition of the Liu solutions to the
  Riemann problems for~\eqref{eq:6} at the points of jump.
\end{proposition}

Indeed, system~\eqref{eq:6} fits into the setting
of~\cite[Theorem~4.1]{MR2095821} in the particular case of zero
source, see also~\cite[Theorem~1.1]{MR1473859} which is however
limited to $\L1$. More precisely, the present fact that $w$ is a
vector rather than a scalar has no influence whatsoever on the proof.

The following proposition concludes the proof of the first part of
Theorem~\ref{thm:final_uniqueness}.

\begin{proposition}
  \label{prop:semiWagner}
  In the same assumptions of Theorem~\ref{thm:final_uniqueness}, there
  exists a map $S \colon \reali_+ \times \mathcal{D} \to \mathcal{D}$
  satisfying~\ref{item:6}, \ref{item:25}, \ref{item:26}, \ref{item:28}
  and~\ref{item:27} in Theorem~\ref{thm:BressanDeLellis} referred to
  system~\eqref{eq:1}. Moreover, for piecewise constant initial data
  $(\widebar \rho, \widebar w)$, the trajectory
  $t \mapsto S_{t}(\widebar \rho, \widebar w)$ coincides, for $t$
  small, with the gluing of the Liu solutions to the Riemann problems
  for~\eqref{eq:2} at the points of jump.
\end{proposition}

The proof is based on lengthy computations based on a careful use of
the Lagrangian $\to$ Eulerian variables/coordinates. For
$(\widebar\tau, \widebar\omega) \in \mathcal{D}^L_M$, let
$(\tau,\omega) (t) = S^L_t (\widebar\tau, \widebar\omega)$
solve~\eqref{eq:6}. Define
\begin{displaymath}
  \mathcal{X} (t,m)
  \coloneq
  \int_0^t v\left( \dfrac{1}{\tau (s,0)}, \omega (0) \right)
  +
  \int_0^m \tau (t, y) \d{y}
\end{displaymath}
and its inverse $\mathcal{M}$ with respect to the second variable, so
that for all $(t,m) \in \reali_+ \times \reali$
\begin{displaymath}
  \mathcal{M}\left( t, \mathcal{X} (t,m) \right) = m \,.
\end{displaymath}
Note that $v$ is continuous across stationary shocks for a.e.~$t$, so
that the first integral above is well defined.  Then, according
to~\eqref{eq:11}, the Lagrangian to Eulerian change of coordinates
reads
\begin{displaymath}
  \rho\left( t,x \right)
  \coloneq
  \dfrac{1}{\tau \left(t, \mathcal{M} (t,x)\right)}
  \qquad\qquad
  w (t,x)
  \coloneq
  \omega \left(t, \mathcal{M} (t,x)\right) \,.
\end{displaymath}
Thanks to the uniform bound on the total variation of
$(\widebar\rho,\widebar{w})$ in $\mathcal{D}$ and to the distance of
$\Gamma$ from vacuum, the above Lagrangian $\to$ Eulerian
transformation is proved to be bi-Lipschitz continuous with respect to
the $\L1$ distance on compact sets, see also~\cite{MR885816}.

\begin{proofof}{Theorem~\ref{thm:final_uniqueness}}
  By Proposition~\ref{prop:semiWagner}, system~\eqref{eq:2} generates
  a map $S$ that meets all the requirements~\ref{item:6}
  to~\ref{item:27} in Theorem~\ref{thm:BressanDeLellis}.

  Let $(\rho_\infty,w_\infty)$ denote the micro-macro limit solution
  constructed in Theorem~\ref{thm:micro2macro} consistent
  with~\ref{item:37}. From Theorem~\ref{thm:entropy_inequality},
  \eqref{eq:16} shows that at all times $(\rho_\infty,w_\infty)$
  attains values in $\Gamma$; \eqref{eq:83} proves that for all
  $t > 0$, $(\rho_\infty,w_\infty)(t) \in \mathcal{D}_M$ for a
  suitable $M$ and~\eqref{eq:88} ensures the $\L1$ Lipschitz
  continuity in time. By Theorem~\ref{thm:micro2macro}, we also know
  that $(\rho_\infty,w_\infty)$ solves~\eqref{eq:1} in the sense of
  Definition~\ref{def:sol}.

  Hence, $(\rho_\infty,w_\infty)$ satisfies~\ref{item:29}
  and~\ref{item:30} in Theorem~\ref{thm:BressanDeLellis}. We are left
  to verify~\ref{item:31}. For any $\Phi \in \C2 (\reali; \reali)$,
  recall $\widehat{R}$ from~\ref{item:7} and define the functions
  \begin{equation}
    \label{eq:90}
    \begin{array}{rcl}
      E (\rho,w)
      & \coloneq
      & \displaystyle
        \rho \int_\rho^{\widehat{R} (w)}
        \dfrac{1}{r^2} \, \Phi'\left( v (r,w) \right) \d{r}
      \\
      F (\rho,w)
      & \coloneq
      & \displaystyle
        - \Phi\left( v (\rho,w) \right)
        + \rho \, v (\rho,w) \int_\rho^{\widehat{R} (w)}
        \dfrac{1}{r^2} \, \Phi'\left( v (r,w) \right) \d{r} \,.
    \end{array}
  \end{equation}
  Straightforward computations ensure that $(E,F)$ is an entropy -
  entropy flux pair for~\eqref{eq:1}. Now choose $\Phi$ such that
  $\Phi'' \geq 0$, so that for all $w$ the map
  $\rho \mapsto E (\rho,w)$ is convex, thanks to
  $\partial_\rho v < 0$. Hence, we can rely
  on~\eqref{eq:entropy_inequality} in
  Theorem~\ref{thm:entropy_inequality}.

  Let $(\tau,\xi)$ be a point of approximate jump in
  $(\rho_\infty,w_\infty)$, so that the limit in~\ref{item:31} is
  satisfied by the map
  \begin{displaymath}
    (\mathcal{R},\mathcal{W}) (t,x)
    \coloneq
    \left\{
      \begin{array}{@{}r@{\qquad}r@{\,}c@{\,}l@{}}
        (\rho^-,w^-)
        & x
        & <
        & \xi+\lambda\,t
        \\
        (\rho^+,w^+)
        & x
        & >
        & \xi+\lambda\,t
      \end{array}
    \right.
  \end{displaymath}
  for suitable $\lambda \in \reali$ and
  $(\rho^+, w^-), (\rho^+, w^+) \in \Gamma$. The standard procedure
  in~\cite[Theorem~4.1]{MR1816648} shows that
  $(\mathcal{R},\mathcal{W})$ is a weak solution to~\eqref{eq:1} and
  satisfies the entropy inequality~\eqref{eq:entropy_inequality}.

  Introduce the flux $f (\rho,w) \coloneq \rho \, v (\rho,w)$.  We now
  prove that $(\mathcal{R},\mathcal{W})$ coincides with a trajectory
  of the semigroup $S$, starting from the equalities and inequality
  \begin{equation}
    \label{eq:89}
    \left\{
      \begin{array}{rcl}
        f (\rho^+, w^+) - f (\rho^-,w^-)
        & =
        & \lambda (\rho^+ - \rho^-)
        \\
        w^+ \, f (\rho^+, w^+) - w^- \, f (\rho^-,w^-)
        & =
        & \lambda (\rho^+ \, w^+ - \rho^- \, w^-)
        \\
        F(\rho^+ , w^+) - F(\rho^. , w^-)
        & \leq
        & \lambda \left( E(\rho^+ , w^+) - E(\rho^. , w^-)  \right)
      \end{array}
    \right.
  \end{equation}
  Assume first that $w^+ \neq w^-$. Multiply the first line above by
  $w^+$ and subtract it from the second line to get
  \begin{displaymath}
    (w^+ - w^-) \, \rho^- \, v (\rho^-,w^-)
    =
    \lambda \, \rho^- \, (w^+ - w^-)
  \end{displaymath}
  so that $\lambda = v (\rho^-, w^-)$ since $\rho^- \geq \delta >
  0$. Repeat the same argument exchanging the roles of the two lines
  in~\eqref{eq:89} to get $\lambda = v (\rho^+, w^+)$. Hence,
  $(\mathcal{R},\mathcal{W})$ is a wave of the second family and it
  coincides with a semigroup trajectory. Observe that in this case the
  last line in~\eqref{eq:89} is an equality.

  Assume now $w^+ = w^-$ and denote this common value by $w$. The
  first two equations in~\eqref{eq:89} are equivalent so that,
  using~\eqref{eq:90}, \eqref{eq:89} becomes:
  \begin{displaymath}
    \left\{
      \begin{array}{l}
        f (\rho^+, w)
        =
        f (\rho^+, w)
        +
        \lambda (\rho^+ - \rho^-)
        \\[12pt]
        - \Phi\left( v (\rho^+,w) \right) + \Phi\left( v (\rho^-,w) \right)
        +
        f (\rho^+, w)
        \int_{\rho^+}^{\widehat{R} (w)} \frac{\Phi'\left( v (r,w) \right)}{r^2}\d{r}
        - f (\rho^-, w)
        \int_{\rho^-}^{\widehat{R} (w)} \frac{\Phi'\left( v (r,w) \right)}{r^2}\d{r}
        \\
        \leq
        \lambda \, \rho^+
        \int_{\rho^+}^{\widehat{R} (w)} \frac{\Phi'\left( v (r,w) \right)}{r^2}\d{r}
        - \lambda \, \rho^-
        \int_{\rho^-}^{\widehat{R} (w)} \frac{\Phi'\left( v (r,w) \right)}{r^2}\d{r}
      \end{array}
    \right.
  \end{displaymath}
  and the latter line can be rewritten as
  \begin{gather*}
    - \Phi\left( v (\rho^+,w) \right) + \Phi\left( v (\rho^-,w) \right)
    - f (\rho^-, w)
    \int_{\rho^-}^{\rho^+} \frac{\Phi'\left( v (r,w) \right)}{r^2}\d{r}
    +
    \lambda \, \rho^-
    \int_{\rho^-}^{\rho^+} \frac{\Phi'\left( v (r,w) \right)}{r^2}\d{r}
    \leq
    0
    \\
    -\int_{\rho^-}^{\rho^+}
    \Phi'\left( v (r,w) \right) \, \partial_\rho v (r,w) \d{r}
    -\int_{\rho^-}^{\rho^+}
    \frac{\Phi'\left( v (r,w) \right)}{r^2}
    \left( f (\rho^-,w) - \lambda \, \rho^-\right) \d{r}
    \leq 0
    \\
    -\int_{\rho^-}^{\rho^+}
    \Phi'\left( v (r,w) \right)
    \frac{r^2 \, \partial_\rho v (r,w) + f (\rho^-,w) - \lambda\, \rho^-}{r^2} \d{r}
    \leq 0
    \\
    -\int_{\rho^-}^{\rho^+}
    \Phi'\left( v (r,w) \right)
    \frac{r \, f' (r,w) - f (r,w) + f (\rho^-,w) - \lambda\, \rho^-}{r^2} \d{r}
    \leq 0 \,.
  \end{gather*}
  Integrating by parts and using Rankine - Hugoniot conditions in the
  first term,
  \begin{eqnarray*}
    \underbrace{ \left[
    \Phi'\left( v (r,w) \right)
    \frac{f (r,w) - \left( f (\rho^-,w) + \lambda (r-\rho^-) \right)}{r}
    \right]_{\rho^-}^{\rho^+}}_{=0}
    \\
    +
    \int_{\rho^-}^{\rho^+}
    \underbrace{\Phi''\left( v (r,w) \right)}_{>0} \,
    \underbrace{\partial_\rho v (r,w)}_{<0} \,
    \frac{f (r,w) - \left( f (\rho^-,w) + \lambda (r-\rho^-) \right)}{r}
    \d{r}
    & \leq
    & 0 \,.
  \end{eqnarray*}
  Since the choice of $\Phi$ is arbitrary under the condition
  $\Phi'' \geq 0$, for all $r$ between $\rho^-$ and $\rho^+$,
  \begin{displaymath}
    \sgn(\rho^+ - \rho^-)
    \left( f (r,w) - \left( f (\rho^-,w) + \lambda (r-\rho^-) \right) \right)
    \geq 0 \,.
  \end{displaymath}
  This is the Liu condition, see
  e.g.~\cite[Formula~(4.43)]{MR1816648}, ensuring that
  $(\mathcal{R},\mathcal{W})$ is an entropic shock of the first family
  and, hence, coincides with a trajectory of the semigroup, completing
  the proof of~\ref{item:31}.
\end{proofof}

\subsection{Proofs Related to Section~\ref{sec:case-traffic-models}}
\label{sec:proofs-relat-sect}

\begin{proofof}{Theorem~\ref{thm:LWR}}
  We follow the proof of Theorem~\ref{thm:micro2macro}. First, we
  repeat Claim~1. Then, proceed substituting Claim~2 and Claim~3 as
  follows.

  \paragraph{$\star$ Claim~2: The total variation of
    $x \mapsto \rho^n (t,x)$ is bounded uniformly in $n \in \naturali$
    and $t \in \reali_+$.}

  We apply Lemma~\ref{lem:GRAZIANO} setting $u_i \coloneq \rho_i$, for
  $i\in I$. Indeed, consider first~\ref{item:12} in
  Lemma~\ref{lem:GRAZIANO}.  If $i < \sup I$,
  \begin{equation}
    \label{eq:21}
    \dot
    \rho^n_i(t)
    =
    -
    \frac{\ell_n\; \left(v\left(\rho_{i+1}^n(t)\right)-v\left(\rho_i^n(t)\right)\right)}
    {\left(x_{i+1}^n(t)-x_i^n(t)\right)^{2}} \,,
  \end{equation}
  while if $i = \sup I$, then $\dot \rho^n_i (t) = 0$. Hence,
  $\modulo{\dot \rho^n_i (t)} \leq 2 V_{\max}/\ell_n$,
  proving~\ref{item:12} in Lemma~\ref{lem:GRAZIANO} with
  $L = 2 V_{\max}/\ell_n$.

  Observe that
  $\sum_{i,i+1\in I} \modulo{\rho^n_{i+1} (0) - \rho^n_i (0)} \leq \tv
  \left(\rho^n(0)\right) \leq \tv (\widebar \rho)$, by
  Lemma~\ref{lem:Rn}, showing that~\ref{item:13} in
  Lemma~\ref{lem:GRAZIANO} holds.

  To verify~\ref{item:14} in Lemma~\ref{lem:GRAZIANO}, observe that if
  $\dot \rho^n_i(t) = 0$,~\ref{item:14} is trivially
  satisfied. Otherwise, by~\eqref{eq:21},
  $\sgn \left(\rho_{i+1}^n(t)-\rho_{i}^n(t)\right) = \sgn \dot
  \rho^n_i(t)\ne 0$ proving~\ref{item:14}.

  The application of the first part of Lemma~\ref{lem:GRAZIANO} yields
  \begin{displaymath}
    \sum_{i,i+1\in I} \modulo{\rho^n_{i+1} (t) - \rho^n_i (t)}
    \leq
    \sum_{i,i+1\in I} \modulo{\rho^n_{i+1} (0) - \rho^n_i (0)}
    + \frac{2V_{\max}}{\ell_n} \, t \,.
  \end{displaymath}
  To verify also~\eqref{eq:42}, note that if $I$ is unbounded above,
  then
  $\lim_{i \to +\infty} \modulo{\rho^n_{i+1} (t) - \rho^n_i (t)} =
  0$. Hence, by~\eqref{eq:21}, also
  $\lim_{i\to+\infty} \dot \rho^n_i (t) = 0$ and by the Dominated
  Convergence Theorem, we have
  $\lim_{i\to+\infty} \int_0^t \modulo{\dot \rho^n_i (\tau)}\d\tau =
  0$.  If $I$ is bounded above, \eqref{eq:42} trivially holds and the
  second part of Lemma~\ref{lem:GRAZIANO} then ensures
  also~\eqref{eq:41}, proving that
  \begin{displaymath}
    \sum_{i,i+1\in I} \modulo{\rho^n_{i+1} (t) - \rho^n_i (t)}
    \leq
    \sum_{i,i+1\in I} \modulo{\rho^n_{i+1} (0) - \rho^n_i (0)}
    \leq
    \tv \left(\rho^n (0)\right)
    =
    \tv\left(\widebar \rho^{n}\right)
  \end{displaymath}
  which is uniformly bounded by~\eqref{eq:78}. Hence, if $I$ is
  unbounded below, then
  $\tv\left(\rho^n (t)\right) = \sum_{i,i+1\in I} \modulo{\rho^n_{i+1}
    (t) - \rho^n_i (t)}$ is uniformly bounded. Otherwise, if $I$ is
  bounded below, then
  \begin{displaymath}
    \tv\left(\rho^n (t)\right)
    =
    \modulo{\rho^n_{\strut \inf I } (t)}+
    \sum_{i,i+1\in I} \modulo{\rho^n_{i+1} (t) - \rho^n_i (t)}
    \leq
    1 + \tv\left(\widebar \rho^{n}\right) \,.
  \end{displaymath}

  \paragraph{$\star$ Claim~3: The map $t \mapsto \rho^n (t)$ is
    Lipschitz continuous with respect to the $\L1 (\reali; \reali)$
    norm, uniformly in $n$.}

  We verify that the maps $x^n_i$ for $i \in I$ and $\rho^n_i$ for
  $i \in I$ (and setting $\rho_{\min I -1}^n =0$ whenever $I$ is
  bounded below) satisfy~\ref{item:150},~\ref{item:15}
  and~\ref{item:16} in
  Lemma~\ref{lem:ancoraGraziano}. Property~\ref{item:150} follows
  from~\eqref{eq:61}. Property~\ref{item:15} directly follows from
  Lemma~\ref{lem:ode}.

  To obtain the first bound in~\ref{item:16},
  \begin{eqnarray*}
    \sum_{i, i+1 \in I} \modulo{\dot \rho^n_i (t)} \;
    \left( x^n_{i+1} (t) - x^n_i (t)\right)
    & \leq
    & \Lip(v) \,
      \sum_{i,i+1 \in I}
      \frac{\ell_n\; \modulo{\rho_{i+1}^n(t)-\rho_i^n(t)}}
      {\left(x_{i+1}^n(t)-x_i^n(t)\right)^{2}}
      \left( x^n_{i+1} (t) - x^n_i (t)\right)
    \\
    & \leq
    & \Lip\left(v\right) \, \tv\left( \rho^n (t) \right)
  \end{eqnarray*}
  which is bounded uniformly in $n$ by Claim~2. To get the second
  bound in~\ref{item:16}, compute
  \begin{eqnarray*}
    \sum_{i+1 \in I}
    \modulo{\rho^n_{i+1} (t) - \rho^n_i (t)}\; \modulo{\dot x_{i+1} (t)}
    \leq
    \tv\left( \rho^n (t)  \right) \; V_{\max}
  \end{eqnarray*}
  which is bounded uniformly in $n$ by Claim~2, completing the proof
  of Claim~3.

  \paragraph{Conclusion.} An application of Helly's Theorem then
  ensures the convergence of $\rho^n(t)$ in $\Lloc1$ for any $t\ge 0$,
  up to a subsequence. Proceed as in Claim~5 in the proof of
  Theorem~\ref{thm:micro2macro} up to~\eqref{eq:25}, which in the
  present case simplifies to
  \begin{displaymath}
    \modulo{\int_{\reali_+} \int_{\reali}
      \left(
        \rho^n \, \partial_t \phi
        + \rho^n\, v (\rho^n) \, \partial_x \phi
      \right)
      \d{x} \d{t}
      + \int_{\reali} \widebar \rho^n (x) \, \phi (0,x) \d{x}}
    \to
    0 \quad \text{ as } n \to +\infty \,,
  \end{displaymath}
  proving that $\rho_\infty$ is a weak solution to~\eqref{eq:53}.

  Regarding the uniqueness of the limit, first note that the invariant
  domain $\Gamma$ here is essentially the interval $[0,1]$, so
  condition~\ref{item:37} is trivially satisfied.

  Next, we observe that in the proof of
  Theorem~\ref{thm:entropy_inequality}, the additional hypotheses
  imposed on $v$ over $\Gamma$ are required only in the proofs of
  Lemma~\ref{lem:R} and Lemma~\ref{lem:scorpo2}, which are used to
  compare states with distinct values of the Lagrangian marker $w$. In
  the case of the LWR model, where the velocity is independent of the
  Lagrangian marker, these two lemmas are no longer
  necessary. Instead, the argument relies solely on
  Lemma~\ref{lem:scorpo1}, which requires only Lipschitz regularity on
  $v$.

  Consequently, inequality~\eqref{eq:entropy_inequality} holds for any
  convex entropy $E(\rho)$ assuming only that $v$ is Lipschitz
  continuous and weakly decreasing. As a result, the micro-macro limit
  coincides with the unique Kru\v{z}kov solution, even in the presence
  of vacuum.
\end{proofof}

\begin{proofof}{Theorem~\ref{thm:ARZ}}
  Define $V_{\max} \coloneq \widehat w$. Then, from~\eqref{eq:54}
  and~\ref{item:1},
  $v \in \C{0,1} ([0,1]\times\mathcal{W}; [0, V_{\max}])$. It is
  immediate to verify that, setting $R^- (w) \coloneq -1$,
  $R^+ (w) \coloneq p^{-1} (w)$, \ref{item:18} holds, since $p$ is
  strictly increasing.

  Replacing $v$ with $\tilde v$ defined as
  \begin{equation}
    \label{eq:55}
    \widetilde{v} (\rho,w) \coloneq w-p (\rho) \,,
  \end{equation}
  system~\eqref{eq:52} is exactly a rewriting
  of~\eqref{eq:1}--\eqref{eq:55} and~\ref{item:34} is proved.

  Finally, note that the conditions $\widecheck w > \widehat v >0$ and
  $p$ strictly increasing ensure that $\Gamma$ is separated from
  vacuum, ensuring that Theorem~\ref{thm:final_uniqueness} applies,
  proving~\ref{item:36}.
\end{proofof}

\paragraph{Acknowledgments:} The authors were supported by the
INdAM-GNAMPA 2025 project \emph{``Modelli di traffico, di biologia e
  di dinamica dei gas basati su sistemi di equazioni iperboliche''}
and by the PRIN~2022 project \emph{Modeling, Control and Games through
  Partial Differential Equations} (D53D23005620006), funded by the
European Union - Next Generation EU.

\paragraph{Data Availability Statement.} No data sets were generated
or analyzed during this study.

\paragraph{Conflict of Interest Statement.} The authors have no
competing interests to declare that are relevant to the content of
this article.

{\small

  \bibliographystyle{abbrv}

  \bibliography{fgr}

@article{Kruzkov1970,
  author =       {Kru\v{z}kov, S. N.},
  fjournal =     {Matematicheski\u{\i} Sbornik. Novaya Seriya},
  issn =         {0368-8666},
  journal =      {Mat. Sb. (N.S.)},
  mrclass =      {35.37},
  mrnumber =     267257,
  mrreviewer =   {Z. Zielezny},
  pages =        {228--255},
  title =        {First order quasilinear equations with several
                  independent variables},
  volume =       {81(123)},
  year =         1970
}

@inproceedings{Lebacque2007GenericSO,
  title =        {Generic Second Order Traffic Flow Modelling},
  author =       {Jean-Patrick Lebacque and Salim Mammar and Habib
                  Haj-Salem},
  year =         2007,
  url =          {https://api.semanticscholar.org/CorpusID:127399857},
  booktitle =    {Proceeding of ISTTT (International Symposium on
                  Transportation and Traffic Flow Theory)},
  pages =        {755-776},
  editor =       {Allsop, R. E. and Bell, M. G. H. and Heydecker,
                  B. G.},
  publisher =    {Elsevier},
  address =      {London}
}

@article {LighthillWhitham,
  AUTHOR =       {Lighthill, Michael J. and Whitham, Gerald B.},
  TITLE =        {On kinematic waves. {I}{I}. {A} theory of traffic
                  flow on long crowded roads},
  JOURNAL =      {Proc. Roy. Soc. London. Ser. A.},
  VOLUME =       229,
  YEAR =         1955,
  PAGES =        {317--345},
  MRCLASS =      {76.0X},
  MRNUMBER =     {17,310a},
  MRREVR =       {W. Prager},
}

@article {LiuCondition,
  AUTHOR =       {Liu, Tai Ping},
  TITLE =        {The entropy condition and the admissibility of
                  shocks},
  JOURNAL =      {J. Math. Anal. Appl.},
  FJOURNAL =     {Journal of Mathematical Analysis and Applications},
  VOLUME =       53,
  YEAR =         1976,
  NUMBER =       1,
  PAGES =        {78--88},
  ISSN =         {0022-247x},
  MRCLASS =      {35L65},
  MRNUMBER =     {0387830 (52 \#8669)},
  MRREVIEWER =   {J. Smoller},
}

@book {MR1014685,
  AUTHOR =       {Ziemer, William P.},
  TITLE =        {Weakly differentiable functions},
  SERIES =       {Graduate Texts in Mathematics},
  VOLUME =       120,
  NOTE =         {Sobolev spaces and functions of bounded variation},
  PUBLISHER =    {Springer-Verlag, New York},
  YEAR =         1989,
  PAGES =        {xvi+308},
  ISBN =         {0-387-97017-7},
  MRCLASS =      {46E35},
  MRNUMBER =     1014685,
  MRREVIEWER =   {V.\ M.\ Gol\cprime dshte\u{\i}n},
  DOI =          {10.1007/978-1-4612-1015-3},
  URL =          {https://doi.org/10.1007/978-1-4612-1015-3},
}

@article {MR129013,
  AUTHOR =       {Gazis, Denos C. and Herman, Robert and Rothery,
                  Richard W.},
  TITLE =        {Nonlinear follow-the-leader models of traffic flow},
  JOURNAL =      {Operations Res.},
  FJOURNAL =     {Operations Research},
  VOLUME =       9,
  YEAR =         1961,
  PAGES =        {545--567},
  ISSN =         {0030-364X},
  MRCLASS =      {90.30},
  MRNUMBER =     129013,
  MRREVIEWER =   {R. B. Potts},
  DOI =          {10.1287/opre.9.4.545},
  URL =          {https://doi.org/10.1287/opre.9.4.545},
}

@article {MR1473859,
  AUTHOR =       {Baiti, Paolo and Jenssen, Helge Kristian},
  TITLE =        {Well-posedness for a class of {$2\times2$}
                  conservation laws with {$L^\infty$} data},
  JOURNAL =      {J. Differential Equations},
  FJOURNAL =     {Journal of Differential Equations},
  VOLUME =       140,
  YEAR =         1997,
  NUMBER =       1,
  PAGES =        {161--185},
  ISSN =         {0022-0396,1090-2732},
  MRCLASS =      {35L65},
  MRNUMBER =     1473859,
  MRREVIEWER =   {Christophe\ Cheverry},
  DOI =          {10.1006/jdeq.1997.3308},
  URL =          {https://doi.org/10.1006/jdeq.1997.3308},
}

@article {MR1634652,
  AUTHOR =       {Bressan, Alberto and Shen, Wen},
  TITLE =        {Uniqueness for discontinuous {ODE} and conservation
                  laws},
  JOURNAL =      {Nonlinear Anal.},
  FJOURNAL =     {Nonlinear Analysis. Theory, Methods \&
                  Applications. An International Multidisciplinary
                  Journal},
  VOLUME =       34,
  YEAR =         1998,
  NUMBER =       5,
  PAGES =        {637--652},
  ISSN =         {0362-546X,1873-5215},
  MRCLASS =      {34A12 (34A99 35L65)},
  MRNUMBER =     1634652,
  MRREVIEWER =   {Denis\ Serre},
  DOI =          {10.1016/S0362-546X(97)00590-7},
  URL =          {https://doi.org/10.1016/S0362-546X(97)00590-7},
}

@article {MR1750085,
  AUTHOR =       {Aw, A. and Rascle, M.},
  TITLE =        {Resurrection of ``second order'' models of traffic
                  flow},
  JOURNAL =      {SIAM J. Appl. Math.},
  FJOURNAL =     {SIAM Journal on Applied Mathematics},
  VOLUME =       60,
  YEAR =         2000,
  NUMBER =       3,
  PAGES =        {916--938},
  ISSN =         {0036-1399},
  MRCLASS =      {35L65 (90B06)},
  MRNUMBER =     1750085,
  MRREVIEWER =   {Yu. G. Rykov},
  DOI =          {10.1137/S0036139997332099},
  URL =          {https://doi.org/10.1137/S0036139997332099},
}

@article {MR1787080,
  AUTHOR =       {Bianchini, Stefano},
  TITLE =        {The semigroup generated by a {T}emple class system
                  with non-convex flux function},
  JOURNAL =      {Differential Integral Equations},
  FJOURNAL =     {Differential and Integral Equations. An
                  International Journal for Theory \& Applications},
  VOLUME =       13,
  YEAR =         2000,
  NUMBER =       {10-12},
  PAGES =        {1529--1550},
  ISSN =         {0893-4983},
  MRCLASS =      {35L65 (35D05 35L67 47H20)},
  MRNUMBER =     1787080,
  MRREVIEWER =   {Roberto\ Natalini},
}

@book {MR1816648,
  AUTHOR =       {Bressan, Alberto},
  TITLE =        {Hyperbolic systems of conservation laws},
  SERIES =       {Oxford Lecture Series in Mathematics and its
                  Applications},
  VOLUME =       20,
  PUBLISHER =    {Oxford University Press, Oxford},
  YEAR =         2000,
  PAGES =        {xii+250},
  ISBN =         {0-19-850700-3},
  MRCLASS =      {35-02 (35B35 35L65)},
  MRNUMBER =     1816648,
  MRREVIEWER =   {Denis Serre},
}

@article {MR2049028,
  AUTHOR =       {Bagnerini, P. and Rascle, M.},
  TITLE =        {A multiclass homogenized hyperbolic model of traffic
                  flow},
  JOURNAL =      {SIAM J. Math. Anal.},
  FJOURNAL =     {SIAM Journal on Mathematical Analysis},
  VOLUME =       35,
  YEAR =         2003,
  NUMBER =       4,
  PAGES =        {949--973},
  ISSN =         {0036-1410},
  MRCLASS =      {35B27 (35L65 49J24)},
  MRNUMBER =     2049028,
  MRREVIEWER =   {Thierry Goudon},
  DOI =          {10.1137/S0036141002411490},
  URL =          {https://doi.org/10.1137/S0036141002411490},
}

@article {MR2095821,
  AUTHOR =       {Guerra, Graziano},
  TITLE =        {Well-posedness for a scalar conservation law with
                  singular nonconservative source},
  JOURNAL =      {J. Differential Equations},
  FJOURNAL =     {Journal of Differential Equations},
  VOLUME =       206,
  YEAR =         2004,
  NUMBER =       2,
  PAGES =        {438--469},
  ISSN =         {0022-0396,1090-2732},
  MRCLASS =      {35L60 (35B30 35L45 35L65)},
  MRNUMBER =     2095821,
  MRREVIEWER =   {Tong\ Li},
  DOI =          {10.1016/j.jde.2004.04.008},
  URL =          {https://doi.org/10.1016/j.jde.2004.04.008},
}

@book {MR2378550,
  AUTHOR =       {LeVeque, Randall J.},
  TITLE =        {Finite difference methods for ordinary and partial
                  differential equations},
  NOTE =         {Steady-state and time-dependent problems},
  PUBLISHER =    {SIAM, Philadelphia, PA},
  YEAR =         2007,
  PAGES =        {xvi+341},
  ISBN =         {978-0-898716-29-0},
  MRCLASS =      {65L12 (35A35 65-01 65M06 65N06)},
  MRNUMBER =     2378550,
  MRREVIEWER =   {G.\ W.\ Hedstrom},
  DOI =          {10.1137/1.9780898717839},
  URL =          {https://doi.org/10.1137/1.9780898717839},
}

@article {MR2405850,
  AUTHOR =       {Godvik, Marte and Hanche-Olsen, Harald},
  TITLE =        {Existence of solutions for the {A}w-{R}ascle traffic
                  flow model with vacuum},
  JOURNAL =      {J. Hyperbolic Differ. Equ.},
  FJOURNAL =     {Journal of Hyperbolic Differential Equations},
  VOLUME =       5,
  YEAR =         2008,
  NUMBER =       1,
  PAGES =        {45--63},
  ISSN =         {0219-8916},
  MRCLASS =      {35L65 (35L67 90B20)},
  MRNUMBER =     2405850,
  MRREVIEWER =   {Michael Herty},
  DOI =          {10.1142/S0219891608001428},
  URL =          {https://doi.org/10.1142/S0219891608001428},
}

@article {MR2678055,
  AUTHOR =       {Colombo, Rinaldo M. and Marcellini, Francesca and
                  Rascle, Michel},
  TITLE =        {A 2-phase traffic model based on a speed bound},
  JOURNAL =      {SIAM J. Appl. Math.},
  FJOURNAL =     {SIAM Journal on Applied Mathematics},
  VOLUME =       70,
  YEAR =         2010,
  NUMBER =       7,
  PAGES =        {2652--2666},
  ISSN =         {0036-1399},
  MRCLASS =      {35L65 (49Q20 90B20)},
  MRNUMBER =     2678055,
  MRREVIEWER =   {Magali L\'{e}cureux-Mercier},
  DOI =          {10.1137/090752468},
  URL =          {https://doi.org/10.1137/090752468},
}

@article {MR2765651,
  AUTHOR =       {Blandin, S. and Work, D. and Goatin, P. and Piccoli,
                  B. and Bayen, A.},
  TITLE =        {A general phase transition model for vehicular
                  traffic},
  JOURNAL =      {SIAM J. Appl. Math.},
  FJOURNAL =     {SIAM Journal on Applied Mathematics},
  VOLUME =       71,
  YEAR =         2011,
  NUMBER =       1,
  PAGES =        {107--127},
  ISSN =         {0036-1399,1095-712X},
  MRCLASS =      {35L65 (35F25 65M25 90B20)},
  MRNUMBER =     2765651,
  MRREVIEWER =   {Giuseppe\ Maria\ Coclite},
  DOI =          {10.1137/090754467},
  URL =          {https://doi.org/10.1137/090754467},
}

@article {MR3231191,
  AUTHOR =       {Fan, Shimao and Herty, Michael and Seibold,
                  Benjamin},
  TITLE =        {Comparative model accuracy of a data-fitted
                  generalized {A}w-{R}ascle-{Z}hang model},
  JOURNAL =      {Netw. Heterog. Media},
  FJOURNAL =     {Networks and Heterogeneous Media},
  VOLUME =       9,
  YEAR =         2014,
  NUMBER =       2,
  PAGES =        {239--268},
  ISSN =         {1556-1801},
  MRCLASS =      {35L65 (90B20 91B74)},
  MRNUMBER =     3231191,
  MRREVIEWER =   {Paulo Amorim},
  DOI =          {10.3934/nhm.2014.9.239},
  URL =          {https://doi.org/10.3934/nhm.2014.9.239},
}

@article {MR3356989,
  AUTHOR =       {Di Francesco, M. and Rosini, M. D.},
  TITLE =        {Rigorous derivation of nonlinear scalar conservation
                  laws from follow-the-leader type models via many
                  particle limit},
  JOURNAL =      {Arch. Ration. Mech. Anal.},
  FJOURNAL =     {Archive for Rational Mechanics and Analysis},
  VOLUME =       217,
  YEAR =         2015,
  NUMBER =       3,
  PAGES =        {831--871},
  ISSN =         {0003-9527},
  MRCLASS =      {35L65 (35L45 37K05)},
  MRNUMBER =     3356989,
  MRREVIEWER =   {Yongqian Zhang},
  DOI =          {10.1007/s00205-015-0843-4},
  URL =          {https://doi.org/10.1007/s00205-015-0843-4},
}

@book {MR3443431,
  AUTHOR =       {Holden, Helge and Risebro, Nils Henrik},
  TITLE =        {Front tracking for hyperbolic conservation laws},
  SERIES =       {Applied Mathematical Sciences},
  VOLUME =       152,
  EDITION =      {Second},
  PUBLISHER =    {Springer, Heidelberg},
  YEAR =         2015,
  PAGES =        {xiv+515},
  ISBN =         {978-3-662-47506-5; 978-3-662-47507-2},
  MRCLASS =      {35-02 (35B30 35L45 35L65 35Q53 65-02)},
  MRNUMBER =     3443431,
  DOI =          {10.1007/978-3-662-47507-2},
  URL =          {https://doi.org/10.1007/978-3-662-47507-2},
}

@article {MR3460622,
  AUTHOR =       {Andreianov, Boris and Donadello, Carlotta and
                  Rosini, Massimiliano Daniele},
  TITLE =        {A second-order model for vehicular traffics with
                  local point constraints on the flow},
  JOURNAL =      {Math. Models Methods Appl. Sci.},
  FJOURNAL =     {Mathematical Models and Methods in Applied Sciences},
  VOLUME =       26,
  YEAR =         2016,
  NUMBER =       4,
  PAGES =        {751--802},
  ISSN =         {0218-2025,1793-6314},
  MRCLASS =      {35L65 (90B20)},
  MRNUMBER =     3460622,
  DOI =          {10.1142/S0218202516500172},
  URL =          {https://doi.org/10.1142/S0218202516500172},
}

@article {MR3562902,
  AUTHOR =       {Di Francesco, Marco and Fagioli, Simone and Rosini,
                  Massimiliano D.},
  TITLE =        {Many particle approximation of the
                  {A}w-{R}ascle-{Z}hang second order model for
                  vehicular traffic},
  JOURNAL =      {Math. Biosci. Eng.},
  FJOURNAL =     {Mathematical Biosciences and Engineering. MBE},
  VOLUME =       14,
  YEAR =         2017,
  NUMBER =       1,
  PAGES =        {127--141},
  ISSN =         {1547-1063},
  MRCLASS =      {35L65 (35L45 90B20)},
  MRNUMBER =     3562902,
  DOI =          {10.3934/mbe.2017009},
  URL =          {https://doi.org/10.3934/mbe.2017009},
}

@article {MR3657114,
  AUTHOR =       {Marcellini, Francesca},
  TITLE =        {Existence of solutions to a boundary value problem
                  for a phase transition traffic model},
  JOURNAL =      {Netw. Heterog. Media},
  FJOURNAL =     {Networks and Heterogeneous Media},
  VOLUME =       12,
  YEAR =         2017,
  NUMBER =       2,
  PAGES =        {259--275},
  ISSN =         {1556-1801},
  MRCLASS =      {35L65 (90B20)},
  MRNUMBER =     3657114,
  DOI =          {10.3934/nhm.2017011},
  URL =          {https://doi.org/10.3934/nhm.2017011},
}

@article {MR3668358,
  AUTHOR =       {Garavello, Mauro and Marcellini, Francesca},
  TITLE =        {The {R}iemann problem at a junction for a phase
                  transition traffic model},
  JOURNAL =      {Discrete Contin. Dyn. Syst.},
  FJOURNAL =     {Discrete and Continuous Dynamical Systems},
  VOLUME =       37,
  YEAR =         2017,
  NUMBER =       10,
  PAGES =        {5191--5209},
  ISSN =         {1078-0947,1553-5231},
  MRCLASS =      {35L65 (82C26 90B20)},
  MRNUMBER =     3668358,
  DOI =          {10.3934/dcds.2017225},
  URL =          {https://doi.org/10.3934/dcds.2017225},
}

@article {MR3674095,
  AUTHOR =       {Garavello, Mauro and Marcellini, Francesca},
  TITLE =        {The {G}odunov method for a 2-phase model},
  JOURNAL =      {Commun. Appl. Ind. Math.},
  FJOURNAL =     {Communications in Applied and Industrial
                  Mathematics},
  VOLUME =       8,
  YEAR =         2017,
  NUMBER =       1,
  PAGES =        {149--164},
  ISSN =         {2038-0909},
  MRCLASS =      {65M08 (35L65 90B20)},
  MRNUMBER =     3674095,
  DOI =          {10.1515/caim-2017-0008},
  URL =          {https://doi.org/10.1515/caim-2017-0008},
}

@article {MR3721873,
  AUTHOR =       {Holden, Helge and Risebro, Nils Henrik},
  TITLE =        {The continuum limit of {F}ollow-the-{L}eader
                  models---a short proof},
  JOURNAL =      {Discrete Contin. Dyn. Syst.},
  FJOURNAL =     {Discrete and Continuous Dynamical Systems},
  VOLUME =       38,
  YEAR =         2018,
  NUMBER =       2,
  PAGES =        {715--722},
  ISSN =         {1078-0947,1553-5231},
  MRCLASS =      {35L02 (35Q35 82B21)},
  MRNUMBER =     3721873,
  DOI =          {10.3934/dcds.2018031},
  URL =          {https://doi.org/10.3934/dcds.2018031},
}

@article {MR3780449,
  AUTHOR =       {Colombo, Rinaldo M. and Guerra, Graziano},
  TITLE =        {Conservation laws with coinciding smooth solutions
                  but different conserved variables},
  JOURNAL =      {Z. Angew. Math. Phys.},
  FJOURNAL =     {Zeitschrift f\"{u}r Angewandte Mathematik und
                  Physik. ZAMP.  Journal of Applied Mathematics and
                  Physics. Journal de Math\'{e}matiques et de Physique
                  Appliqu\'{e}es},
  VOLUME =       69,
  YEAR =         2018,
  NUMBER =       2,
  PAGES =        {Paper No. 47, 19},
  ISSN =         {0044-2275},
  MRCLASS =      {35L65 (35Q35 76N99)},
  MRNUMBER =     3780449,
  DOI =          {10.1007/s00033-018-0942-9},
  URL =          {https://doi.org/10.1007/s00033-018-0942-9},
}

@article {MR3845580,
  AUTHOR =       {Holden, Helge and Risebro, Nils Henrik},
  TITLE =        {Follow-the-leader models can be viewed as a
                  numerical approximation to the
                  {L}ighthill-{W}hitham-{R}ichards model for traffic
                  flow},
  JOURNAL =      {Netw. Heterog. Media},
  FJOURNAL =     {Networks and Heterogeneous Media},
  VOLUME =       13,
  YEAR =         2018,
  NUMBER =       3,
  PAGES =        {409--421},
  ISSN =         {1556-1801,1556-181X},
  MRCLASS =      {90B20 (35F31 82B21)},
  MRNUMBER =     3845580,
  MRREVIEWER =   {Addolorata\ Marasco},
  DOI =          {10.3934/nhm.2018018},
  URL =          {https://doi.org/10.3934/nhm.2018018},
}

@article {MR4080506,
  AUTHOR =       {Garavello, Mauro and Marcellini, Francesca},
  TITLE =        {Global weak solutions to the {C}auchy problem for a
                  two-phase model at a node},
  JOURNAL =      {SIAM J. Math. Anal.},
  FJOURNAL =     {SIAM Journal on Mathematical Analysis},
  VOLUME =       52,
  YEAR =         2020,
  NUMBER =       2,
  PAGES =        {1567--1590},
  ISSN =         {0036-1410,1095-7154},
  MRCLASS =      {35L65 (35D30 35L45 90B20)},
  MRNUMBER =     4080506,
  MRREVIEWER =   {Andrey\ Alexandrovich\ Dryazhenkov},
  DOI =          {10.1137/19M1265041},
  URL =          {https://doi.org/10.1137/19M1265041},
}

@article {MR4172835,
  AUTHOR =       {Marcellini, Francesca},
  TITLE =        {The follow-the-leader model without a leader: an
                  infinite-dimensional {C}auchy problem},
  JOURNAL =      {J. Math. Anal. Appl.},
  FJOURNAL =     {Journal of Mathematical Analysis and Applications},
  VOLUME =       495,
  YEAR =         2021,
  NUMBER =       1,
  PAGES =        {Paper No. 124664, 21},
  ISSN =         {0022-247X},
  MRCLASS =      {34A33 (34G20 35L65 47H10 90B20)},
  MRNUMBER =     4172835,
  MRREVIEWER =   {Kayyunnapara Thomas Joseph},
  DOI =          {10.1016/j.jmaa.2020.124664},
  URL =          {https://doi.org/10.1016/j.jmaa.2020.124664},
}

@incollection {MR4362553,
  AUTHOR =       {Liard, Thibault and Marcellini, Francesca and
                  Piccoli, Benedetto},
  TITLE =        {The {R}iemann problem for the {G}{A}{R}{Z} model
                  with a moving constraint},
  BOOKTITLE =    {Hyperbolic problems: theory, numerics, applications},
  SERIES =       {AIMS Ser. Appl. Math.},
  VOLUME =       10,
  PAGES =        {524--530},
  PUBLISHER =    {Am. Inst. Math. Sci. (AIMS), Springfield, MO},
  YEAR =         {[2020] \copyright 2020},
  MRCLASS =      {35L65},
  MRNUMBER =     4362553,
}

@article {MR4582135,
  AUTHOR =       {Goatin, Paola and W\"{u}rth, Alexandra},
  TITLE =        {The initial boundary value problem for second order
                  traffic flow models with vacuum: existence of
                  entropy weak solutions},
  JOURNAL =      {Nonlinear Anal.},
  FJOURNAL =     {Nonlinear Analysis. Theory, Methods \&
                  Applications. An International Multidisciplinary
                  Journal},
  VOLUME =       233,
  YEAR =         2023,
  PAGES =        {113295, 35},
  ISSN =         {0362-546X},
  MRCLASS =      {35L65 (90B20)},
  MRNUMBER =     4582135,
  DOI =          {10.1016/j.na.2023.113295},
  URL =          {https://doi.org/10.1016/j.na.2023.113295},
}

@article {MR4661213,
  AUTHOR =       {Bressan, Alberto and De Lellis, Camillo},
  TITLE =        {A remark on the uniqueness of solutions to
                  hyperbolic conservation laws},
  JOURNAL =      {Arch. Ration. Mech. Anal.},
  FJOURNAL =     {Archive for Rational Mechanics and Analysis},
  VOLUME =       247,
  YEAR =         2023,
  NUMBER =       6,
  PAGES =        {Paper No. 106, 12},
  ISSN =         {0003-9527,1432-0673},
  MRCLASS =      {35L65},
  MRNUMBER =     4661213,
  MRREVIEWER =   {Qin\ Zhao},
  DOI =          {10.1007/s00205-023-01936-y},
  URL =          {https://doi.org/10.1007/s00205-023-01936-y},
}

@article {MR4690554,
  AUTHOR =       {Bressan, Alberto and Guerra, Graziano},
  TITLE =        {Unique solutions to hyperbolic conservation laws
                  with a strictly convex entropy},
  JOURNAL =      {J. Differential Equations},
  FJOURNAL =     {Journal of Differential Equations},
  VOLUME =       387,
  YEAR =         2024,
  PAGES =        {432--447},
  ISSN =         {0022-0396,1090-2732},
  MRCLASS =      {35L65 (35A02)},
  MRNUMBER =     4690554,
  DOI =          {10.1016/j.jde.2024.01.005},
  URL =          {https://doi.org/10.1016/j.jde.2024.01.005},
}

@article {MR885816,
  AUTHOR =       {Wagner, David H.},
  TITLE =        {Equivalence of the {E}uler and {L}agrangian
                  equations of gas dynamics for weak solutions},
  JOURNAL =      {J. Differential Equations},
  FJOURNAL =     {Journal of Differential Equations},
  VOLUME =       68,
  YEAR =         1987,
  NUMBER =       1,
  PAGES =        {118--136},
  ISSN =         {0022-0396,1090-2732},
  MRCLASS =      {35L65 (35Q99 76N15)},
  MRNUMBER =     885816,
  MRREVIEWER =   {Reza\ Malek-Madani},
  DOI =          {10.1016/0022-0396(87)90188-4},
  URL =          {https://doi.org/10.1016/0022-0396(87)90188-4},
}

@article {Richards,
  AUTHOR =       {Richards, Paul I.},
  TITLE =        {Shock waves on the highway},
  JOURNAL =      {Operations Res.},
  VOLUME =       4,
  YEAR =         1956,
  PAGES =        {42--51},
  MRCLASS =      {90.0X},
  MRNUMBER =     {17,761b},
  MRREVR =       {G. Newell},
}

@article{Zhang2002,
  title =        "A non-equilibrium traffic model devoid of gas-like
                  behavior",
  journal =      "Transportation Research Part B: Methodological",
  volume =       36,
  number =       3,
  pages =        "275 - 290",
  year =         2002,
  issn =         "0191-2615",
  doi =          "10.1016/S0191-2615(00)00050-3",
  url =
                  "http://www.sciencedirect.com/science/article/pii/S0191261500000503",
  author =       "H.M. Zhang"
}

@misc{difrancesco2026,
  title =        {The Follow-the-Leader scheme with non-monotone
                  velocity},
  author =       {Di Francesco, Marco},
  year =         2026,
  eprint =       {2607.28195},
  note =         {arXiv, 2607.28195},
  primaryClass = {math.AP},
  url =          {https://arxiv.org/abs/2607.28195},
}

@misc{fan2017collapsedgeneralizedawrasclezhangmodel,
  title =        {A Collapsed Generalized {A}w-{R}ascle-{Z}hang Model
                  and Its Model Accuracy},
  author =       {Shimao Fan and Ye Sun and Benedetto Piccoli and
                  Benjamin Seibold and Daniel B. Work},
  year =         2017,
  eprint =       {1702.03624},
  note =         {arXiv, 1702.03624},
  primaryClass = {physics.soc-ph},
  url =          {https://arxiv.org/abs/1702.03624},
}

@article{marconispinolo2025,
  AUTHOR =       {Marconi, Elio and Spinolo, Laura V.},
  TITLE =        {Well-posedness results for the {G}eneralized
                  {A}w-{R}ascle-{Z}hang model},
  JOURNAL =      {Adv. Contin. Discrete Models},
  FJOURNAL =     {Advances in Continuous and Discrete Models. Theory
                  and Modern Applications},
  YEAR =         2026,
  note =         {Paper No. 40, 19},
  ISSN =         {2731-4235},
  MRCLASS =      {35L65 (35A01)},
  MRNUMBER =     5052252,
  DOI =          {10.1186/s13662-026-04079-y},
  URL =          {https://doi.org/10.1186/s13662-026-04079-y},
}

@incollection{zbMATH06073495,
  author =       {Ambrosio, Luigi and Crippa, Gianluca and Figalli,
                  Alessio and Spinolo, Laura V.},
  title =        {Existence and uniqueness results for the continuity
                  equation and applications to the chromatography
                  system},
  booktitle =    {Nonlinear conservation laws and
                  applications. Proceedings of the summer program,
                  IMA, Minneapolis, MN, USA, July 13--31, 2009},
  isbn =         {978-1-4419-9553-7; 978-1-4419-9554-4},
  pages =        {195--204},
  year =         2011,
  publisher =    {New York, NY: Springer},
  language =     {English},
  doi =          {10.1007/978-1-4419-9554-4_8},
  zbMATH =       6073495,
  Zbl =          {1248.35119}
}

}

\end{document}